\documentclass[11pt]{article}
\usepackage[letterpaper,margin=0.9in]{geometry}
\usepackage[T1]{fontenc}
\usepackage{lmodern,amsmath,amssymb,amsthm,booktabs,longtable,array,microtype,xcolor,tikz,enumitem}
\usepackage{float}
\usepackage[colorlinks=true,linkcolor=blue!45!black,citecolor=blue!45!black,urlcolor=blue!45!black]{hyperref}
\usepackage[capitalise,noabbrev]{cleveref}
\newtheorem{theorem}{Theorem}[section]
\newtheorem{lemma}[theorem]{Lemma}

\newtheorem{corollary}[theorem]{Corollary}
\newtheorem{claim}{Claim}[theorem]

\theoremstyle{definition}\newtheorem{definition}[theorem]{Definition}
\theoremstyle{remark}
\AddToHook{env/theorem/begin}{\crefalias{theorem}{theorem}}
\AddToHook{env/lemma/begin}{\crefalias{theorem}{lemma}}
\AddToHook{env/proposition/begin}{\crefalias{theorem}{proposition}}
\AddToHook{env/corollary/begin}{\crefalias{theorem}{corollary}}
\AddToHook{env/definition/begin}{\crefalias{theorem}{definition}}
\AddToHook{env/remark/begin}{\crefalias{theorem}{remark}}
\crefname{claim}{Claim}{Claims}
\Crefname{claim}{Claim}{Claims}
\setlist[enumerate]{label=\textup{(\arabic*)},ref=\arabic*,leftmargin=2.2em,itemsep=3pt,topsep=5pt}
\numberwithin{equation}{section}
\renewcommand{\sf}[1]{{\textup{\textsf{#1}}}}
\newcommand{\e}{\textup{\textsf{e}}}
\NewCommandCopy{\vaccent}{\v}
\DeclareRobustCommand{\v}{\ifmmode\textup{\textsf{v}}\else\expandafter\vaccent\fi}
\newcommand{\counter}{{counterexample}}

\DeclareMathOperator{\ext}{ext}

\title{Every graph with no $K_7$ minor is $7$-colorable}
\author{Zden\v{e}k Dvo\v{r}\'ak\thanks{Charles University, Prague, Czech Republic.  E-mail: {\tt rakdver@iuuk.mff.cuni.cz}.  Supported by ERC-CZ project LL2328 (Beyond the Four Color Theorem) of the Ministry of Education of Czech Republic.}\\
	\and Sergey Norin\thanks{Department of Mathematics and Statistics, McGill University, Montr\'eal, Canada. Email: {\tt sergey.norin@mcgill.ca}. Supported by an NSERC Discovery grant.} \\
	\and J\'er\'emie Turcotte \thanks{
Department of Mathematics and Statistics, McGill University, Montr\'eal, Canada.
	Email: {\tt mail@jeremieturcotte.com}.}}
\begin{document}
\maketitle
\begin{abstract}
Motivated by the first open case of Hadwiger's conjecture, we prove that every $K_7$-minor-free graph is $7$-colorable.
\end{abstract}
\section{Introduction}

In 1943 Hadwiger~\cite{Had} conjectured that for every positive integer $t$, every $K_{t+1}$-minor-free graph is $t$-colorable. The cases $t=1$ and $t=2$ are easy, and the case $t=3$ was proved independently by Hadwiger~\cite{Had} and Dirac~\cite{MR45371}. Wagner's characterization of $K_5$-minor-free graphs~\cite{wagner} shows that the case $t=4$ is equivalent to the Four Color Theorem. The case $t=5$ was resolved in 1993 by Robertson, Seymour and Thomas~\cite{robertsonseymourthomas}, by an involved argument showing it to be also equivalent to the Four Color Theorem.

OpenAI~\cite{OpenAIHadwiger2026} has recently announced a proof of existence of counterexamples to Hadwiger's conjecture. Their construction, however, yields counterexamples only for very large values of $t$. In particular, the case $t=6$, asserting that every $K_7$-minor-free graph is $6$-colorable, is wide open.

Even obtaining weaker coloring bounds in this case has proved difficult. Jakobsen~\cite{jakobsen1971weakenings}, and later Albar and Gon\c{c}alves~\cite{eightcol}, proved that $K_7$-minor-free graphs are $8$-colorable. Rolek and Song~\cite{RolekSong2017} subsequently gave a shorter, computer-free proof of this bound. 

In parallel, several works established $6$-colorability of graphs under stronger minor exclusions. Kawarabayashi and Toft~\cite{KT} proved that every graph with neither a $K_7$ minor nor a $K_{4,4}$ minor is $6$-colorable. Recently, Norin and Totschnig~\cite{NorinTotschnig2025} established $6$-colorability when the excluded minor is obtained from $K_7$ by deleting two edges with a common end, and Dvo\v{r}\'ak, Norin and Rahman~\cite{DvorakNorinRahman2026} proved the corresponding result for two independent deleted edges.
Even more recently, Erginsoy~\cite{Erginsoy2026} and, independently, Kawarabayashi and Simon~\cite{KawSim2026}
, building upon the methods of~\cite{DvorakNorinRahman2026}, proved that every graph with no minor obtained from $K_7$ by deleting one edge is $6$-colorable, strengthening both of the latter results.

The problem of $7$-colorability of $K_7$-minor-free graphs was the explicit focus of a paper by Rolek, Song and Thomas~\cite{RST}, who established a number of properties of the minimal counterexample. The problem and its apparent difficulty have been mentioned in several other papers, e.g.~\cite{Albar2014,RolekSong2017}. Our main result resolves it.

\begin{theorem}\label{thm:main}
Every graph with no $K_7$ minor is $7$-colorable.
\end{theorem}

The proof of Hadwiger's conjecture for $t=5$ by Robertson, Seymour and Thomas~\cite{robertsonseymourthomas} was the main source of inspiration behind our argument, which we outline in detail in Subsection~\ref{s:outline}.

\paragraph*{AI use discussion.} We started working on this project in $2023$ and developed the strategy which is implemented in this paper. While our attempts to implement this strategy back then were unsuccessful, we discovered and refined most of the methods used in the current proof. 

The crucial new ingredient that was not available to us in $2023$ is the rooted $K_5$ density result, recently developed by the first author~\cite{Dvorak}. It allowed us to substantially extend the list of small reducible configurations, making the case analysis manageable. 

With our belief in viability of the strategy renewed, we used AI assistance (Open AI Astra 6 and Sol 6.1, Anthropic Opus 5.5) to speed run its implementation. We used AI to fill in the proofs of the lemmas, organize the case analysis, write the scripts implementing the computer-assisted parts of the argument, produce the figures and proofread the paper. Several ideas suggested by AI simplified our original argument, e.g. Claim 1 in the proof of~\cref{mt:matching} is entirely due to AI. 
 	
Roughly half of the interaction with AI happened after the first version of the proof was complete, as we worked on reorganizing and polishing it. ($182$ prompts ($8521$ words) before proof completion and $284$ prompts ($8251$ words) after.) 

Several lemmas are proved via exhaustive computerized case analysis. The details are given in Appendix~\ref{nb:verification}. For some of these lemmas (Lemmas ~\ref{mace:lem:binary-selection} and~\ref{ms:lem:ten-independent-four}) AI provided computer-free proofs, but we found those not to be especially illuminating and opted for computerized checks instead. None of the remaining computer-assisted lemmas require extensive computation either, each examining around a thousand $9$-vertex graphs or fewer, so we expect that it is possible to make the whole proof computer free at the expense of readability.

\subsection{Notation}

All graphs are finite and simple. For a graph $G$ we write $\v(G)=|V(G)|$,
$\e(G)=|E(G)|$, and $\alpha(G)$, $\chi(G)$, $\delta(G)$ and $\Delta(G)$ for its independence
number, chromatic number, minimum degree and maximum degree. We write $K_k$,
$P_k$ and $C_k$ for the complete graph, the path and the cycle on $k$
vertices, $K_{s,t}$ for the complete bipartite graph with parts of sizes $s$
and $t$, $G\cup H$ for the disjoint union of graphs $G$ and $H$,
and $rG$ for the disjoint union of $r$ copies of $G$.

For $X\subseteq V(G)$, the graph $G[X]$ is the subgraph of $G$ induced by
$X$, and $G-X=G[V(G)\setminus X]$; we write $G-v$ for $G-\{v\}$, and $G-e$
for the graph obtained from $G$ by deleting an edge $e$. If $F$ is a graph
with $V(F)\subseteq V(G)$, then $G+E(F)$ is the graph obtained from $G$ by
adding the edges of $F$. For a set $S$ of edges of $G$, the graph $G/S$ is
obtained by contracting the edges of $S$ (and suppressing loops and
parallel edges), and $G/ab=G/\{ab\}$.

A set $X\subseteq V(G)$ is a \emph{clique} if its elements are pairwise
adjacent, and \emph{independent} if they are pairwise nonadjacent; the
empty set and singletons are both. An \emph{independent pair} (\emph{triple})
is an independent set of size two (three), and a \emph{triangle} is a clique
of size three. A \emph{four-cycle} in $G$ is a subgraph of $G$ isomorphic
to $C_4$. Distinct vertices $x_1,\ldots,x_k$, $k\ge3$, \emph{induce a cycle
in this cyclic order} if $x_ix_{i+1}\in E(G)$ for $1\le i\le k$, where
$x_{k+1}=x_1$, and no other two of them are adjacent; we then call
$x_1x_2\ldots x_kx_1$ an \emph{induced cycle} of $G$. In general, a path or a
cycle in $G$ is written as the sequence of its vertices, such as
$x_1x_2\ldots x_k$ or $x_1x_2\ldots x_kx_1$.

For $X\subseteq V(G)$, the set $N_G(X)$ consists of the vertices outside
$X$ having a neighbor in $X$, and $N_G[X]=X\cup N_G(X)$. For a vertex $v$,
we write $N_G(v)=N_G(\{v\})$, $N_G[v]=N_G[\{v\}]$ and $d_G(v)=|N_G(v)|$.
For an edge $ab$, the number $t_G(ab)=|N_G(a)\cap N_G(b)|$ is the number of
triangles containing $ab$. For disjoint sets $A,B\subseteq V(G)$, we let
$E_G(A,B)$ be the set of edges of $G$ with one end in $A$ and the other in
$B$, and $\e_G(A,B)=|E_G(A,B)|$. We say that $A$ is \emph{complete}
(\emph{anticomplete}) to $B$ if every vertex of $A$ is adjacent to every
vertex (to no vertex) of $B$; the same terms are used when $A$ or $B$ is a
single vertex. From Subsection~\ref{sec:external} on, subscripts are omitted
when the graph is the fixed graph $G$ introduced there.

Let $F$ and $G$ be graphs. An \emph{$F$-model} in $G$ is a family
$(B_x:x\in V(F))$ of nonempty, pairwise disjoint subsets of $V(G)$, called
\emph{branch sets}, such that each $G[B_x]$ is connected and, for every
$xy\in E(F)$, some edge of $G$ joins $B_x$ to $B_y$. Such a model exists if
and only if $F$ is a minor of $G$. The model is \emph{supported on} a set
$W\subseteq V(G)$ if all its branch sets are contained in $W$. If
$V(F)=X\subseteq V(G)$, the model is \emph{$X$-rooted} if $x\in B_x$ for
every $x\in X$; an \emph{$X$-rooted $K_{|X|}$-model} is an $X$-rooted model of
the complete graph with vertex set $X$.

A \emph{separation} of $G$ is a pair $(A,B)$ of subsets of $V(G)$ such that
$A\cup B=V(G)$ and no edge of $G$ joins $A\setminus B$ to $B\setminus A$.
Its \emph{order} is $|A\cap B|$, and it is \emph{proper} if both
$A\setminus B$ and $B\setminus A$ are nonempty. A \emph{separator} of $G$ is
a set $S\subseteq V(G)$ such that $G-S$ is disconnected. The graph $G$ is
\emph{$k$-connected} if $\v(G)>k$ and $G$ has no separator of size less
than $k$.

A graph is \emph{$k$-contraction-critical} if it is not $(k-1)$-colorable,
but every proper minor of it is $(k-1)$-colorable.

\subsection{Proof outline}\label{s:outline}

A minor-minimal counterexample to
\cref{thm:main} is $8$-contraction-critical. From now on we will say that a graph $G$ is \emph{a \counter} if $G$ is $8$-contraction critical and $G$ has no $K_7$ minor.
Thus the goal of the paper is to show that {\counter}s don't exist. 

A paper by Rolek, Song and Thomas~\cite{RST} establishes several properties of a {\counter} $G$ and serves as our starting point. In particular, $G$ is $7$-connected, has minimum degree at least $9$, except possibly for one vertex of degree $8$. 

Our main new tool is a recent theorem of the first author which determines a tight extremal function for rooted $K_5$ minors, under certain natural connectivity conditions. We use it to establish the following properties of a counterexample $G$:

\begin{itemize}
	\item Every edge $uv \in E(G)$ lies in at most four triangles, and if an edge $uv$ lies in four triangles, then there is no induced four cycle in $G$ containing this edge,
	\item For every $7$-separator $S$ of $G$, the graph $G[S]$ contains no four cycle.
\end{itemize}

The first property ensures that $G$ can not be too dense locally, while the second is a modest, but crucial step towards $8$-connectivity of $G$. (We were unable to establish $8$-connectivity of $G$, which would significantly simplify the argument.)

Another useful tool, originating in Kawarabayashi-Toft~\cite{KT}, allows us to control another source of locally dense subgraphs. Explicitly, if $P$ is the union of $5$-cliques in $G$ then $|P| \leq 12$. Vertices in $P$ are treated as exceptional, and we concentrate on local structure of the rest of the graph.

A substantial part of the remaining investigation relies on the reducibility ideas, which in particular, feature prominently in the proof of the Four Color Theorem. To exclude a local configuration in $G$, we consider a minor $G'$ of $G$ obtained by contracting some edges of the configuration. By $8$-contraction-criticality, the graph $G'$ is $7$-colorable and extending this $7$-coloring to $G$ will yield the desired exclusion. 

For example, the simplest application of this argument  shows that for every $v \in V(G)$ with $d(v)=9$  the subgraph induced in $G$ by $N(v)$ has no independent set of size four. Indeed, if $S$ is such a set, obtain  a minor $G'$ by contracting $\{v\} \cup S$ to a single vertex $v'$. A $7$-coloring of $G'$ then extends to a $7$-coloring of $G$ by assigning the color of $v'$ to the elements of $S$ and assigning to $v$ a color not present on its neighborhood.

Using reducibility ideas, we catalogue possible neighborhoods of degree nine vertices in $V(G) \setminus P$, limiting the possibilities to $18$ graphs. This part of the argument is computer-assisted, although it could be likely reproduced by hand. The catalogue, in particular, allows us to deduce that every pair of adjacent degree-$9$ vertices in $V(G)\setminus P$ has exactly two common neighbours.

Two of the most technical parts of the proof involve excluding two more local configurations. The first one is an induced four cycle with all vertices in $V_9\setminus P$. The second one, called a \emph{morningstar} is more complex, it consists of an induced four cycle with vertices of  degree nine and ten alternating along the cycle, every edge in exactly three triangles and satisfying additional technical conditions. In both cases, the proofs of exclusion consist of extensive case analysis, primarily using reducibility described above. The main difficulties are in organizing the cases to make the analysis manageable.  

The final part of the proof uses a variation of Robertson-Seymour-Thomas matching argument~\cite{robertsonseymourthomas} used in their proof of Hadwiger's conjecture for $t=5$. In~\cite{robertsonseymourthomas} the authors prove that a minimal counterexample must contain a near perfect matching, contract a carefully chosen such matching and derive a contradiction, showing that in the absence of previously excluded configurations the contracted graph is too dense to avoid a $K_6$ minor. We pursue the same strategy with a number of variations. Instead of guaranteeing a near perfect matching, we find a matching $M$ for which uncovered vertices have high average degree. We then contract only a subset of edges of this matching chosen depending on the adjacencies between matching edges.

Section~\ref{part:basic} develops the separator and coloring tools, the
degree-nine neighborhood catalog, and the bounds on vertices belonging
to five-cliques. Section~\ref{part:four-cycles} uses these tools and finite
certificates to exclude induced four-cycles of degree-nine vertices outside
the five-cliques. Section~\ref{part:morningstars} excludes morningstars.
Section~\ref{part:matching} constructs a matching with controlled uncovered
degrees. Two complementary submatching contractions and matching switches
then force a morningstar, contradicting Section~\ref{part:morningstars}.
The proof of \cref{thm:main} is completed by
\cref{mt:thm:morningstar}.

\section{Basic structure}\label{part:basic}

Throughout the rest of the paper we fix a {\counter}  $G$.  For an integer $i$, let $V_i$ be the
set of vertices of $G$ of degree $i$, and for $v\in V(G)$ let $G_v=G[N_G(v)]$.
Let $P$ be the union of all cliques of size five in $G$.

\subsection{Tools}\label{sec:external}

We use the following tools from the literature stated for our {\counter} $G$, although some of them only use $8$-contraction criticality and some only absence of the $K_7$ minor.

Our first tool is an exact formula for the maximum number of edges of a graph with no $K_7$ minor.
\begin{theorem}[Mader; the case $p=7$ of {\cite[Theorem~1.3]{RST}}]
\label{ext:mader-density}
 Let $H$ be a graph with no $K_7$ minor and $\v(H) \geq 7$. Then $\e(H) \le 5\v(H)-15$.
\end{theorem}

The next tool collects the relevant properties of small separators in $8$-contraction critical graphs established by Mader.

\begin{theorem}[Mader {\cite[S\"atze~1 and~6, pp.~243 and~249]{Mader}}]
\label{ext:mader-connectivity}
$G$ is $7$-connected. Moreover, if $S$ with $|S|=7$ is a separator of $G$ then $\alpha(G[S])\le 3$.
\end{theorem}

The next lemma, originally due to Dirac, is an extension of the reducibility example described in Subsection~\ref{s:outline}. 

\begin{lemma}[Dirac; {\cite[Lemma~1.6, with $k=8$]{RST}}]
\label{ext:dirac}

$\alpha(G_v)\le d(v)-6$ for every $v \in V(G)$.
\end{lemma}

A theorem of Rolek, Song and Thomas establishes several additional useful structural properties of $G$.

\begin{theorem}[Rolek, Song and Thomas
{\cite[Theorem~1.2, Lemma~2.2(c), Corollary~2.3]{RST}}]
\label{ext:rst}
\begin{enumerate}
\item $\delta(G)\ge8$, $|V_8|\le1$ and $|V_9|\ge30-2|V_8|$.
\item No subgraph of $G$ with at most seven vertices has a $K_6$-minor.
\item Every $v \in V_8$  belongs to two cliques of size five whose
intersection consists of that vertex. In particular, $V_8 \subseteq P$.
\end{enumerate}
\end{theorem}

We next state our main new tool:  The result of the first author on rooted $K_5$-minors.
 A \emph{five-rooted graph} is a pair $(H,X)$, where $H$ is a graph and
$X\subseteq V(H)$ with $|X|=5$ is a set of  \emph{roots}. A separation
$(A,B)$ of $H$ is a \emph{root separation} of $(H,X)$ if $X\subseteq A$.
We say that $(H,X)$ is \emph{internally
$5$-connected} if it has no proper root separation of order less than five,
and it is \emph{$4$-light} if every root separation $(A,B)$ of order less
than five satisfies
\[
 \e(H[B])-\e(H[A\cap B])\le4|B\setminus A|.
\]
Clearly every internally $5$-connected graph is $4$-light.
Define
\[
 \rho_4(H,X)=\e(H)-\e(H[X])-4(\v(H)-5).
\]

\begin{theorem}[Dvo\v{r}\'ak {\cite[Theorems~3 and~4]{Dvorak}}]
\label{ext:dvorak-light}
Let $(H,X)$ be a $4$-light five-rooted graph.
\begin{enumerate}
\item If $\e(H)\ge4\v(H)-10$, then $H$ contains an $X$-rooted $K_5$-model.
\item If $\rho_4(H,X)\ge5$, then for every graph $F$ with $V(F)=X$ and
$\e(F)\le8$, the graph $H$ contains an $X$-rooted $F$-model.
\end{enumerate}
\end{theorem}

\subsection{Common neighbors and separators of order seven}
\label{sec:separators}

In this subsection we start establishing first structural properties of $G$. First, we use \cref{ext:dvorak-light} to show that every edge of $G$ belongs to at most four triangles. We precede the proof by a  useful density calculation.

\begin{lemma}\label{lem:pair-deletion}
For every $D\subseteq V(G)$,
\[
 \e(G-D)\ge4\v(G-D)-5|D|+14+\e(G[D]).
\]
In particular, $\e(G-\{a,b\})\ge4\v(G-\{a,b\})+5$ for every edge $ab$, and
$\e(G-D)\ge4\v(G-D)+2$ for every triangle $D$.
\end{lemma}

\begin{proof}
Counting edge ends at vertices outside $D$ gives
$\e(G-D)=\sum_{v\notin D}d(v)-\e(G)+\e(G[D])$. By
\cref{ext:rst}(1), all vertices of $G$ have degree at least eight and
at most one has degree eight; moreover $\e(G)\le5\v(G)-15$. Hence
\[
 \e(G-D)\ge 9(\v(G)-|D|)-1-(5\v(G)-15)+\e(G[D])=4(\v(G)-|D|)-5|D|+14+\e(G[D]).
 \qedhere
\]
\end{proof}

\begin{lemma}\label{lem:triangles}
Every edge of $G$ lies in at most four triangles; that is, $t(ab)\le4$ for
every $ab\in E(G)$.
\end{lemma}

\begin{proof}
Suppose that $ab\in E(G)$ and that $X$ is a set of five common neighbors of
$a$ and $b$. Let $H=G-\{a,b\}$. Since $G$ is $7$-connected, $H$ is
$5$-connected, and $(H,X)$ is internally $5$-connected and so $4$-light. By \cref{lem:pair-deletion},
$\e(H)\ge4\v(H)+5$, so \cref{ext:dvorak-light}(1) yields an
$X$-rooted $K_5$-model in $H$. Each of its branch sets contains a common
neighbor of $a$ and $b$. Adding the branch sets $\{a\}$ and $\{b\}$ gives a
$K_7$-model in $G$, a contradiction.
\end{proof}

A \emph{seven-separator} is a separator of $G$ of size seven. As $G$ is $7$-connected,  every vertex in a seven-separator $S$ has a neighbor in every
component $C$ of $G-S$.



\begin{theorem}\label{thm:every-five-set}
Let $S$ be a seven-separator, let $C$ be the vertex set of a component of $G-S$, and let
$Z\subseteq S$ satisfy $|Z|=5$. Then $G[C\cup Z]$ contains a $Z$-rooted
$K_5$-model.
\end{theorem}

\begin{proof}
Write $S\setminus Z=\{p,q\}$, $H=G[C\cup Z]$, $c=|C|$ and $a=\e(G[C])$. As $G'=G - \{p,q\}$ is $5$-connected, the rooted graph  $(H,Z)$ is internally $5$-connected. Indeed, a proper root separation $(A,B)$ of $(H,Z)$ of order at most four would give the proper separation $(V(G')\setminus(B\setminus A),B)$ of $G'$ of the same order, contrary to the $5$-connectivity of $G'$. 
In particular, $(H,Z)$ is $4$-light.

We have $|C| \ge3$: if $|C|=1$, the vertex of $C$ has degree at most seven, and if
$|C|=2$, both vertices of $C$ have degree at most eight, contrary to
\cref{ext:rst}(1).
\begin{claim}\label{clm:lobe-upper}
\begin{equation}\label{eq:lobe-upper}
\e(G[C])+\e(C,\{p,q\}) \le 5|C|-6.
\end{equation}
\end{claim}

\begin{proof}
If $|C|\in\{3,4\}$, this follows from $\e(G[C]) \le \binom {|C|}{2}$ and
$\e(C,\{p,q\})\le 2|C|$. Suppose now that $|C|\ge5$, and let $C'$ be a component of $G-S$
other than $C$. Both $p$ and $q$ have neighbors in $C'$. Contracting the
connected set $C'\cup\{p\}$ in $G[C\cup C'\cup\{p,q\}]$ therefore yields a
graph with vertex set $C\cup\{p,q\}$ that contains all edges of
$G[C\cup\{p,q\}]$ together with the edge $pq$. This graph has $|C| + 2\ge7$
vertices and no $K_7$-minor, so \cref{ext:mader-density} gives
$\e(G[C])+\e(C,\{p,q\})+1\le5(|C|+2)-15$, establishing \eqref{eq:lobe-upper}.
\end{proof}

By
\cref{ext:rst}(1),
\[
 2\e(G[C])+\e(C,\{p,q\})+\e(C,Z)=\sum_{v\in C}d(v)\ge9c-1.
\]
Subtracting~\eqref{eq:lobe-upper}, we obtain $\e(G[C])+\e(C,Z)\ge4c+5$, that is,
$\rho_4(H,Z) = 
\e(G[C])+\e(C,Z)-4|C|\ge5$.

Since $\alpha(G[S])\le3$ by \cref{ext:mader-connectivity}, the graph $G[Z]$ has at least two edges. Let $F$ be the complement of $G[Z]$.
Then $\e(F)\le8$, and \cref{ext:dvorak-light}(2)
yields a $Z$-rooted $F$-model in $H$ and hence a $Z$-rooted $K_5$-model.
\end{proof}

\cref{thm:every-five-set} usefully restricts seven-separators in $G$ as follows.

\begin{corollary}\label{lem:seven-square}
For every seven-separator $S$, the graph $G[S]$ contains no four-cycle.
\end{corollary}

\begin{proof}
Suppose that $u_1v_1u_2v_2u_1$ is a four-cycle in $G[S]$. Let $U=\{u_1,u_2\}$, $V=\{v_1,v_2\}$ and
$R=S\setminus(U\cup V)$, and let $C$ and $C'$ be distinct components of
$G-S$. By \cref{thm:every-five-set}, there exists a $(V\cup R)$-rooted
$K_5$-model in $G[C\cup V\cup R]$ and a
$(U\cup R)$-rooted $K_5$-model in
$G[C'\cup U\cup R]$. Contracting the bags of these models to their vertices in $S$ we obtain a complete graph with vertex set $S$ as a minor of $G$, a contradiction.
\end{proof}

Our first application of \cref{lem:seven-square} allows us to restrict edges lying in four triangles.

\begin{lemma}\label{lem:fourtri}
Let $ab\in E(G)$ and let $Z \subseteq N(a) \cap N(b)$ be such that $|Z|=4$. Then $ab$ lies in no four-cycle in $G - Z$.

In particular, if $ab\in E(G)$ satisfies $t(ab) = 4$ then $ab$ lies in no induced  four-cycle. 
\end{lemma}

\begin{proof}
Suppose for a contradiction that $a,u,v,b$ are vertices of a four-cycle in order with $u,v \in V(G) \setminus Z$. 
Let $H=(G/uv)-\{a,b\}$, let $w$ be the
vertex of $H$ obtained by contracting $uv$, and let $X=Z\cup\{w\}$. Then
$\v(H)=\v(G)-3$ and $|X|=5$.  By \cref{lem:pair-deletion},
$\e(G - \{a,b\}) \ge 4(\v(G)-2)+5.$ As $t(uv) \leq 4$ by \cref{lem:triangles}, it follows that
$\e(H) \geq 4(\v(G)-2)+5 -5 = 4\v(H)+4$.

\begin{claim}\label{clm:fourtri-connected}
$(H,X)$ is internally $5$-connected.
\end{claim}

\begin{proof}
Suppose for a contradiction that $(A,B)$ is a proper
root separation of $(H,X)$ of order at most four. Let $A^*$ and $B^*$ be
obtained from $A$ and $B$ by replacing $w$ by $\{u,v\}$ and adding $a$ and $b$. Then $(A^*,B^*)$ is a separation of $G$. The
set $B\setminus A$ contains no root, so $w\notin B\setminus A$ and
$B^*\setminus A^*=B\setminus A\ne\varnothing$. Since $|A\cap B|<|X|$, some
root lies in $A\setminus B$, and so $A^*\setminus B^*\ne\varnothing$. Thus
$(A^*,B^*)$ is proper. If $w\notin A\cap B$, its order is at most six,
contrary to the $7$-connectivity of $G$. If $w\in A\cap B$, its order is at
most seven, hence exactly seven by $7$-connectivity, so $A^*\cap B^*$ is a
seven-separator; but $A^*\cap B^*$ contains the four-cycle with vertices $a,u,v,b$, contrary to \cref{lem:seven-square}. This contradiction proves the claim.
\end{proof}

\cref{ext:dvorak-light}(1) now implies that
$H$ contains an $X$-rooted $K_5$-model. As every vertex of $X$ is a neighbour of both $a$ and $b$ in $G/uv$, it follows that $K_7$ is a minor of $G/uv$ and so of $G$, a contradiction.  
\end{proof}

The final result of this subsection is a variant of \cref{lem:triangles,lem:fourtri}. It shows that, subject to a technical restriction, if we contract an edge of a triangle $D$ in $G$ the ends of the edge which results from $D$ belong to at most four triangles.

\begin{lemma}\label{thm:contraction-five}
Let $D=\{x,y,z\}$ be a triangle of $G$, and let $X\subseteq V(G)\setminus D$
be a set of five vertices, each adjacent to $z$ and to at least one of $x$
and $y$. Then, for every $u\in D$, the set
$N(u)\setminus(D\cup N[X])$ contains two nonadjacent vertices.
\end{lemma}

\begin{proof}
Suppose that $T=N(u)\setminus(D\cup N[X])$ is a clique (possibly empty) for
some $u\in D$, and let $H  = G-D$. We use the following three observations.
\begin{enumerate}
\item[(a)] $H$ has no $X$-rooted $K_5$-model. Indeed, each branch set of such
a model contains a vertex adjacent to $z$ and to one of $x,y$, so adding the
branch sets $\{x,y\}$ and $\{z\}$ would give a $K_7$-model in $G$.
\item[(b)] For every $r\in X$, the graph $G[D\cup\{r\}]$ contains a
four-cycle: $rxyzr$ if $rx\in E(G)$, and $ryxzr$ if $ry\in E(G)$.
\item[(c)] $\e(H)\ge4\v(H)+2$, by \cref{lem:pair-deletion}.
\end{enumerate}

Let $(L,M)$ be a proper root separation of $(H,X)$ of order at most four, and
let $R=L\cap M$. Then $(L\cup D,M\cup D)$ is a proper separation of $G$ of
order $|R|+3$. By $7$-connectivity, $|R|=4$ and $D\cup R$ is a
seven-separator. By~(b) and \cref{lem:seven-square}, $R\cap X=\varnothing$,
so $X\subseteq L\setminus M$. Since no edge of $H$ joins $M\setminus L$ to
$L\setminus M$, the set $M\setminus L$ is disjoint from $N[X]$. Moreover,
$u$ has a neighbor in $M\setminus L$, as otherwise the six vertices of
$(D\setminus\{u\})\cup R$ would separate $M\setminus L$ from $u$. This
neighbor belongs to $T$. We have shown:
\begin{equation}\label{eq:sep-meets-T}
\parbox{0.85\textwidth}{if $(L,M)$ is a proper root separation of $(H,X)$ of
order at most four, then $|L\cap M|=4$ and
$(M\setminus L)\cap T\ne\varnothing$.}
\end{equation}

By~(a), (c) and \cref{ext:dvorak-light}(1), $(H,X)$ is not $4$-light.
A root separation $(L,M)$ of order less than five violating the defining
inequality satisfies $M\setminus L\ne\varnothing$, and also
$L\setminus M\ne\varnothing$ since $|L\cap M|<|X|$. Hence proper root
separations of order at most four exist. Choose one, $(L,M)$, with
$|M\setminus L|$ maximum, and let $B=L\setminus M$, $C=M\setminus L$ and
$R=L\cap M$, as before. Since $T$ is a clique meeting $C$, $T\subseteq V(H)$, and no edge
joins $B$ to $C$, we have $T\subseteq C\cup R$. Let $H'$ be the graph obtained
from $G[B\cup R]$ by adding all edges between nonadjacent vertices of $R$.

\begin{claim}\label{clm:contraction-five-connected}
$(H',X)$ is internally $5$-connected.
\end{claim}

\begin{proof}
Let $(L',M')$ be a proper
root separation of $(H',X)$ of order at most four. Since $R$ is a clique of
$H'$, either $R\subseteq L'$ or $R\subseteq M'$. If $R\subseteq L'$, then
$M'\setminus L'\subseteq B$, and $(L'\cup C,M')$ is a proper root separation of
$(H,X)$ of the same order whose side $M'\setminus L'$ is disjoint from
$C\cup R\supseteq T$, contrary to~\eqref{eq:sep-meets-T}. If $R\subseteq M'$,
then $L'\setminus M'\subseteq B$, and $(L',M'\cup C)$ is a proper root
separation of $(H,X)$ of the same order with
$(M'\cup C)\setminus L'=(M'\setminus L')\cup C\supsetneq C$, contrary to the
choice of $(L,M)$. This proves the claim.
\end{proof}

Next we show that every $X$-rooted $K_5$-model in $H'$ yields one in $H$.
Since $C\ne\varnothing$ and $N(C)\subseteq R\cup D$, some component $C_0$ of
$G-(D\cup R)$ is contained in $C$. \cref{thm:every-five-set}, applied
to the seven-separator $D\cup R$, the component $C_0$ and the set
$R\cup\{u\}$, yields an $(R\cup\{u\})$-rooted $K_5$-model in
$G[C_0\cup R\cup\{u\}]$. Its branch sets $B_r$, $r\in R$, avoid $u$ and are
therefore contained in $C_0\cup R$; they are pairwise adjacent. Given an
$X$-rooted $K_5$-model in $H'$, replacing each $r\in R$ in its branch set
by $B_r$ produces an $X$-rooted $K_5$-model in $H$.

Finally, as $|B|\ge|X|=5$ and no edge joins $B$ to $C$,
\cref{ext:rst}(1) gives
\[
 2\e(G[B])+\e(B,D)+\e(B,R) = \sum_{v\in B} d(v)\ge9|B|-1.
\]
The graph $G[B\cup D]$ has $|B|+3\ge7$ vertices and no $K_7$-minor, so
$\e(G[B])+\e(B,D)+3\le5(|B|+3)-15$. Subtracting, we obtain
$\e(G[B])+\e(B,R)\ge4|B|+2$, and hence
$$\e(H')=\e(G[B])+\e(B,R)+6\ge4|B|+8=4\v(H')-8.$$ As $(H',X)$  is $4$-light, \cref{ext:dvorak-light}(1) yields an $X$-rooted $K_5$-model in $H'$,
and hence one in $H$. This contradicts~(a).
\end{proof}

\subsection{Reducible configurations}\label{sec:reducible}

In this subsection we formalize the reducibility framework outlined in Subsection~\ref{s:outline}.

For a graph $H$ and a function $f\colon V(H)\to\mathbb{Z}$, the graph $H$ is
\emph{$f$-choosable} if for every assignment of finite sets $L(v)$ with
$|L(v)|\ge f(v)$ to the vertices $v\in V(H)$, there is a proper coloring $c$
of $H$ with $c(v)\in L(v)$ for every $v\in V(H)$.

\begin{lemma}\label{lem:traces}
Let $D\subseteq V(G)$ be nonempty, and let $B_1,\ldots,B_m$, $m\ge0$, be
pairwise disjoint subsets of $V(G)$ such that, for $1\le j\le m$, the graph
$G[B_j]$ is connected, $B_j$ meets both $D$ and $V(G)\setminus D$, and the
set $I_j=B_j\setminus D$ is independent. For $v\in D$ let
\[
 s(v)=\sum_{j=1}^m\max\{0,|I_j\cap N(v)|-1\}\qquad\text{and}\qquad
 f(v)=7-|N(v)\setminus D|+s(v).
\]
Then $G[D]$ is not $f$-choosable.
\end{lemma}

\begin{proof}
Let $G'$ be obtained from $G-(D\setminus(B_1\cup\cdots\cup B_m))$ by
contracting each of the connected sets $B_1,\ldots,B_m$ to a single vertex
$b_j$. This is a proper minor of $G$. Hence $G'$ has a proper coloring
with seven colors. Give each vertex of $I_j$ the color of $b_j$, and every
other vertex of $G-D$ its own color in $G'$. This is a proper coloring of
$G-D$: no edge has both ends in the same set $I_j$, and every other edge of
$G-D$ corresponds to an edge of $G'$.

Let $v\in D$. The sets $I_j\cap N(v)$ are pairwise disjoint and each is
monochromatic, so at most $|N(v)\setminus D|-s(v)$ colors appear on
$N(v)\setminus D$, and at least $f(v)$ of the seven colors do not. If
$G[D]$ were $f$-choosable, these lists would allow us to extend the coloring
to a $7$-coloring of $G$, a contradiction.
\end{proof}

We call $s(v)$ the \emph{saving} at $v$, and we say that $B_j$ \emph{saves}
$\max\{0,|I_j\cap N(v)|-1\}$ colors at $v$. We will use the following elementary and well-known
choosability facts.

\begin{lemma}\label{lem:choosable}
Let $H$ be a graph and $f\colon V(H)\to\mathbb{Z}$. Then $H$ is $f$-choosable
in each of the following cases:
\begin{enumerate}
\item $H$ has no edges and $f(v)\ge1$ for every $v\in V(H)$;
\item $H$ is a path $x_1x_2\ldots x_k$, $f(x_1)\ge1$, and $f(x_i)\ge2$ for
$2\le i\le k$;
\item $H$ is a cycle of length four and $f(v)\ge2$ for every $v\in V(H)$.
\end{enumerate}
\end{lemma}

\begin{proof}
In (1) and (2), color the vertices greedily, in the order $x_1,\ldots,x_k$
in~(2). In (3), we may assume that all lists have exactly two elements. If
all lists are equal, color the cycle alternately with the two colors.
Otherwise there are adjacent vertices $x,y$ with $L(x)\ne L(y)$. Give $x$ a
color from $L(x)\setminus L(y)$, and color the remaining vertices greedily
along the path $H-xy$ from $x$ to $y$. Each of the two internal vertices of
this path has one colored neighbor when it is colored, and $y$ has two
colored neighbors, one of which has a color not in $L(y)$. Hence the greedy
coloring succeeds.
\end{proof}

We now list consequences of \cref{lem:traces} restricting joint structure of neighborhoods of two adjacent low degree vertices.

\begin{lemma}\label{nb:star-extension}
Let $uv\in E(G)$ with $d(u)=d(v)=9$. There are no independent triples
$X\subseteq N(v)\setminus\{u\}$ and $Y\subseteq N(u)\setminus(X\cup\{v\})$
such that $|X\cap N(u)|\ge2$.
\end{lemma}

\begin{proof}
Suppose that such triples exist. Apply \cref{lem:traces} with
$D=\{u,v\}$, $B_1=\{v\}\cup X$ and $B_2=\{u\}\cup Y$. Then
$s(v)\ge2$ and $s(u)\ge2+1$, and $|N(u)\setminus D|=|N(v)\setminus D|=8$.
Hence $f(v)\ge1$ and $f(u)\ge2$, and $G[D]$ is $f$-choosable by
\cref{lem:choosable}(2), a contradiction.
\end{proof}

\begin{lemma}\label{d10:stars}
Let $uv\in E(G)$ with $d(u)=9$ and $d(v)=10$, and let $C=N(u)\cap N(v)$.
There are no disjoint independent triples $X\subseteq N(u)\setminus\{v\}$
and $Y\subseteq N(v)\setminus\{u\}$ such that $|X\cap C|=|Y\cap C|=2$ or
$X\subseteq C$.
\end{lemma}

\begin{proof}
Suppose that such triples exist. Apply \cref{lem:traces} with
$D=\{u,v\}$, $B_1=\{u\}\cup X$ and $B_2=\{v\}\cup Y$; note that
$|N(u)\setminus D|=8$ and $|N(v)\setminus D|=9$. If
$|X\cap C|=|Y\cap C|=2$, then $s(u)\ge2+1$ and $s(v)\ge2+1$, so $f(u)\ge2$
and $f(v)\ge1$. If $X\subseteq C$, then $s(u)\ge2$ and $s(v)\ge2+2$, so
$f(u)\ge1$ and $f(v)\ge2$. In both cases $G[D]$ is $f$-choosable by
\cref{lem:choosable}(2), a contradiction.
\end{proof}

\begin{lemma}\label{nb:cycle-extension}
Let $W\subseteq V_9$ be a set of four vertices such that $G[W]$ is a cycle.
For each
$w\in W$, let $I_w\subseteq N(w)\setminus W$ be independent, possibly empty,
such that the four sets $I_w$ are pairwise disjoint. Then there is $w\in W$
with
\[
 \sum_{x\in W}\max\{0,|I_x\cap N(w)|-1\}\le1.
\]
In particular, $|I_w| \leq 2$ for some $w \in W$.
\end{lemma}

\begin{proof}
Suppose otherwise, and apply \cref{lem:traces} with $D=W$ and the sets
$\{w\}\cup I_w$ for the nonempty sets $I_w$. Every $w\in W$ has exactly seven
neighbors outside $W$ and saving at least two, so $f(w)\ge2$. By
\cref{lem:choosable}(3), $G[W]$ is $f$-choosable, a contradiction.
\end{proof}

\subsection{Neighborhoods of vertices of degree nine}\label{nb:section}

In this subsection we describe a computerized procedure used to catalogue neighborhoods of vertices in $V_9 \setminus P$.

Our first lemma describes the properties of the graph induced on the neighborhood of a degree nine vertex implied by previously established lemmas.

\begin{lemma}\label{nb:small}
	Let $v\in V_9$. Then $\alpha(G_v)\le3$, $\Delta(G_v)\le4$, and
	$G_v$ has no $K_5$-model supported on at most six vertices.
\end{lemma}

\begin{proof}
	The first bound is \cref{ext:dirac}. For $x\in N(v)$, the degree of $x$
	in $G_v$ equals $t(vx)$, so $\Delta(G_v)\le4$ by \cref{lem:triangles}. A
	$K_5$-model in $G_v$ supported on at most six vertices, together with the
	branch set $\{v\}$, would form a $K_6$-model in $G$ supported on at most
	seven vertices, contrary to \cref{ext:rst}(2).
\end{proof}

We need a further property of the neighborhoods obtained by considering Kempe chains. It relies on a result of Kriesell and Mohr~\cite{KM} which we now introduce. Let $H$ be a
graph and $c$ a proper coloring of $H$. A \emph{transversal} of $c$ is a set
$T\subseteq V(H)$ containing exactly one vertex of each color class. Two
vertices $t,t'\in T$ are \emph{linked} if they belong to the same component
of the subgraph of $H$ induced by the two color classes containing $t$ and
$t'$. A graph $F$ has \emph{property $(*)$} if for every graph $H$, every
proper coloring $c$ of $H$, every transversal $T$ of $c$, and every graph
$F'$ with $V(F')=T$ such that $F'\cong F$ and the ends of each edge of $F'$
are linked, the graph $H$ contains a $T$-rooted $F'$-model. We use property $(*)$ as follows.

\begin{lemma}\label{nb:completion}
	Let $v\in V(G)$, and let $I\subseteq N(v)$ be an independent
	set with $|I|=d(v)-6\ge1$. Let $R=N(v)\setminus I$. If $F$ is a graph with
	$V(F)=R$ such that $F$ has property $(*)$ then $G_v+E(F)$ has no $K_6$-minor.
\end{lemma}

\begin{proof}
	The graph $G'$ obtained from $G$ by contracting the connected set
	$\{v\}\cup I$ to a vertex $w$ is a proper minor of $G$, so it has a proper
	coloring with seven colors. Give every vertex of $I$ the color of $w$ and
	every vertex of $G-(\{v\}\cup I)$ its color in $G'$. As $I$ is independent,
	this is a proper coloring $c$ of $G-v$. If some color did not appear on
	$N(v)$, we could extend $c$ to $G$; hence all seven colors appear on $N(v)$.
	Since $I$ is monochromatic and $|R|=6$, the vertices of $R$ have six distinct
	colors, all different from the color of $I$. If two vertices $t,t'\in R$
	were not linked, that is, if they were in different components of the
	subgraph of $G-v$ induced by their two colors, then exchanging the two colors
	on the component containing $t$ would remove the color of $t$ from $N(v)$,
	and $v$ could be colored. Hence any two vertices of $R$ are linked.
	
	Let $H$ be the subgraph of $G-v$ induced by the six color classes meeting
	$R$. Then $R$ is a transversal of the restriction of $c$ to $H$, any two of
	its vertices are linked in $H$. As $F$ has property $(*)$ the graph $H$ contains an $R$-rooted $F$-model. Contracting its bags to vertices in $R$ we obtain a minor $G'$ of $G$ with the neighborhood of $v$ in $G'$ containing $G_v+E(F)$ as a spanning subgraph. If $G_v+E(F)$ has a $K_6$-minor then $G'$ has a $K_7$ minor, and so does $G$. Thus $G_v+E(F)$ has no $K_6$-minor.
\end{proof}

The above-mentioned theorem of Kriesell and Mohr~\cite{KM} determines the scope of applications of \cref{nb:completion}.
 
\begin{theorem}[Kriesell and Mohr
{\cite[Definition~1; Theorems~1, 4, 5, 7; Lemma~1]{KM}}]\label{nb:KM}
Every graph with at most four vertices, every graph with five vertices and
at most six edges, and every cycle has property $(*)$. Property $(*)$ is
preserved under taking subgraphs and disjoint unions, and under adding a new
vertex with exactly one neighbor.
\end{theorem}

We are now ready to describe the procedure reducing $G_v$ for $v\in V_9\setminus P$ to $18$ possibilities.

\begin{theorem}[computer-assisted]\label{nb:catalogue}
If $u\in V_9\setminus P$, then $G_u$ is isomorphic to one of the
graphs $H_1,\ldots,H_{18}$ listed in Appendix~\ref{nb:appendix}. Each of
these graphs $H$ is $K_4$-free and satisfies $\alpha(H)=3$, $\delta(H)=2$,
$\Delta(H)\le4$ and $9\le\e(H)\le15$.
\end{theorem}

\begin{proof}
Let $H=G_u$. By \cref{nb:small,nb:completion}, $H$ has the following properties.
\begin{enumerate}
\item[(C1)] $\alpha(H)\le3$ and $\Delta(H)\le4$.
\item[(C2)] $H$ has no $K_5$-model supported on at most six vertices.
\item[(C3)] For every independent triple $I$ of $H$ and every graph $F$ with
$V(F)=V(H)\setminus I$ that has property $(*)$ by \cref{nb:KM}, the graph $H+E(F)$ has no
$K_6$-minor.
\end{enumerate}
Since $u\notin P$, the graph $H$ is $K_4$-free. Moreover:
\begin{enumerate}
\item[(C4)] There is no edge $xy$ of $H$ together with a set
$X\subseteq V(H)\setminus\{x,y\}$ of size five such that every vertex of $X$
is adjacent to $x$ or $y$ and $V(H)\subseteq\{x,y\}\cup N_H[X]$.
\end{enumerate}
Indeed, otherwise \cref{thm:contraction-five}, applied to the
triangle $\{x,y,u\}$ (with $z=u$), the set $X$ and $u$, would give two
nonadjacent vertices in $N(u)\setminus(\{x,y,u\}\cup N[X])$, which is
empty.

The verifier~\cite{verifier} (Appendix~\ref{nb:verification}, Check~B.1)
generates all graphs on nine vertices satisfying (C1), up to isomorphism;
there are $1240$ of them. Of these, $1223$ satisfy (C2), $48$ of those
satisfy (C3), $25$ of those are $K_4$-free, and $18$ of those satisfy (C4).
These $18$ graphs are isomorphic to $H_1,\ldots,H_{18}$. The stated
properties of $H_1,\ldots,H_{18}$ follow from their edge lists.
\end{proof}


We finish this subsection by applying \cref{nb:catalogue} to show that every edge of $G$ with both ends in $V_9 \setminus P$ belongs to exactly two triangles.
First, we extract the following property from the catalogue.

\begin{lemma}[computer-assisted]\label{nb:pairs}
Let $H = G_u$ for $u \in V_9 \setminus P$, let $r\in V(H)$ have degree four, and let
$C=N_H(r)$ and $A=V(H)\setminus N_H[r]$. Call a pair $\{a,b\}$ of
nonadjacent vertices of $C$ \emph{admissible} if
\begin{enumerate}
\item[(a)] some vertex of $A$ is adjacent to neither $a$ nor $b$, and
\item[(b)] $H-\{r,a,b\}$ contains an independent triple.
\end{enumerate}
Then $H[C]$ has at least two edges, at most one pair of nonadjacent vertices
of $C$ is not admissible, and if $H[C]$ has exactly four edges, then every
pair of nonadjacent vertices of $C$ is admissible.
\end{lemma}

\begin{proof} \cref{nb:catalogue} reduces the proof of the lemma to
a finite check on the $26$ vertices of degree four in
$H_1,\ldots,H_{18}$ (Check~B.2). The pairs that are not admissible are
$\{1,6\}$ and $\{1,5\}$ in $H_{16}$ for $r=8$ and $r=9$, respectively, and
$\{4,5\}$ in $H_{17}$ for both $r=8$ and $r=9$; each of them fails~(b) and
satisfies~(a), and in each of these four cases $H[C]$ has three edges.
\end{proof}

\begin{lemma}\label{nb:two-star}
For every $uv \in E(G)$ with $u,v\in V_9\setminus P$ we have $t(uv) \leq 3$.
\end{lemma}

\begin{proof}
Suppose for a contradiction that $t(uv) \geq 4$, then $t(uv)=4$ by \cref{lem:triangles}. Let $C$ be their set of common neighbours. In
$G_u$ the vertex $v$ has degree four and neighborhood $C$, and in
$G_v$ the vertex $u$ has degree four and neighborhood $C$. We apply \cref{nb:pairs} to $G_u$ with
$r=v$ and to $G_v$ with $r=u$. The set $C$ contains no triangle, since a triangle in $C$ together
with $u$ and $v$ would be a clique of size five. Hence $G[C]$ has at most four
edges, that is, at least two pairs of nonadjacent vertices. If there are at
least three such pairs, then at most two of them fail to be admissible either in $G_u$ or $G_v$; if there are exactly two, then $G[C]$ has
four edges and both pairs are admissible in both $G_u$ and $G_v$. In either case there is a
pair $\{a,b\}$ admissible in both applications.

By \cref{nb:pairs}(a) in $G_v$, there is $z\in N(v)\setminus(C\cup\{u\})$ such that
$X=\{a,b,z\}$ is independent; as $z\notin C$, it is not adjacent to $u$, so
$X\cap N(u)=\{a,b\}$. By \cref{nb:pairs}(b) in $G_u$, there is an independent triple
$Y\subseteq N(u)\setminus\{v,a,b\}$, and $Y\cap X=\varnothing$ since
$z\notin N(u)$. This contradicts \cref{nb:star-extension}.
\end{proof}

\begin{lemma}\label{d10:exclusion}
For every $uv \in E(G)$  with $u\in V_9\setminus P$, $v\in V_{10}\setminus P$
 we have $t(uv) \leq 3$.
\end{lemma}

\begin{proof}
Again suppose for a contradiction that $t(uv) \geq 4$ and let\[
 C=N(u)\cap N(v),\qquad A=N(u)\setminus(C\cup\{v\}),\qquad
 B=N(v)\setminus(C\cup\{u\}).
\]
Then $|C|=|A|=4$, $|B|=5$, and $A\cap B=\varnothing$. The graphs $G_u$ and
$G_v$ are $K_4$-free, since $u,v\notin P$, and
$\Delta(G_v)\le4$ by \cref{lem:triangles}. We apply \cref{nb:pairs} to $G_u$, where $r=v$ has
degree four, $C=N_{G_u}(v)$ and $A=V(G_u)\setminus N_{G_u}[v]$. As in the proof of
\cref{nb:two-star}, $G[C]$ is triangle-free. For $x\in C$, the
neighbors of $x$ in $G_v$ are $u$, its neighbors in $C$ and its neighbors in
$B$, so
\begin{equation}\label{d10:degree}
 |N(x)\cap B|\le 3-d_{G[C]}(x).
\end{equation}

By \cref{nb:pairs}, $G[C]$ has at least two edges. The triangle-free
graphs on four vertices with at least two edges are $2K_2$,
$P_3\cup K_1$, $P_4$, $C_4$ and $K_{1,3}$.
Suppose first that $G[C]\not \cong K_{1,3}$. Then $C$ can be partitioned into
two independent pairs $S$ and $T$ such that the degrees in $G[C]$ of the two
vertices of each pair sum to at least two. 
For each of these pairs $\{x,y\}$,~\eqref{d10:degree} gives
$|(N(x)\cup N(y))\cap B|\le6-d_{G[C]}(x)-d_{G[C]}(y)\le4<|B|$, so the pair
extends to an independent triple by a vertex of $B$. By
\cref{nb:pairs}, at most one of $S$ and $T$ is not admissible, so one of
them extends to an independent triple by a vertex of $A$. Let $I$ be this
triple, and let $J$ be the extension of the other pair by a vertex of $B$.
Then $I\subseteq N(u)\setminus\{v\}$ and $J\subseteq N(v)\setminus\{u\}$
are disjoint independent triples with $|I\cap C|=|J\cap C|=2$, contrary to
\cref{d10:stars}.

Suppose now that $G[C]\cong K_{1,3}$, with center $q$ and set of leaves
$I$. By~\eqref{d10:degree}, $q$ has no neighbor in $B$. Since $G_v$ is
$K_4$-free, $B$ contains two nonadjacent vertices $b_1,b_2$. Then $I$ and
$J=\{q,b_1,b_2\}$ are disjoint independent triples with $I\subseteq C$,
contrary to \cref{d10:stars}.
\end{proof}

In the final result of this subsection we will prove that every edge between two vertices of $V_9 \setminus P$ belongs to exactly two triangles.
First, we need one more explicit consequence of the catalogue theorem.

\begin{lemma}[computer-assisted]\label{nb:three-roots}
Let $H = G_u$ for $u \in V_9 \setminus P$, let $r\in V(H)$ have degree three, and let
$C=N_H(r)$ and $A=V(H)\setminus N_H[r]$. Then:
\begin{enumerate}
\item[(a)] for every pair $\{p,q\}$ of nonadjacent vertices of $C$, some
vertex of $A$ is adjacent to neither $p$ nor $q$;
\item[(b)] for some pair $\{p,q\}$ of nonadjacent vertices of $C$, the graph
$H-\{r,p,q\}$ contains an independent triple.
\end{enumerate}
\end{lemma}

\begin{proof}
By \cref{nb:catalogue} it suffices to perform a finite check on the $56$ vertices of degree three in
$H_1,\ldots,H_{18}$ (Check~B.3). Since these graphs are $K_4$-free, $C$
always contains a pair of nonadjacent vertices. Statement~(a) holds for all
$84$ such pairs. The test in~(b) fails for exactly five pairs, and for each
of them another pair for the same vertex $r$ passes it:
\begin{center}
\begin{tabular}{ccccc}
\toprule
$H$ & $r$ & failing pair & passing pair & independent triple\\
\midrule
$H_{10}$ & $8$ & $\{1,7\}$ & $\{7,9\}$ & $\{1,2,5\}$\\
$H_{12}$ & $7$ & $\{1,6\}$ & $\{1,9\}$ & $\{2,6,8\}$\\
$H_{12}$ & $8$ & $\{1,5\}$ & $\{1,9\}$ & $\{2,5,7\}$\\
$H_{15}$ & $6$ & $\{5,7\}$ & $\{7,9\}$ & $\{1,4,5\}$\\
$H_{15}$ & $7$ & $\{4,6\}$ & $\{6,8\}$ & $\{1,4,5\}$\\
\bottomrule
\end{tabular}
\end{center}
\end{proof}

\begin{lemma}\label{nb:two-triangles}
If $uv\in E(G)$ and $u,v\in V_9\setminus P$, then $t(uv)=2$.
\end{lemma}

\begin{proof}
Let $C=N(u)\cap N(v)$. In $G_u$ the vertex $v$ has degree $|C|$, so
$|C|\ge2$ by \cref{nb:catalogue}. By \cref{lem:triangles} and
\cref{nb:two-star}, $|C|\le3$. Suppose that $|C|=3$. By
\cref{nb:three-roots}(b), applied to $G_u$ with $r=v$, there
are nonadjacent $p,q\in C$ and an independent triple
$Y\subseteq N(u)\setminus\{v,p,q\}$. By \cref{nb:three-roots}(a),
applied to $G_v$ with $r=u$ and the same pair, there is
$z\in N(v)\setminus(C\cup\{u\})$ such that $X=\{p,q,z\}$ is independent.
Since $z\notin N(u)$, we have $X\cap N(u)=\{p,q\}$ and $X\cap Y=\varnothing$,
contrary to \cref{nb:star-extension}.
\end{proof}

The following corollary collects the main results of this subsection.

\begin{corollary}\label{nb:types}
Let $uv\in E(G)$ with $u\in V_9\setminus P$ and
$v\in(V_9\cup V_{10})\setminus P$. If $v\in V_9$, then $t(uv)=2$; if
$v\in V_{10}$, then $t(uv)\in\{2,3\}$.
\end{corollary}

\begin{proof}
The first assertion is \cref{nb:two-triangles}. If $v\in V_{10}$,
then $t(uv)\ge2$ since $\delta(G_u)=2$ by \cref{nb:catalogue}, and
$t(uv)\le3$ by \cref{lem:triangles} and \cref{d10:exclusion}.
\end{proof}

\subsection{Vertices in cliques of size five}\label{sec:cliques}

In this short subsection we bound the size of $P$. Our main tool is the following theorem of  Kawarabayashi and Toft. 

\begin{theorem}[Kawarabayashi and Toft~\cite{KT}; in the formulation of
	{\cite[Theorem~1.5]{RST}}]\label{ext:kt}
	Let $H$ be a $7$-connected graph with at least $19$ vertices. If $H$ has
	three cliques of size five whose union has at least $12$ vertices, then $H$
	has a $K_7$-minor.
\end{theorem}


\begin{lemma}\label{pc:overlap}
Two distinct cliques of size five in $G$ intersect in zero, one or four
vertices. For every clique $L$ of size five, at most one other clique of size
five meets $L$ in four vertices.
\end{lemma}

\begin{proof}
Let $L\ne L'$ be cliques of size five with $r=|L\cap L'|\ge2$. The ends of an
edge in $L\cap L'$ have the $|L\cup L'|-2=8-r$ other vertices of $L\cup L'$
as common neighbors, so $r\ge4$ by \cref{lem:triangles}, and $r=4$.

Let $L=Q\cup\{x\}$ and $L'=Q\cup\{y\}$ with $|Q|=4$. By
\cref{ext:rst}(2), $G$ has no clique of size six, so $xy\notin E(G)$.
Suppose that a third clique $L''$ of size five meets $L$ in four vertices. If
$Q\subseteq L''$, then the ends of an edge of $Q$ have five common neighbors,
namely the other two vertices of $Q$ and the three vertices of
$(L\cup L'\cup L'')\setminus Q$, contrary to \cref{lem:triangles}.
Otherwise $L''$ contains $x$ and exactly three vertices of $Q$. Then
$|L''\cap L'|\ge3$, so $|L''\cap L'|=4$, and thus $y \in L''$. This is impossible as
$xy\notin E(G)$.
\end{proof}




\begin{lemma}\label{pc:union}
$|P|\le 12-|V_8|$.
\end{lemma}

\begin{proof}
Consider the graph whose vertices are the cliques of size five in $G$, two
being adjacent if they share four vertices. By \cref{pc:overlap}, its
components have at most two vertices.
The union of the cliques in the component has at most six vertices. Cliques from different groups share at most
one vertex. If there were three components, then three cliques, one from each component, would
have a union of size at least $15-3=12$ by inclusion--exclusion, which is
impossible. 

It follows that $|P|\le6+6=12$. If $V_8\ne\varnothing$, then by
\cref{ext:rst}(3) a vertex of degree eight lies in two cliques of size
five sharing only that vertex. These cliques lie in different components, so
there are exactly two components and their unions share this vertex, whence
$|P|\le11$.
\end{proof}

\section{Induced four-cycles in \texorpdfstring{$V_9\setminus P$}{V9 outside P}}\label{part:four-cycles}
\subsection{The neighborhood of an induced four-cycle}\label{mace:sec:structure}

The goal of this section is the following theorem.

\begin{theorem}\label{mace:thm:induced-four-cycle}
	The graph $G[V_9\setminus P]$ contains no induced four-cycle.
\end{theorem}

Throughout this section we assume that $v_0,v_1,v_2,v_3\in V_9\setminus P$
induce a cycle in this cyclic order, and we aim for a contradiction.  Indices are taken modulo four. Let
$W=\{v_0,v_1,v_2,v_3\}$, and for each $i$ let
\[
 R_i=N(v_i)\cap N(v_{i+1})\qquad\text{and}\qquad
 T_i=N(v_i)\setminus\bigl(W\cup R_{i-1}\cup R_i\bigr).
\]
The sets $R_i$ are the \emph{ridges}. 


\begin{lemma}\label{mace:thm:structure}
\begin{enumerate}
\item The ridges are pairwise disjoint sets of size two, disjoint from $W$,
and no vertex outside $W$ has three neighbors in $W$, 
\item $N(v_i)$ is the disjoint union of $\{v_{i-1},v_{i+1}\}$,
$R_{i-1}$, $R_i$ and $T_i$, and $T_i$ is a triangle for every $i \in \{0,1,2,3\}$,
\item $T_i$ is disjoint from $W$ and from every ridge, and
$T_i\cap T_{i+1}=\varnothing$ for every $i \in \{0,1,2,3\}$.
\end{enumerate}
\end{lemma}

\begin{proof}
By \cref{nb:two-triangles}, $|R_i|=t(v_iv_{i+1})=2$. Since the cycle
is induced, $v_{i-1}$ is not adjacent to $v_{i+1}$ and $v_{i+2}$ is not
adjacent to $v_i$, so $R_i\cap W=\varnothing$.

By definition, $v_{i-1}$ and $v_{i+1}$ have no neighbor in $T_i$, and they
are nonadjacent. If two vertices of $T_i$ were nonadjacent, they would form,
together with $v_{i-1}$ and $v_{i+1}$, an independent set of size four in
$G_{v_i}$, contrary to \cref{ext:dirac}. Hence $T_i$ is a clique. Since
$v_i\notin P$, the graph $G_{v_i}$ is $K_4$-free, so $|T_i|\le3$. On the other
hand, $v_i$ has exactly seven neighbors outside $W$, so
\[
 |T_i|=7-|R_{i-1}\cup R_i|=3+|R_{i-1}\cap R_i|.
\]
Consequently $|T_i|=3$ and $R_{i-1}\cap R_i=\varnothing$, which proves~(2).

Every three vertices of $W$ are of the form $v_{i-1},v_i,v_{i+1}$, and a
common neighbor of these would lie in $R_{i-1}\cap R_i=\varnothing$. Hence no
vertex outside $W$ has three neighbors in $W$. A vertex in two distinct
ridges would have at least three neighbors in $W$, so the ridges are pairwise
disjoint. This proves~(1).

By definition $T_i$ is disjoint from $W$, $R_{i-1}$ and $R_i$, and a vertex of
$T_i$ in $R_{i+1}$ or $R_{i+2}$ would have three neighbors in $W$. Finally,
$T_i\cap T_{i+1}\subseteq N(v_i)\cap N(v_{i+1})=R_i$, which is disjoint
from $T_i$.
\end{proof}

\begin{figure}[H]
\centering
\begin{tikzpicture}[
  x=1cm,y=1cm,line cap=round,line join=round,
  vertex/.style={circle,fill=black,inner sep=0pt,minimum size=3.8pt},
  edge/.style={draw=black!80,line width=.6pt},
  every node/.style={font=\small},
  ridge/.style={draw=black!25,fill=black!3,line width=.4pt}
]
  \filldraw[fill=black!2,draw=black!45,line width=.55pt]
    (0,0) circle[radius=3.20];
  \node[font=\normalsize] at (0,0) {$U$};

  \foreach \i/\angle in {0/0,1/-90,2/-180,3/-270} {
    \begin{scope}[rotate=\angle]
      \path[ridge,rotate around={-45:(1.65,1.65)}]
        (1.65,1.65) ellipse[x radius=.80,y radius=.30];
      \coordinate (v\i) at (0,2.30);
      \coordinate (a\i) at (1.25,2.05);
      \coordinate (b\i) at (2.05,1.25);
      \coordinate (t\i a) at (-.62,4.15);
      \coordinate (t\i b) at (.62,4.15);
      \coordinate (t\i c) at (0,3.57);
      \fill[black!5]
        (t\i a) -- (t\i b) -- (t\i c) -- cycle;
    \end{scope}
  }

  \foreach \i/\j in {0/1,1/2,2/3,3/0} {
    \draw[edge,line width=1.4pt] (v\i) -- (v\j);
    \draw[edge] (v\i) -- (a\i) -- (v\j);
    \draw[edge] (v\i) -- (b\i) -- (v\j);
  }
  \foreach \i in {0,1,2,3} {
    \draw[edge] (t\i a) -- (t\i b) -- (t\i c) -- cycle;
    \foreach \p in {a,b,c} {
      \draw[edge] (v\i) -- (t\i\p);
    }
  }

  \foreach \i in {0,1,2,3} {
    \foreach \p in {v,a,b} {\node[vertex] at (\p\i) {};}
    \foreach \p in {a,b,c} {\node[vertex] at (t\i\p) {};}
  }

  \node[below=4pt] at (v0) {$v_0$};
  \node[left=4pt]  at (v1) {$v_1$};
  \node[above=4pt] at (v2) {$v_2$};
  \node[right=4pt] at (v3) {$v_3$};
  \node[above=4pt] at (a0) {$a_0$};
  \node[right=4pt] at (a1) {$a_1$};
  \node[below=4pt] at (a2) {$a_2$};
  \node[left=4pt]  at (a3) {$a_3$};
  \node[right=4pt] at (b0) {$b_0$};
  \node[below=4pt] at (b1) {$b_1$};
  \node[left=4pt]  at (b2) {$b_2$};
  \node[above=4pt] at (b3) {$b_3$};
  \node at (2.03,2.03) {$R_0$};
  \node at (2.03,-2.03) {$R_1$};
  \node at (-2.03,-2.03) {$R_2$};
  \node at (-2.03,2.03) {$R_3$};
  \node at (0,4.48) {$T_0$};
  \node at (4.48,0) {$T_1$};
  \node at (0,-4.48) {$T_2$};
  \node at (-4.48,0) {$T_3$};
\end{tikzpicture}
\caption{The neighborhood of an induced four-cycle with vertices in $V_9 \setminus P$.}
\label{fig:neighborhood}
\end{figure}
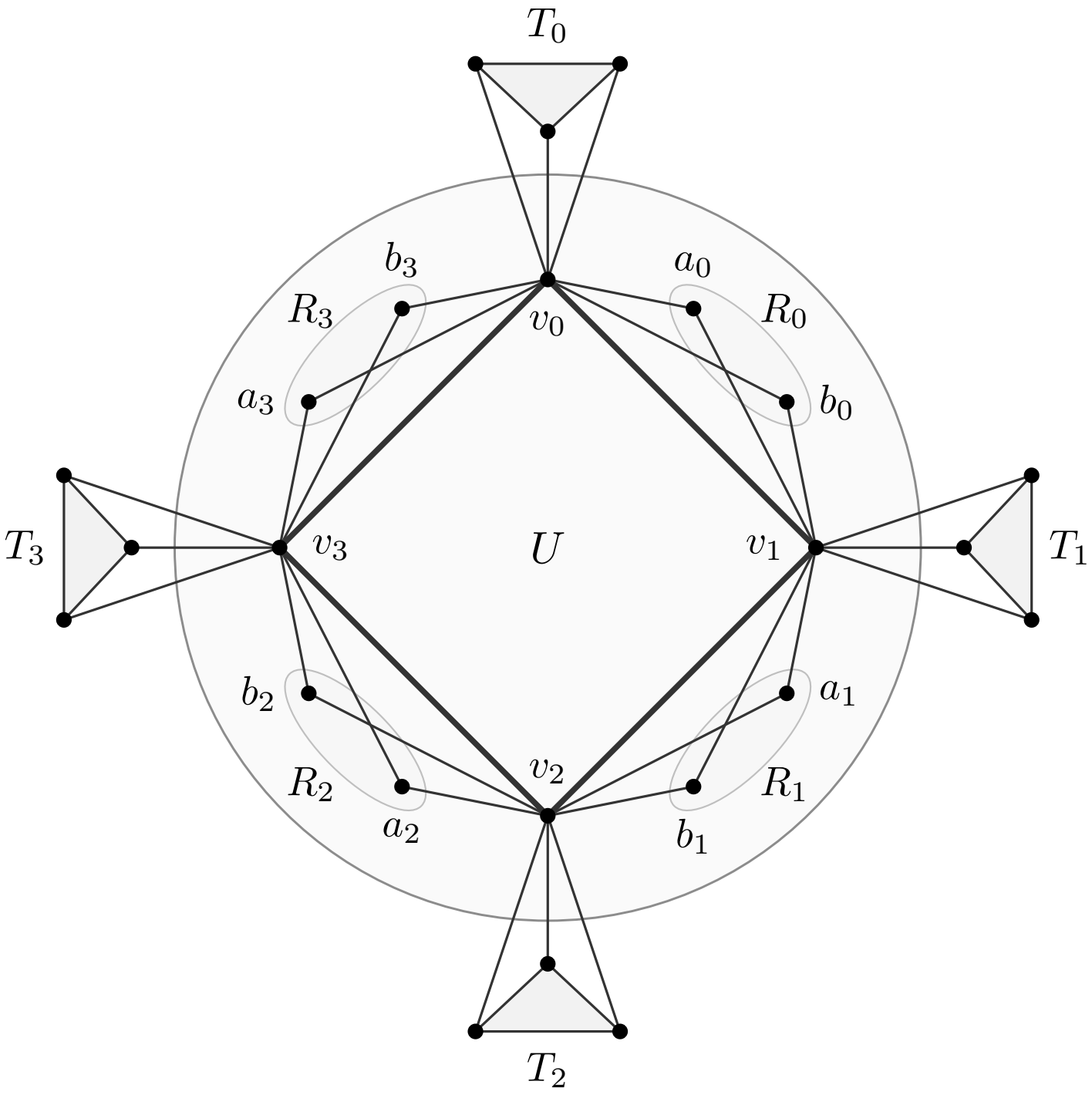

We write $R_i=\{a_i,b_i\}$ and for $p\in R_i$ we
let $\bar p$ denote the other vertex of $R_i$. We say that $R_i$ is an
\emph{edge} if $a_ib_i\in E(G)$, and a \emph{nonedge} otherwise. Let
$U=W\cup R_0\cup R_1\cup R_2\cup R_3$; then $|U|=12$. Figure~\ref{fig:neighborhood} displays the graph which we investigate in this section. The opposite triangles $T_i$ may overlap, but other than that distinct vertices in the figure correspond to distinct vertices of $G$.

\subsection{Local restrictions}\label{mace:sec:local}

In this subsection we continue examining the structure of the neighborhood of $W$. By the end of the next subsection we will establish that all ridges are edges. We use the catalogue of \cref{nb:catalogue}, to establish properties of neighborhoods of individual vertices. As before we extract the explicit properties of the catalogue graphs that we use in separate lemmas: \cref{mace:lem:nonedge-root,mace:lem:triple-catalogue}.

\begin{lemma}[computer-assisted]\label{mace:lem:nonedge-root}
Let $H = G_u$ for $u \in V_9 \setminus P$, and let $r$ be a vertex of degree two in
$H$ whose two neighbors are nonadjacent. Then $H\cong H_4$ or $H \cong H_{12}$, and the
vertices of degree two in $H$ outside $N_H[r]$ are exactly the vertices of a
triangle of $H$ that is a component of $H$.
\end{lemma}

\begin{proof} By \cref{nb:catalogue} it suffices to perform a finite check on the $80$ vertices of degree two in
	$H_1,\ldots,H_{18}$.
Exactly three of them have nonadjacent neighbors (Check~B.4):
\begin{center}
\begin{tabular}{@{}cccc@{}}
\toprule
$H$ & $r$ & $N_H(r)$ & vertices of degree two outside $N_H[r]$\\
\midrule
$H_4$ & $1$ & $\{2,9\}$ & $\{3,4,5\}$\\
$H_4$ & $2$ & $\{1,8\}$ & $\{3,4,5\}$\\
$H_{12}$ & $1$ & $\{7,8\}$ & $\{2,3,4\}$\\
\bottomrule
\end{tabular}
\end{center}
In each row, the three vertices in the last column are pairwise adjacent and
have no other neighbors.
\end{proof}

In the next two lemmas, we limit the number of edges between consecutive ridges and between some pairs of ridges and triangles, 
using \cref{mace:lem:nonedge-root} in the first one.

\begin{lemma}\label{mace:lem:nonedge-local}
The following hold.
\begin{enumerate}
\item If $R_i$ is a nonedge, then $R_{i-1}$ and $R_{i+1}$ are edges,
$R_{i-1}$ is anticomplete to $R_i\cup T_i$, and $R_{i+1}$ is anticomplete to
$R_i\cup T_{i+1}$.
\item $\e(R_{j-1},R_j)\le3$ for every $j$.
\end{enumerate}
\end{lemma}

\begin{proof}
Let $R_i$ be a nonedge. In $G_{v_i}$, the vertices $v_{i+1}$ and $v_{i-1}$ have
degree two, with neighborhoods $R_i$ and $R_{i-1}$, respectively, and
$v_{i-1}\notin N_{G_{v_i}}[v_{i+1}]$. By \cref{mace:lem:nonedge-root},
applied to $G_{v_i}$ and $r=v_{i+1}$, the vertex $v_{i-1}$ belongs to a triangle
of $G_{v_i}$ that is a component of $G_{v_i}$. This triangle is
$\{v_{i-1}\}\cup R_{i-1}$. Hence $R_{i-1}$ is an edge, and it is anticomplete
to $R_i\cup T_i$. Symmetrically,
$R_{i+1}$ is an edge anticomplete to $R_i\cup T_{i+1}$. This proves~(1).

For (2), if $R_{j-1}$ or $R_j$ is a nonedge, then $E(R_{j-1},R_j)$ is empty
by~(1). Otherwise, four edges between $R_{j-1}$ and $R_j$ would make
$R_{j-1}\cup R_j$ a clique of size four in $G_{v_j}$, and $v_j$ would lie in a
clique of size five, contrary to $v_j\notin P$.
\end{proof}

\begin{lemma}\label{mace:lem:two-triangles}
Suppose that $R_i$ is an edge and that $R_{i-1}$ or $R_{i+1}$ is an edge.
Then every $p\in R_i$ has at most one neighbor in $R_{i-1}\cup T_i$ or at
most one neighbor in $R_{i+1}\cup T_{i+1}$.
\end{lemma}

\begin{proof}
By symmetry we may assume that $R_{i-1}$ is an edge. Suppose that $p\in R_i$
has two neighbors $Y\subseteq R_{i-1}\cup T_i$ and two neighbors
$Z\subseteq R_{i+1}\cup T_{i+1}$, and let $X=\{\bar p\}\cup Y\cup Z$. By
\cref{mace:thm:structure}, $|X|=5$. Every vertex of $X$ is adjacent to
$p$ and to at least one of $v_i,v_{i+1}$, and $\{v_i,v_{i+1},p\}$ is a
triangle. Apply \cref{thm:contraction-five} with $x=v_i$, $y=v_{i+1}$,
$z=p$ and $u=v_i$; we show that
$N(v_i)\setminus(\{v_i,v_{i+1},p\}\cup N[X])$ is a clique, a contradiction.
Since $\bar p\in X$, this set is contained in $\{v_{i-1}\}\cup R_{i-1}\cup T_i$.
If $Y$ meets $T_i$, then $T_i\subseteq N[X]$, and the set is contained in the
triangle $\{v_{i-1}\}\cup R_{i-1}$. Otherwise $Y=R_{i-1}$, so
$\{v_{i-1}\}\cup R_{i-1}\subseteq N[X]$, and the set is contained in the
triangle $T_i$.
\end{proof}


To motivate the following definitions, we elaborate on the strategy of the proof of \cref{mace:thm:induced-four-cycle}.
We aim to obtain a contradiction to \cref{nb:cycle-extension} by finding pairwise disjoint independent sets $I_0,I_1,I_2$ and $I_3$ with $|I_i|=3$ and $I_i \subseteq N(v_i) \setminus W$.
When both $R_{i-1}$ and $R_i$ are edges, the  triple $I_i$ has to use one vertex of each $R_{i-1}, R_i$ and $T_i$. We are primarily interested in describing pairs of non-adjacent vertices one from each of $R_{i-1}$ and $R_i$ that can be completed to such a triple, as the choice of the vertex of $T_i$ will rarely conflict with the choices at other vertices in $W$.

With this in mind, call a pair $\{p,q\}$ with $p\in R_{i-1}$ and
$q\in R_i$ \emph{usable at $v_i$} if $\{p,q,x\}$ is independent for some
$x\in T_i$. A vertex of $R_{i-1}\cup R_i$ is \emph{available at $v_i$} if it
belongs to a pair usable at $v_i$.  Moreover, for $z\in T_i$, such a pair is \emph{usable at $v_i$ avoiding $z$} if
$\{p,q,x\}$ is independent for some $x\in T_i\setminus\{z\}$. A vertex of
$R_{i-1}\cup R_i$ is \emph{available at $v_i$ avoiding $z$} if it belongs to a
pair usable at $v_i$ avoiding $z$.

Our next lemma uses the catalogue of neighborhoods of vertices in $V_9 \setminus P$ to obtain detailed information about usable pairs at $v_i$. 

\begin{lemma}[computer-assisted]\label{mace:lem:triple-catalogue}
Let $i\in \{0,1,2,3\}$ be such that $R_{i-1}$ and $R_i$ are edges.
Throughout the statement, usability and availability refer to $v_i$.
Then the following hold.
\begin{enumerate}
\item\label{mace:cat:exist}
Some pair is usable. If $E(R_{i-1},R_i)\ne\varnothing$, then a pair
$\{p,q\}$ with $p\in R_{i-1}$ and $q\in R_i$ is usable if and only if
$pq\notin E(G)$.
\item\label{mace:cat:unavailable}
If $p\in R_{i-1}$ is not available, then $d_{G_{v_i}}(p)=4$, and either $p$
is complete to $R_i$ and anticomplete to $T_i$, or $p$ is anticomplete to
$R_i$ and has exactly two neighbors in $T_i$, and its nonneighbor in $T_i$
is complete to $R_i$ and anticomplete to $R_{i-1}$.
\item\label{mace:cat:complete}
If $p\in R_{i-1}$ is complete to $R_i$, then $\{p\}\cup R_i$ is anticomplete
to $T_i$, and $\bar p$ has at most one neighbor in $T_i$.
\item\label{mace:cat:one}
If $E(R_{i-1},R_i)=\{pq\}$, where $p\in R_{i-1}$ and $q\in R_i$, then
$T_i$ is anticomplete to $\{p,q\}$, at most one of $\bar p,\bar q$ has a
neighbor in $T_i$, and there are at most two edges between
$R_{i-1}\cup R_i$ and $T_i$. The usable pairs are the three pairs other
than $\{p,q\}$.
\item\label{mace:cat:matching}
If $E(R_{i-1},R_i)$ consists of two disjoint edges, then $T_i$ is
anticomplete to $R_{i-1}\cup R_i$, and the usable pairs are the two pairs
$\{p,q\}$ with $p\in R_{i-1}$, $q\in R_i$ and $pq\notin E(G)$.
\item\label{mace:cat:zero}
If $E(R_{i-1},R_i)=\varnothing$ and some pair is not usable, then one of
the following holds:
\begin{enumerate}[label=\textup{(\alph*)},ref=\arabic{enumi}\alph*]
\item\label{mace:cat:zero-unique}
Exactly one pair $\{p,q\}$, with $p\in R_{i-1}$ and $q\in R_i$, is not
usable; $\{\bar p,\bar q\}$ is anticomplete to $T_i$; and one of $p,q$ has
two neighbors in $T_i$, while the other has the remaining vertex of $T_i$
as its only neighbor in $T_i$.
\item\label{mace:cat:zero-complete}
Some vertex of $T_i$ is complete to one of $R_{i-1},R_i$ and anticomplete
to the other.
\end{enumerate}
\item\label{mace:cat:full}
If every vertex of $R_{i-1}\cup R_i$ is available but some pair is not usable, then
either exactly two pairs are usable and~(\ref{mace:cat:matching}) applies, or
exactly three pairs are usable and~(\ref{mace:cat:one})
or~(\ref{mace:cat:zero-unique}) applies.
\item\label{mace:cat:single}
If $\{p,q\}$, with $p\in R_{i-1}$ and $q\in R_i$, is the only usable pair,
then $T_i$ is anticomplete to $R_{i-1}\cup R_i$, and $E(R_{i-1},R_i)$
consists of the three edges other than $pq$.
\item\label{mace:cat:avoid}
If $z\in T_i$ satisfies $d_{G_{v_i}}(z)\le3$, then some pair is usable
avoiding $z$, and at most one vertex $p\in R_{i-1}\cup R_i$ with
$d_{G_{v_i}}(p)\le3$ is not available avoiding $z$. If such a vertex
exists, then $d_{G_{v_i}}(z)=2$.
\end{enumerate}
The same statements hold with $R_{i-1}$ and $R_i$ interchanged.
\end{lemma}

\begin{proof}
By \cref{mace:thm:structure}, $v_{i-1}$ and $v_{i+1}$ are nonadjacent
vertices of degree two in $G_{v_i}$, with respective neighborhoods
$R_{i-1}$ and $R_i$, and the remaining vertices form the triangle $T_i$.
By \cref{nb:catalogue}, $G_{v_i}$ is isomorphic to a graph
$H\in\{H_1,\ldots,H_{18}\}$. Thus it suffices to perform a finite check
(Check~B.5) on the $93$ unordered pairs $\{r,s\}$ of nonadjacent vertices
of degree two in these graphs for which $N_H(r)$ and $N_H(s)$ are
disjoint edges and $V(H)\setminus(\{r,s\}\cup N_H(r)\cup N_H(s))$ is a triangle.
The program verifies each of the
statements~(\ref{mace:cat:exist})--(\ref{mace:cat:avoid}) for all $93$ pairs.
\end{proof}


We will often use the following simplified consequence of \cref{mace:lem:triple-catalogue}.

\begin{lemma}\label{mace:lem:ridge-triples}
Suppose that $R_{i-1}$ and $R_i$ are edges. Then \begin{enumerate} \item\label{mace:ridge:exist} some pair is usable at
$v_i$; \item\label{mace:ridge:left} every vertex of $R_{i-1}$ with at most one neighbor in
$R_i\cup T_i$ is available at $v_i$; and \item\label{mace:ridge:right} every vertex of $R_i$ with at most
one neighbor in $R_{i-1}\cup T_i$ is available at $v_i$.
\end{enumerate}
\end{lemma}

\begin{proof}
Assertion~(\ref{mace:ridge:exist}) follows from
\cref{mace:lem:triple-catalogue}(\ref{mace:cat:exist}).
For~(\ref{mace:ridge:left}), a vertex $p\in R_{i-1}$ is adjacent in $G_{v_i}$ to $v_{i-1}$ and $\bar p$, not to
$v_{i+1}$, and to its neighbors in $R_i\cup T_i$. If it has at most one
neighbor in $R_i\cup T_i$, then $d_{G_{v_i}}(p)\le3$, and $p$ is available by
\cref{mace:lem:triple-catalogue}(\ref{mace:cat:unavailable}). The
same argument proves~(\ref{mace:ridge:right}) for vertices of $R_i$.
\end{proof}

\subsection{Global restrictions}\label{mace:sec:global}

In this subsection we will use the results of Subsection~\ref{mace:sec:local} to further restrict the global structure of the neighborhood of $W$. We start by showing that all ridges are edges. 

\begin{lemma}\label{mace:thm:all-ridges}
	Every ridge is an edge.
\end{lemma}

\begin{figure}[htbp]
	\centering
\begin{tikzpicture}[
  x=1cm,y=1cm,line cap=round,line join=round,
  every node/.style={font=\small},
  vertex/.style={circle,fill=black,inner sep=0pt,minimum size=3.8pt},
  edge/.style={draw=black!80,line width=.6pt},
  nonedge/.style={draw=black!65,line width=.6pt,
    dash pattern=on 3pt off 2.5pt},
  independent/.style={line width=.7pt},
  setlabel/.style={font=\normalsize,inner sep=1pt}
]
  \coordinate (v0) at (0,1.65);
  \coordinate (v1) at (1.65,0);
  \coordinate (v2) at (0,-1.65);
  \coordinate (v3) at (-1.65,0);
  \coordinate (a0) at (1,2.60);
  \coordinate (b0) at (1.90,1.90);
  \coordinate (a1) at (1.90,-1.90);
  \coordinate (b1) at (1,-2.60);
  \coordinate (a2) at (-1,-2.60);
  \coordinate (b2) at (-1.90,-1.90);
  \coordinate (a3) at (-1.90,1.90);
  \coordinate (b3) at (-1,2.60);

  \foreach \i/\angle in {0/0,1/-90,2/-180,3/-270} {
    \begin{scope}[rotate=\angle]
      \coordinate (t\i a) at (-.55,3.95);
      \coordinate (t\i b) at (.55,3.95);
      \coordinate (t\i c) at (0,3.40);
      \fill[black!5] (t\i a) -- (t\i b) -- (t\i c) -- cycle;
    \end{scope}
  }

  \path[independent,draw=blue!65!black,fill=blue!9,rounded corners=10pt]
    (-1.40,3.12) -- (1.22,3.12) -- (2.55,1.95)
    -- (2.10,1.42) -- (-1.40,2.24) -- cycle;
  \path[independent,draw=orange!75!black,fill=orange!12,
    rotate around={33.37:(2.925,-1.225)}]
    (2.925,-1.225) ellipse[x radius=1.80,y radius=.52];
  \path[independent,draw=green!45!black,fill=green!9,rounded corners=10pt]
    (-1.40,-2.25) -- (1.40,-2.25) -- (1.40,-2.95)
    -- (.25,-3.85) -- (-.25,-3.85) -- (-1.40,-2.95) -- cycle;
  \path[independent,draw=violet!70!black,fill=violet!10,
    rounded corners=10pt]
    (-2.25,2.20) -- (-1.60,2.20) -- (-2.10,.55)
    -- (-2.10,-.55) -- (-1.60,-2.20) -- (-2.25,-2.20)
    -- (-4.05,0) -- cycle;

  \foreach \i/\j in {0/1,1/2,2/3,3/0} {
    \draw[edge,line width=1.3pt] (v\i) -- (v\j);
    \draw[edge] (v\i) -- (a\i) -- (v\j);
    \draw[edge] (v\i) -- (b\i) -- (v\j);
  }
  \foreach \i in {0,1,2,3} {
    \draw[edge] (t\i a) -- (t\i b) -- (t\i c) -- cycle;
    \foreach \p in {a,b,c} {\draw[edge] (v\i) -- (t\i\p);}
  }

  \draw[nonedge] (a0) -- (b0);
  \foreach \i in {1,2,3} {\draw[edge] (a\i) -- (b\i);}
  \foreach \p in {a,b} {
    \foreach \q in {a,b} {\draw[nonedge] (\p0) -- (\q3);}
  }
  \draw[nonedge] (a1) -- (t1b);
  \draw[nonedge] (b1) -- (a2) -- (t2c) -- (b1);
  \draw[nonedge] (a3) .. controls (-2.30,1) and (-2.30,-1) .. (b2);
  \draw[nonedge] (a3) -- (t3c) -- (b2);

  \foreach \i in {0,1,2,3} {
    \foreach \p in {v,a,b} {\node[vertex] at (\p\i) {};}
    \foreach \p in {a,b,c} {\node[vertex] at (t\i\p) {};}
  }

  \begin{scope}[every node/.style={font=\small,inner sep=1pt}]
  \node[below=3pt] at (v0) {$v_0$};
  \node[left=3pt]  at (v1) {$v_1$};
  \node[above=3pt] at (v2) {$v_2$};
  \node[right=3pt] at (v3) {$v_3$};
  \node[above=3pt] at (a0) {$a_0$};
  \node[right=3pt,fill=blue!9] at (b0) {$b_0$};
  \node[right=3pt,fill=orange!12] at (a1) {$a_1$};
  \node[below=3pt] at (b1) {$b_1$};
  \node[below=3pt] at (a2) {$a_2$};
  \node[left=3pt]  at (b2) {$b_2$};
  \node[left=3pt]  at (a3) {$a_3$};
  \node[above=3pt] at (b3) {$b_3$};
  \node[right=3pt] at (t1b) {$x$};
  \node[below=3pt] at (t2c) {$z_2$};
  \node[left=3pt]  at (t3c) {$z_3$};
  \end{scope}

  \node at (0,4.27) {$T_0$};
  \node at (4.27,.18) {$T_1$};
  \node at (0,-4.27) {$T_2$};
  \node at (-4.27,-.18) {$T_3$};
  \node[setlabel,text=blue!65!black] at (1.20,3.40) {$I_0$};
  \node[setlabel,text=orange!75!black] at (3.40,-2.05) {$I_1$};
  \node[setlabel,text=green!45!black] at (-1.50,-3.50) {$I_2$};
  \node[setlabel,text=violet!70!black] at (-3.40,2.05) {$I_3$};
\end{tikzpicture}
	\caption{Independent sets in the proof of \cref{mace:thm:all-ridges} contradicting \cref{nb:cycle-extension} when exactly one ridge is a  nonedge.}
	\label{fig:one-nonedge} 
\end{figure}
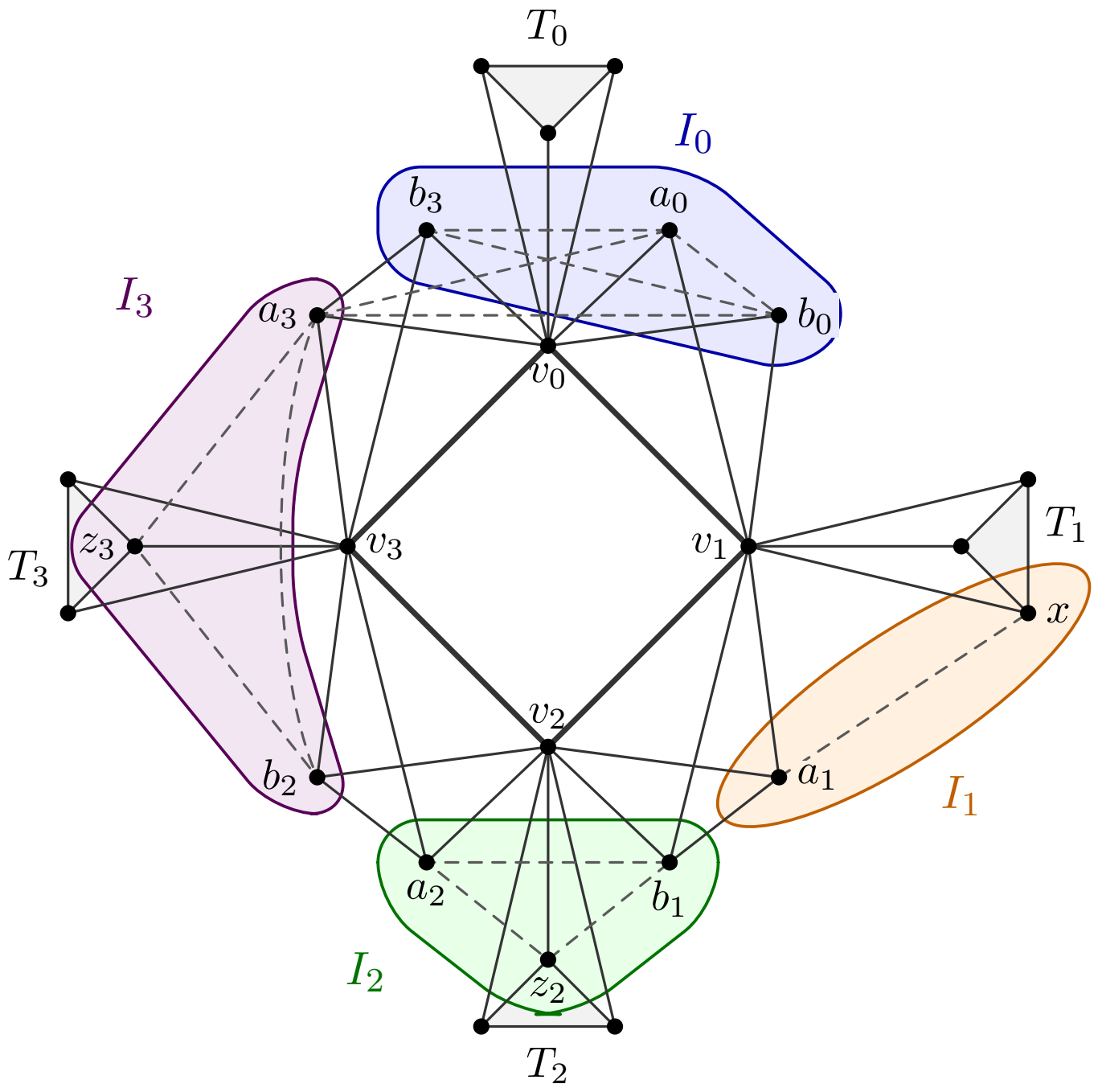

\begin{proof}
Suppose first that two ridges are nonedges. By
\cref{mace:lem:nonedge-local}(1) they are not consecutive, so by
symmetry $R_0$ and $R_2$ are nonedges, and $R_1$ and $R_3$ are edges.
Applying \cref{mace:lem:nonedge-local}(1) with $i=0$ and $i=2$, we see
that $R_3$ is anticomplete to $R_0\cup T_3$ and $R_1$ is anticomplete to
$R_2\cup T_1$. Choose distinct vertices $x\in T_1$ and $y\in T_3$, and let
\[
 I_0=R_0\cup\{a_3\},\qquad I_1=\{a_1,x\},\qquad
 I_2=R_2\cup\{b_1\},\qquad I_3=\{b_3,y\}.
\]
(See Figure~\ref{fig:two-nonedges}.) 
These sets are independent, and by \cref{mace:thm:structure} they are
pairwise disjoint and satisfy $I_j\subseteq N(v_j)\setminus W$. The triple
$I_j$ contributes $2$ to the sum in \cref{nb:cycle-extension} at $v_j$
for $j\in\{0,2\}$. At $v_1$, the sets $I_0\supseteq R_0$ and $I_1$ contribute
$1$ each, and at $v_3$, the sets $I_2\supseteq R_2$ and $I_3$ contribute $1$
each. This contradicts \cref{nb:cycle-extension}.

 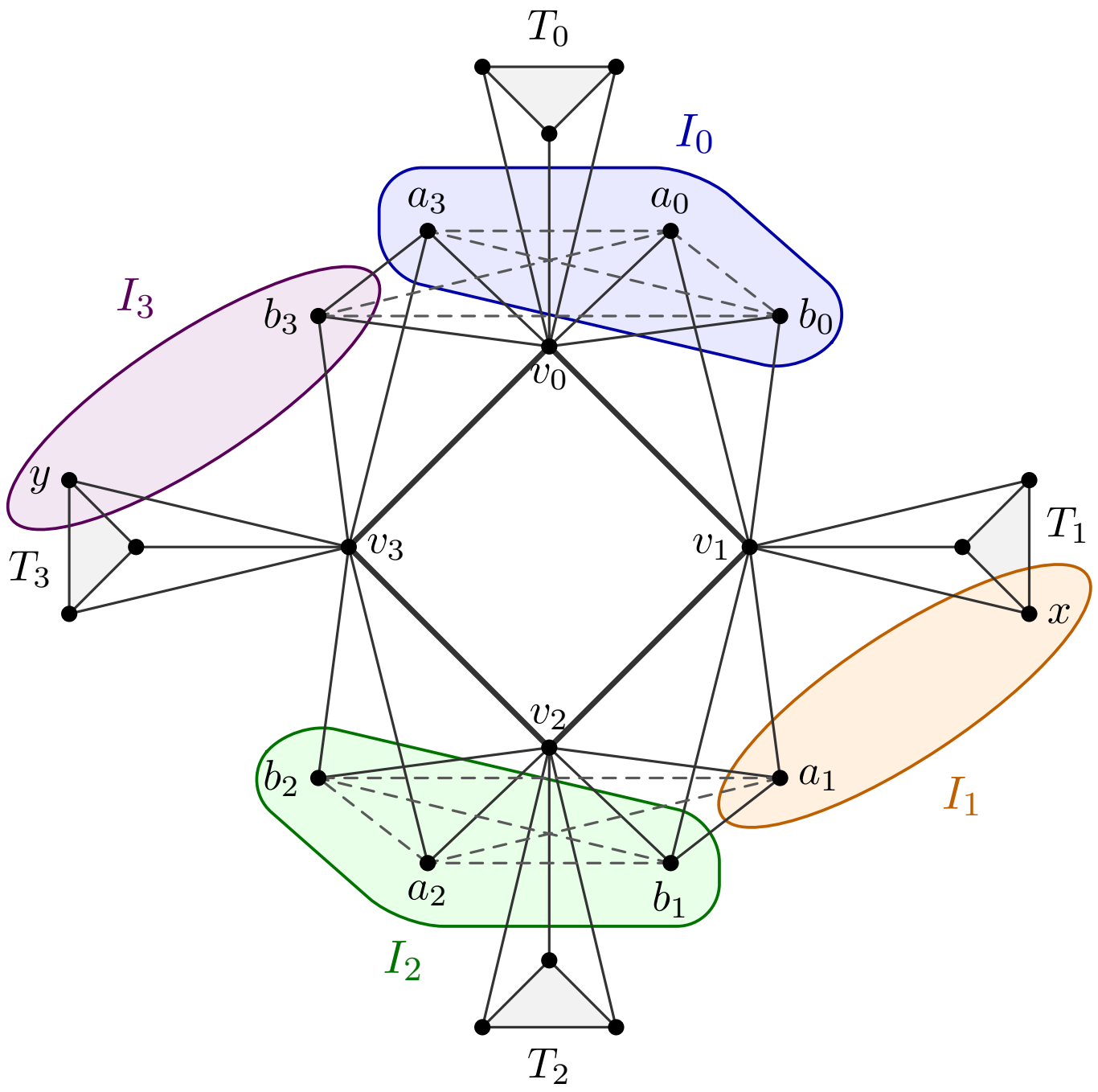
\begin{figure}[H]
	\centering
\begin{tikzpicture}[
  x=1cm,y=1cm,line cap=round,line join=round,
  every node/.style={font=\small},
  vertex/.style={circle,fill=black,inner sep=0pt,minimum size=3.8pt},
  edge/.style={draw=black!80,line width=.6pt},
  nonedge/.style={draw=black!65,line width=.6pt,
    dash pattern=on 3pt off 2.5pt},
  independent/.style={line width=.7pt},
  setlabel/.style={font=\normalsize,inner sep=1pt}
]
  \coordinate (v0) at (0,1.65);
  \coordinate (v1) at (1.65,0);
  \coordinate (v2) at (0,-1.65);
  \coordinate (v3) at (-1.65,0);
  \coordinate (a0) at (1,2.60);
  \coordinate (b0) at (1.90,1.90);
  \coordinate (a1) at (1.90,-1.90);
  \coordinate (b1) at (1,-2.60);
  \coordinate (a2) at (-1,-2.60);
  \coordinate (b2) at (-1.90,-1.90);
  \coordinate (a3) at (-1,2.60);
  \coordinate (b3) at (-1.90,1.90);

  \foreach \i/\angle in {0/0,1/-90,2/-180,3/-270} {
    \begin{scope}[rotate=\angle]
      \coordinate (t\i a) at (-.55,3.95);
      \coordinate (t\i b) at (.55,3.95);
      \coordinate (t\i c) at (0,3.40);
      \fill[black!5] (t\i a) -- (t\i b) -- (t\i c) -- cycle;
    \end{scope}
  }

  \path[independent,draw=blue!65!black,fill=blue!9,rounded corners=10pt]
    (-1.40,3.12) -- (1.22,3.12) -- (2.55,1.95)
    -- (2.10,1.42) -- (-1.40,2.24) -- cycle;
  \path[independent,draw=green!45!black,fill=green!9,rounded corners=10pt]
    (1.40,-3.12) -- (-1.22,-3.12) -- (-2.55,-1.95)
    -- (-2.10,-1.42) -- (1.40,-2.24) -- cycle;
  \path[independent,draw=orange!75!black,fill=orange!12,
    rotate around={33.37:(2.925,-1.225)}]
    (2.925,-1.225) ellipse[x radius=1.80,y radius=.52];
  \path[independent,draw=violet!70!black,fill=violet!10,
    rotate around={33.37:(-2.925,1.225)}]
    (-2.925,1.225) ellipse[x radius=1.80,y radius=.52];

  \foreach \i/\j in {0/1,1/2,2/3,3/0} {
    \draw[edge,line width=1.3pt] (v\i) -- (v\j);
    \draw[edge] (v\i) -- (a\i) -- (v\j);
    \draw[edge] (v\i) -- (b\i) -- (v\j);
  }
  \foreach \i in {0,1,2,3} {
    \draw[edge] (t\i a) -- (t\i b) -- (t\i c) -- cycle;
    \foreach \p in {a,b,c} {\draw[edge] (v\i) -- (t\i\p);}
  }

  \draw[edge] (a1) -- (b1);
  \draw[edge] (a3) -- (b3);
  \draw[nonedge] (a0) -- (b0);
  \draw[nonedge] (a2) -- (b2);
  \foreach \p in {a,b} {
    \foreach \q in {a,b} {
      \draw[nonedge] (\p0) -- (\q3);
      \draw[nonedge] (\p1) -- (\q2);
    }
  }

  \foreach \i in {0,1,2,3} {
    \foreach \p in {v,a,b} {\node[vertex] at (\p\i) {};}
    \foreach \p in {a,b,c} {\node[vertex] at (t\i\p) {};}
  }

  \begin{scope}[every node/.style={font=\small,inner sep=1pt}]
  \node[below=3pt] at (v0) {$v_0$};
  \node[left=3pt]  at (v1) {$v_1$};
  \node[above=3pt] at (v2) {$v_2$};
  \node[right=3pt] at (v3) {$v_3$};
  \node[above=3pt] at (a0) {$a_0$};
  \node[right=3pt] at (b0) {$b_0$};
  \node[right=3pt] at (a1) {$a_1$};
  \node[below=3pt] at (b1) {$b_1$};
  \node[below=3pt] at (a2) {$a_2$};
  \node[left=3pt]  at (b2) {$b_2$};
  \node[above=3pt] at (a3) {$a_3$};
  \node[left=3pt]  at (b3) {$b_3$};
  \node[right=3pt] at (t1b) {$x$};
  \node[left=3pt]  at (t3b) {$y$};
  \end{scope}

  \node at (0,4.27) {$T_0$};
  \node at (4.27,.18) {$T_1$};
  \node at (0,-4.27) {$T_2$};
  \node at (-4.27,-.18) {$T_3$};
  \node[setlabel,text=blue!65!black] at (1.20,3.40) {$I_0$};
  \node[setlabel,text=orange!75!black] at (3.40,-2.05) {$I_1$};
  \node[setlabel,text=green!45!black] at (-1.20,-3.40) {$I_2$};
  \node[setlabel,text=violet!70!black] at (-3.40,2.05) {$I_3$};
\end{tikzpicture}
	\caption{Independent sets in the proof of \cref{mace:thm:all-ridges} contradicting \cref{nb:cycle-extension} when two ridges  are nonedges.}
	\label{fig:two-nonedges} 
\end{figure}

Suppose now that $R_0$ is the only nonedge. By \cref{mace:lem:nonedge-local}(1),
$R_3$ is anticomplete to $R_0$ and $R_1$ is anticomplete to $R_0\cup T_1$.
Let $S_2$ and $S_3$ be the sets of vertices of $R_2$ available at $v_2$ and
at $v_3$, respectively. Both are nonempty by
\cref{mace:lem:ridge-triples}(\ref{mace:ridge:exist}). By \cref{mace:lem:two-triangles},
every $p\in R_2$ has at most one neighbor in $R_1\cup T_2$ or at most one
neighbor in $R_3\cup T_3$, so $p \in S_2\cup S_3$ by
\cref{mace:lem:ridge-triples}(\ref{mace:ridge:left})--(\ref{mace:ridge:right}). Thus $S_2\cup S_3=R_2$, and we can
assume $a_2 \in S_2$ and $b_2 \in S_3$, and that $\{b_1,a_2\}$ is usable at $v_2$  and $\{b_2,a_3\}$ is usable at $v_3$. We obtain independent triples
\[
 I_2=\{b_1,a_2,z_2\}\quad\text{and}\quad I_3=\{b_2,a_3,z_3\},
 \qquad z_2\in T_2,\ z_3\in T_3.
\]
Choose $x\in T_1\setminus\{z_3\}$, and let $I_0=R_0\cup\{b_3\}$ and
$I_1=\{a_1,x\}$. (See Figure~\ref{fig:one-nonedge}.) These sets are independent. By
\cref{mace:thm:structure} and the choice of $x$, the four sets are
pairwise disjoint, and $I_j\subseteq N(v_j)\setminus W$ for each $j$. The
triples $I_0,I_2,I_3$ contribute $2$ at their own vertices $v_0,v_2,v_3$, and
at $v_1$ the sets $I_0\supseteq R_0$ and $I_1$ contribute $1$ each. This
contradicts \cref{nb:cycle-extension}.
\end{proof}

From now on all four ridges are edges. In particular, \cref{mace:lem:two-triangles,mace:lem:ridge-triples} apply for every $i$.


Our next goal is to establish that the triangles $T_i$ are pairwise disjoint. First we need the following easy observation, which will allow us to apply \cref{mace:lem:triple-catalogue}(9) to the common vertex of opposite triangles.

\begin{lemma}\label{mace:lem:shared}
	If $z\in T_i\cap T_{i+2}$, then $d_{G_{v_i}}(z)\le3$ and $d_{G_{v_{i+2}}}(z)\le3$.
\end{lemma}

\begin{proof}
	The vertex $z$ is adjacent to $v_i$ and $v_{i+2}$, and not to $v_{i+1}$ by
	\cref{mace:thm:structure}. Hence $v_iv_{i+1}v_{i+2}zv_i$ is an induced
	four-cycle. If $d_{G_{v_i}}(z)=t(v_iz) \geq 4$ then we would contradict
	\cref{lem:fourtri} for the edge $v_iz$; similarly for $v_{i+2}z$.
\end{proof}

\begin{lemma}\label{mace:thm:disjoint-triangles}
The sets $T_0,T_1,T_2,T_3$ are pairwise disjoint.
\end{lemma}

\begin{proof}
By \cref{mace:thm:structure} it suffices to show that
$T_i\cap T_{i+2}=\varnothing$. Suppose, by symmetry, that $z\in T_0\cap T_2$.
By \cref{mace:lem:shared}, $d_{G_{v_0}}(z)\le3$ and $d_{G_{v_2}}(z)\le3$, so
\cref{mace:lem:triple-catalogue}(\ref{mace:cat:avoid}) applies at $v_0$ and at $v_2$. If
$d_{G_{v_i}}(z)=2$, then the neighbors of $z$ in $G_{v_i}$ are the two other vertices
of $T_i$, so $z$ is anticomplete to $R_{i-1}\cup R_i$. We call a vertex
$p\in R_{i-1}\cup R_i$ \emph{deficient at $v_i$} if $d_{G_{v_i}}(p)\le3$ and $p$
is not available at $v_i$ avoiding $z$.

\begin{claim}\label{mace:clm:deficient-ridge}
If $z$ is anticomplete to $R_1$, then some
vertex of $R_0$ is deficient at $v_0$.
\end{claim}

\begin{proof}
Suppose not. We first find an independent triple
$\{b_0,a_1,x\}$ with $x\in T_1$ such that $a_0$ is available at $v_0$
avoiding $z$, after possibly renaming vertices within $R_0$ and $R_1$. If both vertices of
$R_0$ are available at $v_0$ avoiding $z$, take any usable pair at $v_1$, which exists by 
\cref{mace:lem:ridge-triples}(\ref{mace:ridge:exist}), and name its vertices $b_0$ and $a_1$.
Otherwise, by \cref{mace:lem:triple-catalogue}(\ref{mace:cat:avoid}), exactly one vertex
of $R_0$, say $a_0$, is available at $v_0$ avoiding $z$. 

Since $b_0$ is not
deficient, $d_{G_{v_0}}(b_0)=4$; as $b_0$ is adjacent to $v_1$ and $a_0$ and not
to $v_3$, it has two neighbors in $R_3\cup T_0$. By
\cref{mace:lem:two-triangles}, $b_0$ has at most one neighbor in
$R_1\cup T_1$, and by \cref{mace:lem:ridge-triples}(\ref{mace:ridge:left}) it is available at
$v_1$; name the other vertex of a usable pair containing it $a_1$.

Since $a_0$ is available at $v_0$ avoiding $z$, there are $a_3\in R_3$ and
$y\in T_0\setminus\{z\}$ such that $\{a_0,a_3,y\}$ is independent. Let
$D=\{v_0,v_1,v_2\}$ and
\[
 I_0=\{a_0,a_3,y\},\qquad I_1=\{b_0,a_1,x\},\qquad I_2=\{v_3,b_1,z\}.
\]
The set $I_2$ is independent since $z$ is anticomplete to $R_1$ and $v_3$ has
no neighbor in $R_1\cup T_0$. By \cref{mace:thm:structure} and since
$y\ne z$, the three sets are pairwise disjoint, and
$I_j\subseteq N(v_j)\setminus D$ for $j=0,1,2$. Apply
\cref{lem:traces} to $D$ and the sets $\{v_j\}\cup I_j$. Each $I_j$
saves two colors at $v_j$, and $\{v_3,z\}\subseteq I_2\cap N(v_0)$ saves one
more at $v_0$. The vertices $v_0,v_1,v_2$ have $8,7$ and $8$ neighbors outside $D$,  respectively,
so $f(v_0)\ge2$, $f(v_1)\ge2$ and $f(v_2)\ge1$. Since $G[D]$ is the path
$v_2v_1v_0$, \cref{lem:choosable}(2) gives a contradiction. This proves
the claim.
\end{proof}

By \cref{mace:lem:shared}, $z$ has at most one neighbor in
$R_1\cup R_2$, since its two other neighbors in $G_{v_2}$ lie in $T_2$. By 
symmetry, we may assume that $z$ is
anticomplete to $R_1$. By \cref{mace:clm:deficient-ridge}, some vertex of $R_0$ is deficient at
$v_0$, so $d_{G_{v_0}}(z)=2$ by \cref{mace:lem:triple-catalogue}(\ref{mace:cat:avoid}), and
$z$ is anticomplete to $R_3\cup R_0$. Applying \cref{mace:clm:deficient-ridge} after the rotation
$v_i\mapsto v_{i+2}$, we find, since $z$ is anticomplete to $R_3$, a vertex
of $R_2$ that is deficient at $v_2$; hence $d_{G_{v_2}}(z)=2$ and $z$ is
anticomplete to $R_1\cup R_2$. Finally, applying \cref{mace:clm:deficient-ridge} after the
symmetry $v_i\mapsto v_{-i}$, we find, since $z$ is anticomplete to $R_2$, a
vertex of $R_3$ that is deficient at $v_0$. Together with the deficient
vertex of $R_0$, this contradicts \cref{mace:lem:triple-catalogue}(\ref{mace:cat:avoid}).
\end{proof}

\subsection{Forcing edges between triangles}\label{mace:sec:forcing}

We use the following
direct consequence of \cref{lem:triangles} several times.

\begin{lemma}\label{mace:eq:no-join}
For distinct $i,j\in \{0,1,2,3\}$, no vertex set of
size two in $T_j$ is complete to $T_i$.
\end{lemma}
\begin{proof}
If $\{y,y'\}\subseteq T_j$ was complete to $T_i$, then $v_j$, the
third vertex of $T_j$ and the three vertices of $T_i$ would be five common
neighbors of $y$ and $y'$.
\end{proof}

Our next technical lemma forces edges between the triangles  $T_i$ under fairly mild conditions on adjacency and availability of ridge vertices.  Once enough edges  are forced,  \cref{mace:eq:no-join} provides the contradiction we seek.

\begin{lemma}\label{mace:lem:force-adjacent}
Let $p\in R_{i-1}$ and $q\in R_i$ be nonadjacent. Then the following hold.
\begin{enumerate}[label=\textup{(\alph*)},ref=\alph*]
\item\label{mace:force:forward}
If $\bar p$ is available at $v_{i-1}$, then $T_i\setminus N(\{p,q\})$ is
complete to $T_{i+1}\setminus N(\{p,q\})$.
\item\label{mace:force:backward}
If $\bar q$ is available at $v_{i+1}$, then $T_i\setminus N(\{p,q\})$ is
complete to $T_{i-1}\setminus N(\{p,q\})$.
\end{enumerate}
\end{lemma}

\begin{figure}[H]
\centering
\begin{tikzpicture}[
  x=1cm,y=1cm,line cap=round,line join=round,
  every node/.style={font=\small},
  vertex/.style={circle,fill=black,inner sep=0pt,minimum size=3.8pt},
  edge/.style={draw=black!80,line width=.6pt},
  nonedge/.style={draw=black!65,line width=.6pt,
    dash pattern=on 3pt off 2.5pt},
  branchset/.style={line width=.7pt,rounded corners=10pt},
  setlabel/.style={font=\normalsize,inner sep=1pt}
]
  \coordinate (v0) at (0,1.65);
  \coordinate (v1) at (1.65,0);
  \coordinate (v2) at (0,-1.65);
  \coordinate (v3) at (-1.65,0);
  \coordinate (a0) at (1,2.60);
  \coordinate (b0) at (1.90,1.90);
  \coordinate (a1) at (1.90,-1.90);
  \coordinate (b1) at (1,-2.60);
  \coordinate (a2) at (-1,-2.60);
  \coordinate (b2) at (-1.90,-1.90);
  \coordinate (a3) at (-1,2.60);
  \coordinate (b3) at (-1.90,1.90);

  \foreach \i/\angle in {0/0,1/-90,2/-180,3/-270} {
    \begin{scope}[rotate=\angle]
      \coordinate (t\i a) at (-.55,3.95);
      \coordinate (t\i b) at (.55,3.95);
      \coordinate (t\i c) at (0,3.40);
      \fill[black!5] (t\i a) -- (t\i b) -- (t\i c) -- cycle;
    \end{scope}
  }

  \path[branchset,draw=blue!65!black,fill=blue!9]
    (-1.40,2.95) -- (-.40,3.75) -- (.40,3.75) -- (1.40,2.95)
    -- (1.40,2.25) -- (.35,1.05) -- (-.35,1.05)
    -- (-1.40,2.25) -- cycle;
  \path[branchset,rounded corners=4pt,draw=orange!75!black,fill=orange!12]
    (1.52,2.25) -- (2.40,2.25) -- (2.40,.55)
    -- (3.78,.45) -- (3.78,-.45) -- (2.40,-.55)
    -- (2.40,-2.25) -- (1.58,-2.25) -- (1.25,-1.90)
    -- (.48,-2.05) -- (.42,-3.75) -- (-.42,-3.75)
    -- (-.48,-2.05) -- (-2.10,-.10) -- (-2.10,.40)
    -- (-1.60,.50) -- (-.15,-1.10) -- (.15,-1.10)
    -- (1.25,.05) -- (1.52,.55) -- cycle;

  \foreach \i/\j in {0/1,1/2,2/3,3/0} {
    \draw[edge,line width=1.3pt] (v\i) -- (v\j);
    \draw[edge] (v\i) -- (a\i) -- (v\j);
    \draw[edge] (v\i) -- (b\i) -- (v\j);
    \draw[edge] (a\i) -- (b\i);
  }
  \foreach \i in {0,1,2,3} {
    \draw[edge] (t\i a) -- (t\i b) -- (t\i c) -- cycle;
    \foreach \p in {a,b,c} {\draw[edge] (v\i) -- (t\i\p);}
  }

  \draw[nonedge] (a3) -- (a0) -- (t0c) -- (a3);
  \draw[nonedge] (b0) .. controls (2.65,1) and (2.65,-1) .. (a1);
  \draw[nonedge] (b0) -- (t1c) -- (a1);
  \draw[nonedge] (a1) .. controls (1.95,-2.85) and (.85,-3.45) .. (t2c);
  \draw[nonedge] (t2c) -- (b0);
  \draw[nonedge] (t1c) .. controls (3.55,-2.25) and (1.55,-3.80) .. (t2c);

  \foreach \i in {0,1,2} {
    \draw[fill=white,draw=black,line width=.6pt] (v\i) circle[radius=4.2pt];
  }
  \foreach \i in {0,1,2,3} {
    \foreach \p in {v,a,b} {\node[vertex] at (\p\i) {};}
    \foreach \p in {a,b,c} {\node[vertex] at (t\i\p) {};}
  }

  \begin{scope}[every node/.style={font=\small,inner sep=1pt}]
  \node[below=6pt] at (v0) {$v_0$};
  \node[below right=6pt] at (v1) {$v_1$};
  \node[above=6pt] at (v2) {$v_2$};
  \node[right=3pt] at (v3) {$v_3$};
  \node[above=3pt,fill=blue!9] at (a0) {$a_0$};
  \node[right=3pt,fill=orange!12] at (b0) {$b_0$};
  \node[right=3pt,fill=orange!12] at (a1) {$a_1$};
  \node[below=3pt] at (b1) {$b_1$};
  \node[below=3pt] at (a2) {$a_2$};
  \node[left=3pt] at (b2) {$b_2$};
  \node[above=3pt,fill=blue!9] at (a3) {$a_3$};
  \node[left=3pt] at (b3) {$b_3$};
  \node[right=3pt,fill=blue!9] at (t0c) {$x$};
  \node[above=3pt,fill=orange!12] at (t1c) {$y$};
  \node[left=3pt,fill=orange!12] at (t2c) {$z$};
  \end{scope}

  \node at (0,4.27) {$T_0$};
  \node at (4.27,.18) {$T_1$};
  \node at (0,-4.27) {$T_2$};
  \node at (-4.27,-.18) {$T_3$};
  \node[setlabel,text=blue!65!black] at (-1.40,3.65) {$B_0$};
  \node[setlabel,text=orange!75!black] at (2.95,-2.80) {$B_1$};
\end{tikzpicture}
\caption{The sets $B_0$ and $B_1$ in the proof of \cref{mace:lem:force-adjacent}(\ref{mace:force:forward}). Ringed vertices form $D=\{v_0,v_1,v_2\}$.}
\label{fig:force-adjacent}
\end{figure}
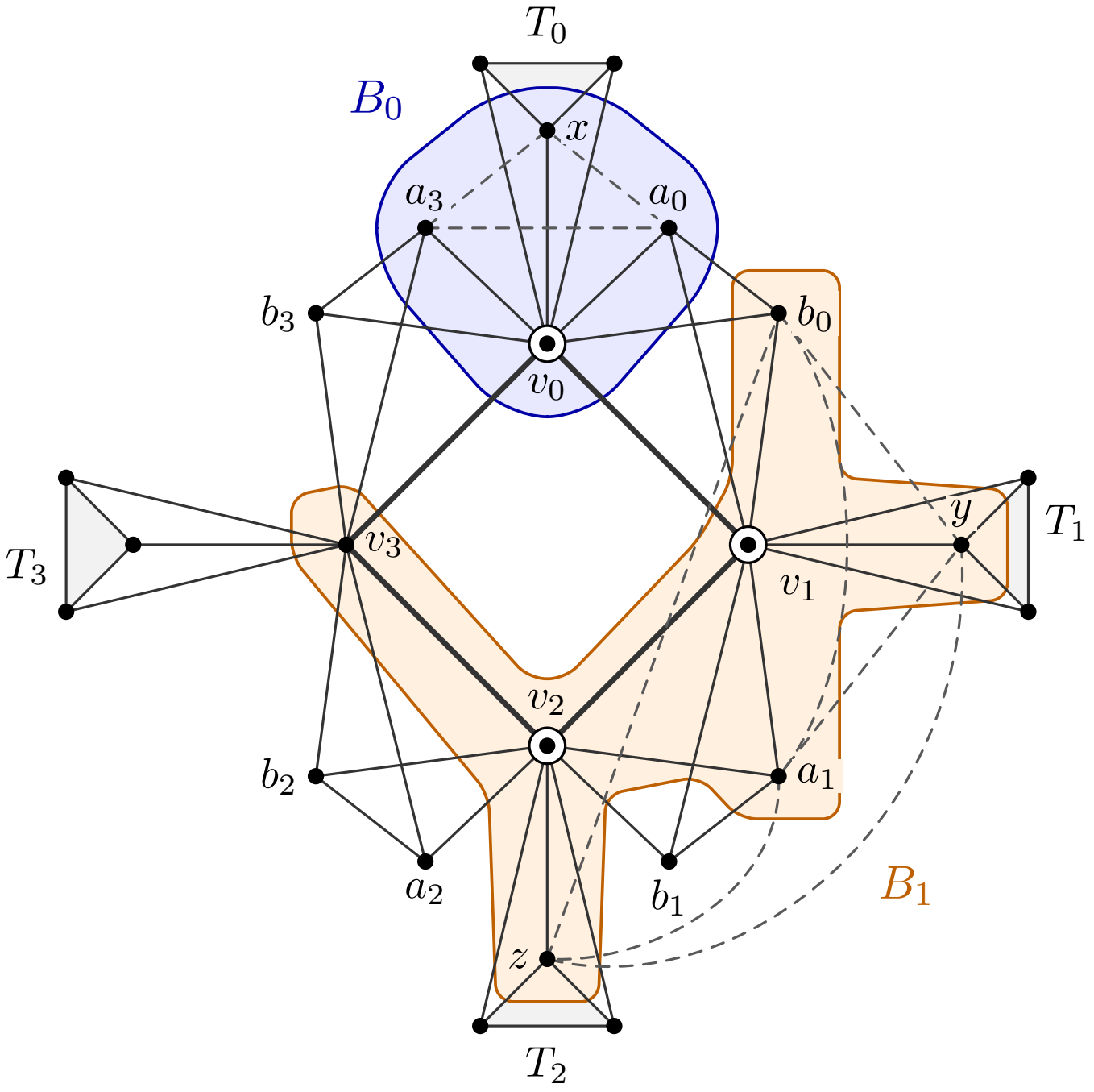

\begin{proof}
We prove~(\ref{mace:force:forward}); part~(\ref{mace:force:backward}) follows by symmetry.
By symmetry, $i=1$, $p=b_0$ and $q=a_1$. Since $a_0$ is available at $v_0$,
there are $a_3\in R_3$ and $x\in T_0$ such that $\{a_0,a_3,x\}$ is
independent. Suppose that $y\in T_1\setminus N(\{b_0,a_1\})$ and
$z\in T_2\setminus N(\{b_0,a_1\})$ are nonadjacent. Let $D=\{v_0,v_1,v_2\}$,
\[
 B_0=\{v_0,a_3,a_0,x\}\qquad\text{and}\qquad
 B_1=\{v_1,v_2,v_3,b_0,a_1,y,z\}.
\]
These sets are shown in Figure~\ref{fig:force-adjacent} and are disjoint. The graph $G[B_0]$ is a star with center $v_0$, and
$G[B_1]$ is connected, since it contains the path $v_1v_2v_3$ and each of
$b_0,a_1,y,z$ is adjacent to $v_1$ or $v_2$. The set $B_0\setminus D$ is
independent by the choice of $a_3$ and $x$. The set
$B_1\setminus D=\{v_3,b_0,a_1,y,z\}$ is independent: $v_3$ has no neighbor in
$\{b_0,a_1,y,z\}$ by \cref{mace:thm:structure} and
\cref{mace:thm:disjoint-triangles}, $b_0a_1\notin E(G)$, the vertices
$y,z$ are not adjacent to $b_0,a_1$, and $yz\notin E(G)$.

Apply \cref{lem:traces}. The set $B_0\setminus D$ has $3,1,0$ vertices
in $N(v_0),N(v_1),N(v_2)$, and $B_1\setminus D$ has $2,3,3$, namely
$\{v_3,b_0\}$, $\{b_0,a_1,y\}$ and $\{v_3,a_1,z\}$. Hence the savings at
$v_0,v_1,v_2$ are at least $3,2,2$. As $v_0,v_1,v_2$ have $8,7,8$ neighbors
outside $D$, we obtain $f(v_0)\ge2$, $f(v_1)\ge2$ and $f(v_2)\ge1$, and
\cref{lem:choosable}(2), applied to the path $v_2v_1v_0$, gives a
contradiction.
\end{proof}

The next lemma establishes two technical claims about sparsity of the graph between ridges and triangles. In particular, (\ref{mace:three:triples}) shows that we can always find three out of four independent triples that we aim for.

\begin{lemma}\label{mace:lem:three-corners}
The following hold.
\begin{enumerate}
\item\label{mace:three:triangle}
For every $i$, every vertex of $T_i$ has at most one neighbor in $R_{i-1}$
and at most one neighbor in $R_i$.
\item\label{mace:three:triples}
For every $i$, there are pairwise disjoint independent triples $I_{i-1}$,
$I_i$ and $I_{i+1}$ such that $I_j$ has one vertex in each of $R_{j-1}$,
$R_j$ and $T_j$ for $j\in\{i-1,i,i+1\}$.
\end{enumerate}
\end{lemma}

\begin{proof}
We first prove a  weakening of (\ref{mace:three:triples}).

\begin{claim}\label{mace:clm:distinct-available}
For every $i$, there are distinct vertices
of $R_i$ such that one is available at $v_i$ and the other is available at
$v_{i+1}$.
\end{claim}

\begin{proof}
Let $S$ and $S'$ be the sets of vertices of $R_i$
available at $v_i$ and at $v_{i+1}$, respectively. Both sets are nonempty by
\cref{mace:lem:ridge-triples}(\ref{mace:ridge:exist}). If the claim fails, then $S=S'=\{p\}$ for
some $p\in R_i$. Thus $\bar p$ is available neither at $v_i$ nor at
$v_{i+1}$, and, by \cref{mace:lem:ridge-triples}(\ref{mace:ridge:left})--(\ref{mace:ridge:right}), it has at least two
neighbors in $R_{i-1}\cup T_i$ and at least two neighbors in
$R_{i+1}\cup T_{i+1}$, contrary to \cref{mace:lem:two-triangles}. This
proves the claim.
\end{proof}

We now prove~(\ref{mace:three:triangle}).  By
symmetry, we may assume for a contradiction that some $z\in T_1$ is complete to
$R_1$. In $G_{v_1}$, the vertex $z$ is adjacent to both vertices of $R_1$ and
to the two other vertices of $T_1$. As $d_{G_{v_1}}(z)=t(v_1z)\le4$ by
\cref{lem:triangles}, these are all the neighbors of $z$ in $G_{v_1}$.
Hence $z$ is anticomplete to $R_0$, and $t(v_1z)=4$. Suppose that $z$ has a
neighbor $x\in R_3\cup T_0$. By \cref{mace:thm:structure}, $x$ is not
adjacent to $v_1$ and $z$ is not adjacent to $v_0$, so $v_1v_0xz$ is an
induced four-cycle containing the edge $v_1z$, contrary to
\cref{lem:fourtri}. Hence $z$ is anticomplete to $R_3\cup T_0$.

By \cref{mace:clm:distinct-available}, applied with $i=3$, there is $p_3\in R_3$ such that $p_3$ is
available at $v_0$ and $\bar p_3$ is available at $v_3$. Choose $p_0\in R_0$
and $x\in T_0$ such that $\{p_3,p_0,x\}$ is independent. As $p_3$ and $p_0$
are nonadjacent and $\bar p_3$ is available at $v_3$,
\cref{mace:lem:force-adjacent}(\ref{mace:force:forward}), applied with
$i=0$, $p=p_3$ and $q=p_0$, shows that $T_0\setminus N(\{p_3,p_0\})$ is
complete to $T_1\setminus N(\{p_3,p_0\})$. The first set contains $x$, and
the second contains $z$, since $z$ is anticomplete to $R_3\cup R_0$. Hence
$xz\in E(G)$, contrary to $z$ being anticomplete to $T_0$. This
proves~(\ref{mace:three:triangle}).

Finally, we prove~(\ref{mace:three:triples}). By symmetry, let $i=3$. In this
part of the proof, a \emph{triple at $v_j$} is an independent set with one
vertex in each of $R_{j-1}$, $R_j$ and $T_j$. By
\cref{mace:thm:structure} and
\cref{mace:thm:disjoint-triangles}, triples at $v_2$, $v_3$ and $v_0$
are pairwise disjoint if the triples at $v_2$ and $v_3$ use distinct vertices
of $R_2$, and the triples at $v_3$ and $v_0$ use distinct vertices of $R_3$.
Let $Q_2\subseteq R_2$ be the set of vertices available at $v_2$, and let
$Q_3\subseteq R_3$ be the set of vertices available at $v_0$; both sets are
nonempty by \cref{mace:lem:ridge-triples}(\ref{mace:ridge:exist}). Suppose that $\{p,q\}$ is a
pair usable at $v_3$, where $p\in R_2$ and $q\in R_3$, such that
$\bar p\in Q_2$ and $\bar q\in Q_3$. Then a triple at $v_2$ containing
$\bar p$, a triple at $v_3$ containing $p$ and $q$, and a triple at $v_0$
containing $\bar q$ are as required. We call such a pair \emph{good}, and we
suppose for a contradiction that no good pair exists.

If $Q_2=R_2$ and $Q_3=R_3$, then every pair usable at $v_3$ is good, and
such a pair exists by \cref{mace:lem:ridge-triples}(\ref{mace:ridge:exist}). Suppose next that
$|Q_2|=1$, say $Q_2=\{a_2\}$, and $Q_3=R_3$. Since $b_2$ is not available at
$v_2$, \cref{mace:lem:ridge-triples}(\ref{mace:ridge:right}) shows that $b_2$ has at least two
neighbors in $R_1\cup T_2$. Hence, by \cref{mace:lem:two-triangles},
$b_2$ has at most one neighbor in $R_3\cup T_3$, and so, by
\cref{mace:lem:ridge-triples}(\ref{mace:ridge:left}), it is available at $v_3$. Every pair
usable at $v_3$ that contains $b_2$ is then good, since $\bar b_2=a_2\in Q_2$
and $Q_3=R_3$. The case $Q_2=R_2$ and $|Q_3|=1$ is symmetric. Hence we may
assume that $Q_2=\{a_2\}$ and $Q_3=\{a_3\}$.

As in the previous paragraph, $b_2$ has at most one neighbor in
$R_3\cup T_3$. Symmetrically, since $b_3$ is not available at $v_0$, by \cref{mace:lem:ridge-triples}(\ref{mace:ridge:left}) it has at
least two neighbors in $R_0\cup T_0$, and therefore at most one neighbor in
$R_2\cup T_3$. If $b_2b_3\notin E(G)$, then, as $|T_3|=3$, some vertex of
$T_3$ is adjacent to neither $b_2$ nor $b_3$; thus $\{b_2,b_3\}$ is usable at
$v_3$, and it is good. Hence $b_2b_3\in E(G)$. Consequently, $b_2$ is
anticomplete to $\{a_3\}\cup T_3$, and $b_3$ is anticomplete to
$\{a_2\}\cup T_3$.

Since $b_3$ is not available at $v_0$,
\cref{mace:lem:triple-catalogue}(\ref{mace:cat:unavailable}) shows that
either $b_3$ is complete to $R_0$ and anticomplete to $T_0$, or some vertex of
$T_0$ is complete to $R_0$. The latter is impossible
by~(\ref{mace:three:triangle}). Hence $b_3$ is complete to $R_0$, and
\cref{mace:lem:triple-catalogue}(\ref{mace:cat:complete}) shows that
$a_3$ has at most one neighbor in $T_0$. Symmetrically, by
\cref{mace:lem:triple-catalogue}(\ref{mace:cat:unavailable})
and~(\ref{mace:cat:complete}) with $R_1$ and $R_2$ interchanged, and
by~(\ref{mace:three:triangle}), $b_2$ is complete to $R_1$, and $a_2$ has at most one neighbor in $T_2$.

The adjacencies and nonadjacencies established so far are illustrated in
Figure~\ref{fig:three-corners}.
\begin{figure}[H]
\centering
\begin{tikzpicture}[
  x=1cm,y=1cm,rotate=-90,line cap=round,line join=round,
  every node/.style={font=\small},
  vertex/.style={circle,fill=black,inner sep=0pt,minimum size=3.8pt},
  edge/.style={draw=black!80,line width=.6pt},
  nonedge/.style={draw=black!65,line width=.6pt,
    dash pattern=on 3pt off 2.5pt},
  ridge/.style={draw=black!25,fill=black!3,line width=.4pt}
]
  \coordinate (v0) at (0,1);
  \coordinate (v3) at (-.9,0);
  \coordinate (a0) at (.35,1.95);
  \coordinate (b0) at (1.20,1.30);
  \coordinate (a1) at (1.20,-1.30);
  \coordinate (b1) at (.35,-1.95);
  \coordinate (a2) at (-.55,-2.05);
  \coordinate (b2) at (-1.85,-1.55);
  \coordinate (a3) at (-.55,2.05);
  \coordinate (b3) at (-1.85,1.55);
  \foreach \x/\y/\angle in {.775/1.625/-37.4,.775/-1.625/37.4} {
    \path[ridge,rotate around={\angle:(\x,\y)}]
      (\x,\y) ellipse[x radius=.76,y radius=.28];
  }
  \foreach \y/\angle in {1.8/21.04,-1.8/-21.04} {
    \path[ridge,rotate around={\angle:(-1.2,\y)}]
      (-1.2,\y) ellipse[x radius=.90,y radius=.28];
  }

  \foreach \i/\angle in {0/0,3/-270} {
    \begin{scope}[rotate=\angle]
      \coordinate (t\i a) at (-.52,3.55);
      \coordinate (t\i b) at (.52,3.55);
      \coordinate (t\i c) at (0,2.85);
      \fill[black!5] (t\i a) -- (t\i b) -- (t\i c) -- cycle;
    \end{scope}
    \draw[edge] (t\i a) -- (t\i b) -- (t\i c) -- cycle;
  }

  \foreach \i in {0,1,2,3} {\draw[edge] (a\i) -- (b\i);}
  \foreach \p in {a,b} {
    \draw[edge] (b3) -- (\p0);
    \draw[edge] (b2) -- (\p1);
  }
  \draw[edge,line width=1.1pt] (b2) -- (b3);
  \draw[nonedge] (b2) -- (a3);
  \draw[nonedge] (b3) -- (a2);

  \draw[edge,line width=1.1pt] (v0) -- (b3);
  \draw[edge] (v0) -- (v3) -- (b3);
  \foreach \p in {a3,a0,b0} {\draw[edge] (v0) -- (\p);}
  \draw[edge] (v0) .. controls (.05,1.90) and (-.05,2.80) .. (t0a);
  \draw[edge] (v0) -- (t0c);
  \draw[edge] (v0) .. controls (.65,1.60) and (.90,2.80) .. (t0b);
  \draw[nonedge] (v0) -- (b2);

  \foreach \p in {a,b,c} {
    \draw[nonedge] (b3) -- (t3\p);
    \draw[nonedge] (b2) -- (t3\p);
  }

  \foreach \i in {0,3} {\node[vertex] at (v\i) {};}
  \foreach \i in {0,1,2,3} {
    \foreach \p in {a,b} {\node[vertex] at (\p\i) {};}
  }
  \foreach \i in {0,3} {
    \foreach \p in {a,b,c} {\node[vertex] at (t\i\p) {};}
  }
  \begin{scope}[every node/.style={font=\small,inner sep=1pt}]
    \node[below left=3pt] at (v0) {$v_0$};
    \node[right=4pt] at (v3) {$v_3$};
    \node[right=4pt] at (a0) {$a_0$};
    \node[below=4pt] at (b0) {$b_0$};
    \node[below=4pt] at (a1) {$a_1$};
    \node[left=4pt] at (b1) {$b_1$};
    \node[below left=3pt] at (a2) {$a_2$};
    \node[above=4pt,fill=white] at (b2) {$b_2$};
    \node[below right=3pt] at (a3) {$a_3$};
    \node[above=4pt,fill=white] at (b3) {$b_3$};
    \node at (0,3.88) {$T_0$};
    \node at (-3.88,0) {$T_3$};
  \end{scope}
\end{tikzpicture}
\caption{Established adjacencies and non-adjacencies in the middle of the proof of \cref{mace:lem:three-corners}(\ref{mace:three:triples}).}
\label{fig:three-corners}
\end{figure}
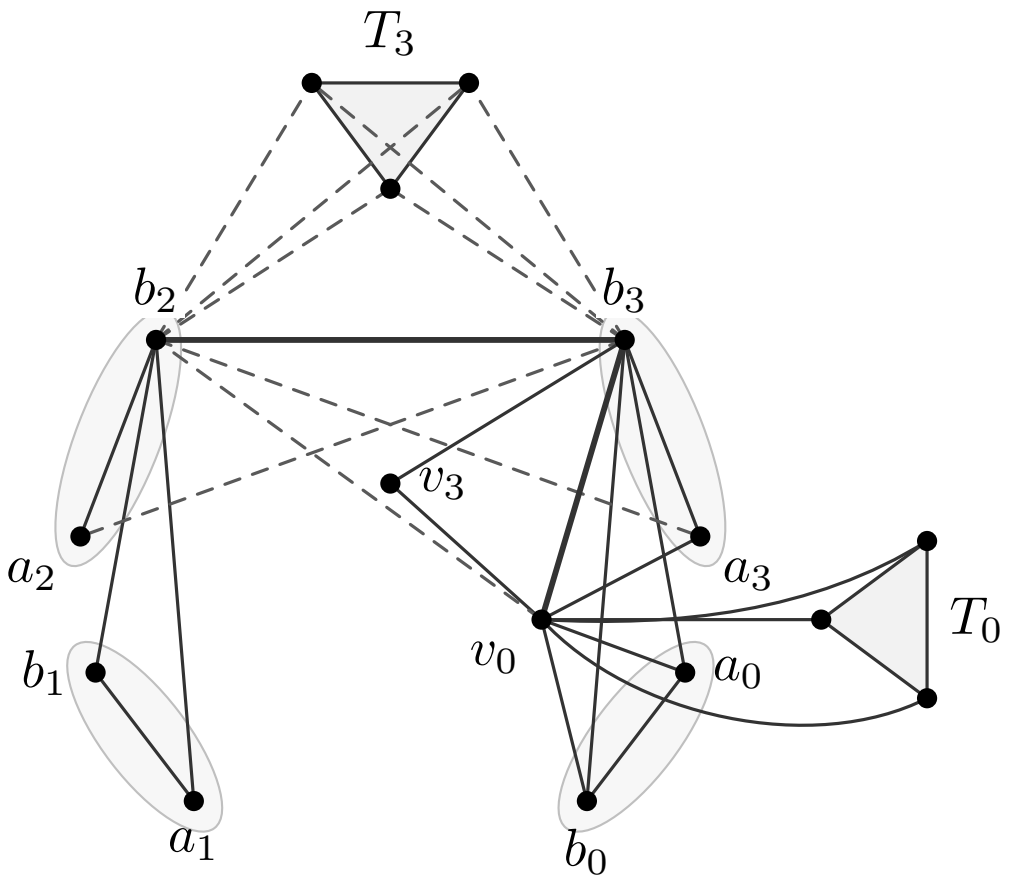

As $b_3$ is complete to $R_0$, the vertices $v_3,a_3,a_0,b_0$ are common
neighbors of $v_0$ and $b_3$. If $b_2$ had a neighbor $z_0\in T_0$, then
$v_0z_0b_2b_3$ would be a four-cycle containing the edge $v_0b_3$; by
\cref{mace:thm:structure}, $z_0$ and $b_2$ are not among these four
common neighbors, contrary to \cref{lem:fourtri}. Hence $b_2$ is
anticomplete to $T_0$. Symmetrically, as $b_2$ is complete to $R_1$, the
vertices $v_3,a_2,a_1,b_1$ are common neighbors of $v_2$ and $b_2$, and $b_3$
is anticomplete to $T_2$. Altogether, $b_2$ is anticomplete to $T_3\cup T_0$,
and $b_3$ is anticomplete to $T_2\cup T_3$.

The vertices $a_2$ and $b_3$ are nonadjacent, and $\bar b_3=a_3$ is available
at $v_0$. Thus \cref{mace:lem:force-adjacent}(\ref{mace:force:backward}),
applied with $i=3$, $p=a_2$ and $q=b_3$, shows that
$T_3\setminus N(\{a_2,b_3\})$ is complete to $T_2\setminus N(\{a_2,b_3\})$.
As $b_3$ is anticomplete to $T_2\cup T_3$, this means that $T_3\setminus
N(a_2)$ is complete to $T_2\setminus N(a_2)$. Similarly, $b_2$ and $a_3$ are
nonadjacent, and $\bar b_2=a_2$ is available at $v_2$. Thus
\cref{mace:lem:force-adjacent}(\ref{mace:force:forward}), applied with
$i=3$, $p=b_2$ and $q=a_3$, shows that $T_3\setminus N(\{b_2,a_3\})$ is
complete to $T_0\setminus N(\{b_2,a_3\})$. As $b_2$ is anticomplete to
$T_3\cup T_0$, this means that $T_3\setminus N(a_3)$ is complete to
$T_0\setminus N(a_3)$.

Now $E(R_2,R_3)$ consists of $b_2b_3$ and possibly $a_2a_3$. Hence, by
\cref{mace:lem:triple-catalogue}(\ref{mace:cat:one})
or~(\ref{mace:cat:matching}), applied at $v_3$, at least one of $a_2$ and
$a_3$ is anticomplete to $T_3$. If $a_2$ is anticomplete to $T_3$, then $T_3$
is complete to $T_2\setminus N(a_2)$; if $a_3$ is anticomplete to $T_3$, then
$T_3$ is complete to $T_0\setminus N(a_3)$. Since $a_2$ has at most one
neighbor in $T_2$ and $a_3$ has at most one neighbor in $T_0$, each of these
two sets has at least two vertices. In either case, we obtain a contradiction
to \cref{mace:eq:no-join}.
\end{proof}

The next two steps in our case analysis ensure that there are not too few edges between consecutive ridges. 

\begin{lemma}\label{mace:thm:positive-crossings}
For every $i$, $\e(R_i,R_{i+1})\ge1$.
\end{lemma}

\begin{proof}
Suppose, by symmetry, that $E(R_0,R_1)=\varnothing$. By
\cref{mace:lem:three-corners}(\ref{mace:three:triples}) with $i=3$, there are
pairwise disjoint independent triples at $v_0,v_3,v_2$, where the triple at
$v_j$ has one vertex in each of $R_{j-1}$, $R_j$ and $T_j$. These use one vertex of $R_0$ and one vertex of
$R_1$; if the two remaining vertices formed a usable pair at $v_1$, we would
obtain a fourth triple, contrary to \cref{nb:cycle-extension}. Hence some
pair is not usable at $v_1$. Alternative~(\ref{mace:cat:zero-complete}) of
\cref{mace:lem:triple-catalogue} is excluded by
\cref{mace:lem:three-corners}(\ref{mace:three:triangle}),
so~(\ref{mace:cat:zero-unique}) applies. By symmetry we may assume that the only edges between
$R_0\cup R_1$ and $T_1=\{r,s,u_1\}$ are $a_0r$, $a_0s$ and $a_1u_1$, and
$\{a_0,a_1\}$ is the only pair that is not usable at $v_1$. Consequently,
every choice of disjoint triples at $v_0,v_3,v_2$ as above uses $b_0$ at $v_0$
and $b_1$ at $v_2$.

\begin{claim}\label{mace:clm:available}
 $a_0$ is available at $v_0$ and $a_1$ is available at $v_2$. 
\end{claim}

\begin{proof}
The
vertex $a_0$ has two neighbors in $T_1$, hence at most one in $R_3\cup T_0$ by
\cref{mace:lem:two-triangles}, and it is available at $v_0$ by
\cref{mace:lem:ridge-triples}(\ref{mace:ridge:right}).

Suppose that $a_1$ is not available at
$v_2$. By \cref{mace:lem:triple-catalogue}(\ref{mace:cat:unavailable})
and \cref{mace:lem:three-corners}(\ref{mace:three:triangle}), $a_1$ is
complete to $R_2$, and by
\cref{mace:lem:triple-catalogue}(\ref{mace:cat:complete}), $b_1$ has at
most one neighbor in $T_2$. Thus $v_1,b_1,a_2,b_2$ are common neighbors of
$v_2$ and $a_1$; applying \cref{lem:fourtri} to the paths $v_2zu_1a_1$,
$z\in T_2$, shows that $u_1$ is anticomplete to $T_2$. Also, $v_0,b_0,r,s$
are common neighbors of $v_1$ and $a_0$; applying \cref{lem:fourtri} to
the paths $v_1v_2za_0$, $z\in T_2$, shows that $a_0$ is anticomplete to $T_2$.
(In both cases, by \cref{mace:thm:structure}, the two inner vertices of
the path are not among the four common neighbors.)
As $b_0$ is available at $v_0$, \cref{mace:lem:force-adjacent}(\ref{mace:force:forward}), applied
with $i=1$ to the nonadjacent pair $a_0,b_1$, shows that $u_1\in T_1\setminus N(\{a_0,b_1\})$
is complete to the nonempty set $T_2\setminus N(\{a_0,b_1\})=T_2\setminus N(b_1)$,
a contradiction. Hence $a_1$ is available at $v_2$.
\end{proof}

Name the vertices of $R_2$ and $R_3$ so that the triples chosen above
at $v_0,v_3,v_2$ meet the ridges in the pairs
\[
 \{b_0,a_3\},\qquad \{b_3,b_2\},\qquad \{a_2,b_1\},
\]
respectively. The pair $\{a_0,a_3\}$ is not usable at $v_0$: otherwise
replacing the first triple would leave the pair $\{b_0,a_1\}$, which is
usable at $v_1$, and give four triples. As $a_0$ is available at $v_0$, the
pair $\{a_0,b_3\}$ is usable at $v_0$. Similarly, $\{a_1,a_2\}$ is not usable at
$v_2$ and $\{a_1,b_2\}$ is usable at $v_2$. In particular, all vertices of
$R_3$ are available at $v_0$ and all vertices of $R_2$ are available at
$v_2$.

\begin{claim}\label{mace:clm:unique-usable-pair}
$\{b_3,b_2\}$ is the only usable pair at $v_3$.
\end{claim}

\begin{proof}
A usable pair at
$v_3$ containing $a_3$ can be completed by the triple at $v_0$ through
$\{a_0,b_3\}$ and a triple at $v_2$ through the other vertex of $R_2$; a usable
pair at $v_3$ containing $a_2$ can be completed by the triple at $v_2$ through
$\{a_1,b_2\}$ and a triple at $v_0$ through the other vertex of $R_3$. In
either case the three triples use $a_0$ or $a_1$, so the two unused vertices
of $R_0\cup R_1$ form a usable pair at $v_1$, giving four triples. This proves
the claim.
\end{proof}

By \cref{mace:lem:triple-catalogue}(\ref{mace:cat:single}), $ E(R_2,R_3)=\{a_2a_3,a_2b_3,b_2a_3\},$ and $T_3$ is anticomplete to $R_2\cup R_3.$
In particular, the common neighbors of $v_3$ and $a_3$ are $v_0,b_3,a_2,b_2$, and
those of $v_3$ and $a_2$ are $v_2,b_2,a_3,b_3$.

We next analyze the neighborhood of $v_0$. All vertices of $R_3\cup R_0$ are available at
$v_0$, and $\{a_0,a_3\}$ is not usable there. By
\cref{mace:lem:triple-catalogue}(\ref{mace:cat:full}), either
$E(R_3,R_0)$ consists of $a_0a_3$ and possibly one disjoint edge
(cases~(\ref{mace:cat:one}) and~(\ref{mace:cat:matching})), or
$E(R_3,R_0)=\varnothing$ and~(\ref{mace:cat:zero-unique}) applies at $v_0$.
The latter is impossible: by
\cref{mace:lem:two-triangles}, $a_0$ (which has two neighbors in $T_1$)
and $a_3$, which has two neighbors in $R_2$, have at most one neighbor in
$R_3\cup T_0$ and in $R_0\cup T_0$, respectively,
whereas~(\ref{mace:cat:zero-unique}) implies that one vertex of the pair that
is not usable has two neighbors in the triangle.
Hence $a_0a_3\in E(G)$ and $a_0$ and $a_3$ are anticomplete to $T_0$. If $ya_0 \in E(G)$ for $y \in T_3$ then the path $v_3ya_0a_3$ contradicts
\cref{lem:fourtri}. Thus
$a_0$ is anticomplete to $T_3$. The pair $\{b_0,b_1\}$ is usable at $v_1$, so
$b_0$ is available at $v_1$. \cref{mace:lem:force-adjacent}(\ref{mace:force:backward}),
applied to the nonadjacent pair $a_0,b_3$, shows that $T_0\setminus N(b_3)$ is complete to $T_3$, since
$a_0$ and $b_3$ are anticomplete to $T_3$ and $a_0$ is anticomplete to $T_0$. 
By \cref{mace:eq:no-join}, $|T_0\setminus N(b_3)|\le1$, so $b_3$ has at least
two neighbors in $T_0$. By
\cref{mace:lem:triple-catalogue}(\ref{mace:cat:one})
and~(\ref{mace:cat:matching}), $E(R_3,R_0)=\{a_0a_3\}$, $b_3$
has exactly two neighbors in $T_0$, $b_0$ is anticomplete to $T_0$, and the
nonneighbor $u_0$ of $b_3$ in $T_0$ is complete to $T_3$.

We now analyze the neighborhood of $v_2$. Its structure will end up being symmetric to the neighborhood of $v_0$, but the symmetry is slightly broken, because of the adjacencies to $T_1$.  

All vertices of $R_1\cup R_2$ are available at
$v_2$, and $\{a_1,a_2\}$ is not usable there. As before,
\cref{mace:lem:triple-catalogue}(\ref{mace:cat:full}) leaves two cases.
If $E(R_1,R_2)=\varnothing$ and~(\ref{mace:cat:zero-unique}) applies at
$v_2$, then $a_2$, which has two
neighbors in $R_3$, has at most one neighbor in $R_1\cup T_2$ by
\cref{mace:lem:two-triangles}, so $a_1$ has two neighbors in $T_2$, $a_2$
has the third vertex $u$ of $T_2$ as its only neighbor in $T_2$, and $b_2$ is
anticomplete to $T_2$. The common neighbors of $v_2$ and $a_1$ are $v_1$,
$b_1$ and the two neighbors of $a_1$ in $T_2$. As before \cref{lem:fourtri}
implies that $a_1$ is
anticomplete to $T_3$. Similarly, as $a_2$ and $v_3$ have four common neighbors, if $u$ is adjacent to $y \in T_3$, then the path $v_3yua_2$  contradicts
\cref{lem:fourtri}. Thus $u$ is anticomplete to $T_3$. Since $b_1$ is
available at $v_1$, \cref{mace:lem:force-adjacent}(\ref{mace:force:forward}),
applied to the nonadjacent pair $a_1,b_2$, shows that $T_2\setminus N(\{a_1,b_2\})=\{u\}$ is complete
to $T_3\setminus N(\{a_1,b_2\})=T_3$, a contradiction. Hence $a_1a_2\in E(G)$
and $a_1$ is anticomplete to $T_2$. \cref{lem:fourtri} applied to the
edge $v_3a_2$ which lies in four triangles shows that $a_1$ is
anticomplete to $T_3$. The same application of
\cref{mace:lem:force-adjacent}(\ref{mace:force:forward}) to $\{a_1,b_2\}$ now shows that
$T_2\setminus N(b_2)$ is complete to $T_3$. As in the analysis of the neighborhood of $v_0$, it now follows that
$E(R_1,R_2)=\{a_1a_2\}$, $b_2$ has exactly two neighbors in
$T_2$, and the nonneighbor $u_2$ of $b_2$ in $T_2$ is complete to $T_3$.

\begin{figure}[!ht]
\centering
\begin{tikzpicture}[
  x=1.15cm,y=1.15cm,line cap=round,line join=round,
  every node/.style={font=\small},
  vertex/.style={circle,fill=black,inner sep=0pt,minimum size=4pt},
  scaffold/.style={draw=black!30,line width=.45pt},
  edge/.style={draw=black!80,line width=.7pt},
  nonedge/.style={draw=black!60,line width=.65pt,
    dash pattern=on 3pt off 2.5pt},
  independent/.style={draw=blue!65!black,line width=.8pt,
    dash pattern=on 3pt off 2.5pt},
  anticomplete/.style={draw=violet!80!black,fill=violet!12,
    line width=.9pt,dash pattern=on 3pt off 2pt},
  forced/.style={draw=orange!75!black,line width=1.05pt,
    preaction={draw=white,line width=2.5pt}},
  ridge/.style={draw=black!23,fill=black!3,line width=.4pt}
]
  \coordinate (v0) at (0,1.90);
  \coordinate (v1) at (1.90,0);
  \coordinate (v2) at (0,-1.90);
  \coordinate (v3) at (-1.90,0);
  \coordinate (a0) at (2.50,1.30);
  \coordinate (b0) at (1.20,2.90);
  \coordinate (a1) at (1.20,-2.90);
  \coordinate (b1) at (2.50,-1.30);
  \coordinate (a2) at (-1.20,-2.90);
  \coordinate (b2) at (-2.50,-1.30);
  \coordinate (a3) at (-1.20,2.90);
  \coordinate (b3) at (-2.50,1.30);
  \coordinate (u0) at (-.80,4.40);
  \coordinate (t0b) at (.80,4.40);
  \coordinate (t0c) at (0,3.70);
  \coordinate (u1) at (3.70,0);
  \coordinate (t1b) at (4.50,.80);
  \coordinate (t1c) at (4.50,-.80);
  \coordinate (u2) at (-.80,-4.40);
  \coordinate (t2b) at (.80,-4.40);
  \coordinate (t2c) at (0,-3.70);
  \coordinate (y) at (-4.70,.80);
  \coordinate (yp) at (-4.70,-.80);
  \coordinate (z) at (-3.80,0);

  \foreach \x/\y/\angle in {1.85/2.10/-50.9,1.85/-2.10/50.9,
      -1.85/-2.10/-50.9,-1.85/2.10/50.9} {
    \path[ridge,rotate around={\angle:(\x,\y)}]
      (\x,\y) ellipse[x radius=1.25,y radius=.30];
  }
  \path[anticomplete] (a3)
    .. controls (-.78,3.16) and (-.87,3.73) .. (-.94,4.27)
    .. controls (-.80,3.82) and (-.46,3.55) .. (-.12,3.57)
    .. controls (-.65,3.48) and (-.91,3.14) .. (a3) -- cycle;
  \path[anticomplete] (b0)
    .. controls (.78,3.16) and (.87,3.73) .. (.94,4.27)
    .. controls (.80,3.82) and (.46,3.55) .. (.12,3.57)
    .. controls (.65,3.48) and (.91,3.14) .. (b0) -- cycle;
  \path[anticomplete] (a3)
    .. controls (-2.00,2.25) and (-3.60,1.40) .. (-4.55,.94)
    .. controls (-4.03,1.04) and (-3.53,.65) .. (-3.64,.14)
    .. controls (-3.24,1.10) and (-2.05,2.14) .. (a3) -- cycle;
  \fill[black!5] (u0) -- (t0b) -- (t0c) -- cycle;
  \fill[black!5] (u1) -- (t1b) -- (t1c) -- cycle;
  \fill[black!5] (u2) -- (t2b) -- (t2c) -- cycle;
  \fill[black!5] (y) -- (yp) -- (z) -- cycle;

  \foreach \i/\j in {0/1,1/2,2/3,3/0} {
    \draw[scaffold,line width=1pt] (v\i) -- (v\j);
    \draw[scaffold] (v\i) -- (a\i) -- (v\j);
    \draw[scaffold] (v\i) -- (b\i) -- (v\j);
    \draw[scaffold] (a\i) -- (b\i);
  }
  \foreach \i in {0,1,2} {
    \draw[scaffold] (u\i) -- (t\i b) -- (t\i c) -- cycle;
    \draw[scaffold] (v\i) -- (u\i);
    \draw[scaffold] (v\i) -- (t\i b);
    \draw[scaffold] (v\i) -- (t\i c);
  }
  \draw[edge] (y) -- (yp) -- (z) -- cycle;
  \foreach \p in {y,yp,z} {\draw[edge] (v3) -- (\p);}

  \draw[edge] (a0) -- (b0);
  \foreach \p in {a0,b1,u1} {\draw[edge] (v1) -- (\p);}
  \draw[independent] (a0) -- (b1) -- (u1) -- cycle;

  \draw[nonedge] (a3) -- (b0);

  \foreach \p in {y,yp,z} {
    \draw[edge] (u0) -- (\p);
    \draw[edge] (u2) -- (\p);
  }

  \draw[forced] (b0) .. controls (-.80,2.20) and (-2.30,-.20) .. (y);
  \draw[forced] (b0) .. controls (1.20,-.60) and (-2.50,-.70) .. (yp);
  \draw[forced,line width=1.6pt] (y) -- (yp);

  \foreach \p in {v3,z,u0,u2,b0} {
    \draw[draw=orange!75!black,fill=white,line width=.85pt]
      (\p) circle[radius=4.5pt];
  }
  \foreach \i in {0,1,2,3} {
    \foreach \p in {v,a,b} {\node[vertex] at (\p\i) {};}
  }
  \foreach \p in {u0,t0b,t0c,u1,t1b,t1c,u2,t2b,t2c,y,yp,z} {
    \node[vertex] at (\p) {};
  }
  \foreach \p in {a0,b1,u1} {
    \node[vertex,fill=blue!65!black,minimum size=5pt] at (\p) {};
  }

  \begin{scope}[every node/.style={font=\small,inner sep=1pt}]
    \node[below=4pt] at (v0) {$v_0$};
    \node[left=4pt] at (v1) {$v_1$};
    \node[above=4pt] at (v2) {$v_2$};
    \node[right=7pt] at (v3) {$v_3$};
    \node[right=4pt,text=blue!65!black] at (a0) {$a_0$};
    \node[right=8pt] at (b0) {$b_0$};
    \node[below=4pt] at (a1) {$a_1$};
    \node[right=4pt,text=blue!65!black] at (b1) {$b_1$};
    \node[below=4pt] at (a2) {$a_2$};
    \node[right=4pt] at (b2) {$b_2$};
    \node[above left=4pt] at (a3) {$a_3$};
    \node[right=4pt] at (b3) {$b_3$};
    \node[above left=6pt] at (u0) {$u_0$};
    \node[below right=4pt,text=blue!65!black] at (u1) {$u_1$};
    \node[below left=6pt] at (u2) {$u_2$};
    \node[above left=4pt] at (y) {$y$};
    \node[below left=4pt] at (yp) {$y'$};
    \node at (-3.30,.18) {$z$};
    \node at (0,4.18) {$T_0$};
    \node at (4.87,0) {$T_1$};
    \node at (0,-4.77) {$T_2$};
    \node at (-4.39,0) {$T_3$};
  \end{scope}
\end{tikzpicture}
\caption{The final contradiction in the proof of
\cref{mace:thm:positive-crossings}.}
\label{fig:positive-crossings-contradiction}
\end{figure}
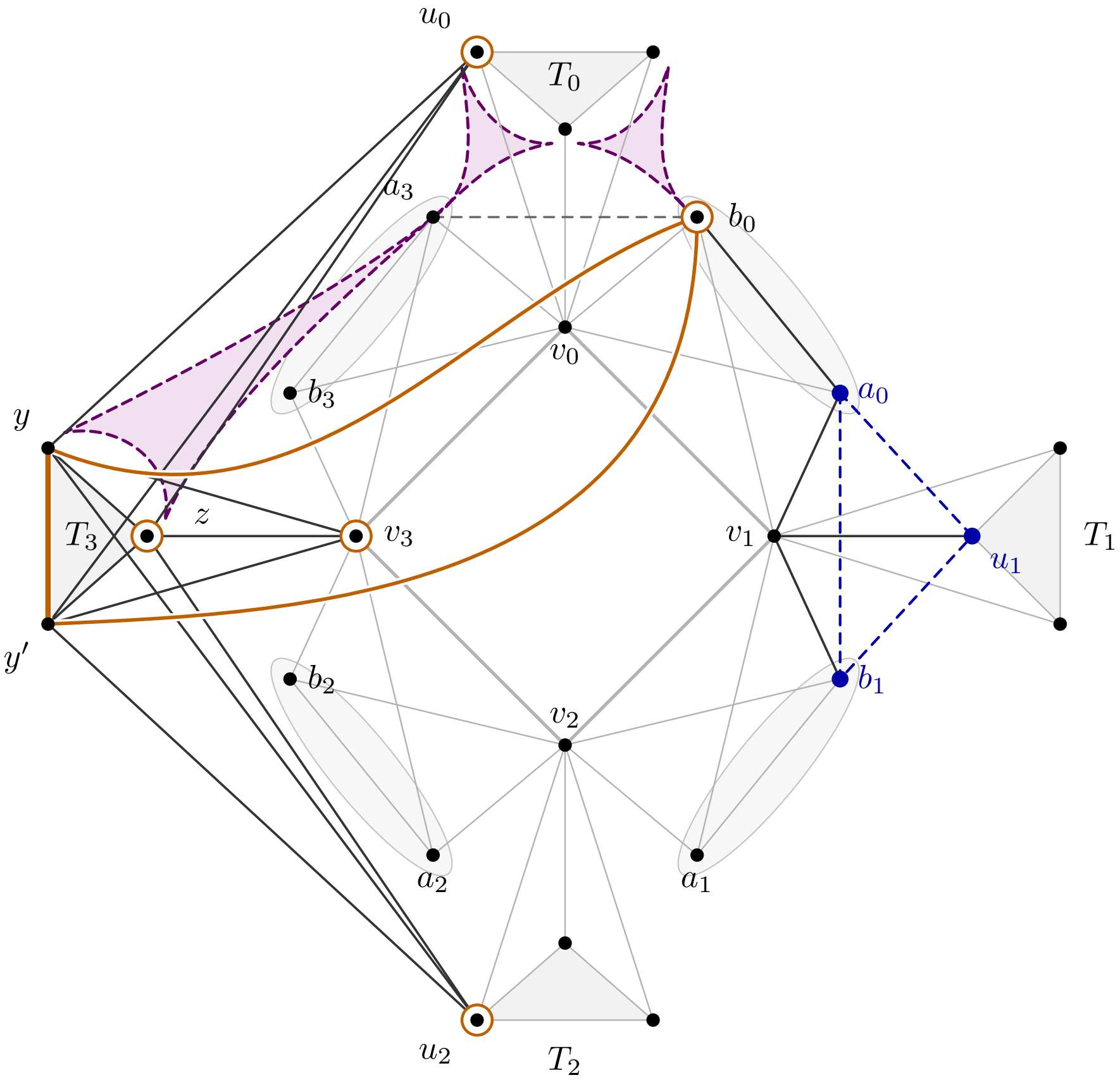

We now have enough information to obtain the final contradiction
(see Figure~\ref{fig:positive-crossings-contradiction}). The set $\{a_0,b_1,u_1\}$, indicated in blue in the figure, is independent, so $a_0$ is
available at $v_1$. The vertices $b_0$ and $a_3$ are nonadjacent and
anticomplete to $T_0$, and $a_3$ is anticomplete to $T_3$. (These non-adjacencies are indicated by light purple wedges with dashed borders.) By
\cref{mace:lem:force-adjacent}(\ref{mace:force:backward}), applied to the
pair $b_0,a_3$, the set $T_0$ is complete to
$T_3\setminus N(b_0)$. By \cref{mace:eq:no-join}, $b_0$ has two neighbors
$y,y'\in T_3$. Then $v_3$, the third vertex of $T_3$, $u_0$, $u_2$ and $b_0$
are five common neighbors of $y$ and $y'$, contrary to
\cref{lem:triangles}.
\end{proof}

\begin{lemma}\label{mace:thm:no-adjacent-single-crossings}
For every $i$, $\e(R_i,R_{i+1})+\e(R_{i+1},R_{i+2})\ge3$.
\end{lemma}

\begin{proof}
By \cref{mace:thm:positive-crossings} and symmetry, it suffices to
show that $\e(R_0,R_1)=\e(R_1,R_2)=1$ is impossible; suppose that it holds.
As in the proofs of \cref{mace:lem:three-corners}(\ref{mace:three:triples})
and \cref{mace:thm:positive-crossings}, a \emph{triple at $v_j$} is an independent set with one vertex in each of
$R_{j-1}$, $R_j$ and $T_j$. By \cref{mace:thm:structure} and
\cref{mace:thm:disjoint-triangles}, triples at distinct vertices of $W$
can meet only in the ridges, and by \cref{nb:cycle-extension} there are
no four pairwise disjoint triples, one at each vertex of $W$.
Since every set $E(R_i,R_{i+1})$ is nonempty by
\cref{mace:thm:positive-crossings},
\cref{mace:lem:triple-catalogue}(\ref{mace:cat:exist}) shows that a pair
$\{p,q\}$ with $p\in R_i$ and $q\in R_{i+1}$ is usable at $v_{i+1}$ if and only
if $pq\notin E(G)$.

\begin{claim}\label{mace:eq:adjacent-single-edges}
The edges in $E(R_0,R_1)$ and in $E(R_1,R_2)$ have the same end in $R_1$.
\end{claim}

\begin{proof}
Suppose not, and name the vertices so that $E(R_0,R_1)=\{a_0a_1\}$ and
$E(R_1,R_2)=\{b_1a_2\}$. By
\cref{mace:lem:three-corners}(\ref{mace:three:triples}) with $i=3$,
there are disjoint triples at $v_0$ and $v_3$. They leave a vertex $p\in R_0$
and a vertex $q\in R_2$ unused. Since $b_1$ has no neighbor in $R_0$ and $a_1$
has no neighbor in $R_2$, the pairs $\{p,b_1\}$ and $\{a_1,q\}$ are usable at
$v_1$ and $v_2$, respectively. Completing them to triples at $v_1$ and $v_2$,
we obtain four pairwise disjoint triples, a contradiction. This proves the
claim.
\end{proof}

By \cref{mace:eq:adjacent-single-edges}, we may assume that
$E(R_0,R_1)=\{a_0a_1\}$ and $E(R_1,R_2)=\{a_1a_2\}$.

\begin{claim}\label{mace:eq:outer-forcing}
Let $p\in R_3$. If $p$ has a nonneighbor in $R_0$, then $\bar pa_2\in E(G)$.
If $p$ has a nonneighbor in $R_2$, then $\bar pa_0\in E(G)$.
\end{claim}

\begin{proof}
Suppose that $pr\notin E(G)$ with $r\in R_0$, and that
$\bar pa_2\notin E(G)$. As $b_1$ has no neighbor in $R_0$ and
$a_1b_2\notin E(G)$, the pairs $\{p,r\}$, $\{\bar r,b_1\}$, $\{a_1,b_2\}$
and $\{a_2,\bar p\}$ are usable at $v_0,v_1,v_2,v_3$, respectively. These
pairs are pairwise disjoint, so they extend to four pairwise disjoint
triples, a contradiction. This proves the first implication. The second
follows by the symmetry interchanging $v_0\leftrightarrow v_3$ and
$v_1\leftrightarrow v_2$, together with the names $a_0,b_0$ and $a_2,b_2$;
it preserves the assumptions made so far. This proves the claim.
\end{proof}

Neither $R_3\cup R_0$ nor $R_2\cup R_3$ is a clique, as $G_{v_0}$ and $G_{v_3}$ are
$K_4$-free. Hence, by \cref{mace:eq:outer-forcing}, both $a_0$ and $a_2$ have
a neighbor in $R_3$: apply the first implication to a vertex of $R_3$ with a
nonneighbor in $R_0$, and the second to a vertex of $R_3$ with a nonneighbor
in $R_2$. Suppose that each has exactly one, and let $q$ be the
neighbor of $a_2$. As $\bar qa_2\notin E(G)$, the first implication of
\cref{mace:eq:outer-forcing}, applied to $p=q$, shows that $q$ is
complete to $R_0$; thus $q$ is also the neighbor of $a_0$. As
$\bar qa_0\notin E(G)$, the second implication shows that $q$ is complete to
$R_2$. This contradicts \cref{mace:lem:two-triangles}. By symmetry, we
may therefore assume that $a_0$ is complete to $R_3$.

\begin{claim}\label{mace:eq:complete-outer-ridge}
$R_3\cup\{a_0\}$ is anticomplete to $T_0$, and $b_0$ has at most one
neighbor in $T_0$.
\end{claim}

\begin{proof}
This is \cref{mace:lem:triple-catalogue}(\ref{mace:cat:complete}),
applied at $v_0$ with $R_3$ and $R_0$ interchanged and $p=a_0$.
\end{proof}

\begin{claim}\label{mace:eq:a1-avoids-t0}
$a_1$ is anticomplete to $T_0$.
\end{claim}

\begin{proof}
As $a_0$ is complete to $R_3$, the vertices $v_1,b_0,a_3,b_3$ are common
neighbors of $v_0$ and $a_0$. If some $z\in T_0$ were adjacent to $a_1$, then
$v_0za_1a_0$ would be a four-cycle containing the edge $v_0a_0$; by
\cref{mace:thm:structure}, $z$ and $a_1$ are not among these four
common neighbors, contrary to \cref{lem:fourtri}.
\end{proof}

Since $E(R_0,R_1)=\{a_0a_1\}$ and $E(R_1,R_2)=\{a_1a_2\}$,
\cref{mace:lem:triple-catalogue}(\ref{mace:cat:one}), applied at $v_1$
and at $v_2$, shows that every vertex of
$R_0\cup R_1$ is available at $v_1$, every vertex of $R_1\cup R_2$ is
available at $v_2$, the set $T_1\cup T_2$ is anticomplete to $a_1$, $T_1$
is anticomplete to $a_0$, and $T_2$ is anticomplete to $a_2$. We use these facts in the applications of both parts of
\cref{mace:lem:force-adjacent} below.

\begin{figure}[htbp]
\centering
\begin{tikzpicture}[
  x=1.15cm,y=1.15cm,rotate=90,line cap=round,line join=round,
  every node/.style={font=\small},
  vertex/.style={circle,fill=black,inner sep=0pt,minimum size=4pt},
  scaffold/.style={draw=black!30,line width=.45pt},
  ridgeedge/.style={draw=black!60,line width=.65pt},
  nonedge/.style={draw=black!50,line width=.55pt,
    dash pattern=on 3pt off 2.5pt},
  fixed/.style={draw=blue!65!black,line width=1.05pt,
    preaction={draw=white,line width=2.5pt}},
  anticomplete/.style={draw=violet!80!black,fill=violet!12,
    line width=.9pt,dash pattern=on 3pt off 2pt},
  ridge/.style={draw=black!24,fill=black!3,line width=.45pt},
  labeltext/.style={fill=white,inner sep=1.5pt}
]
  \pgfdeclarelayer{ridgebackground}
  \pgfdeclarelayer{wedgebackground}
  \pgfsetlayers{ridgebackground,wedgebackground,main}
  \coordinate (v0) at (0,1.85);
  \coordinate (v1) at (1.85,0);
  \coordinate (v2) at (0,-1.85);
  \coordinate (v3) at (-1.85,0);
  \coordinate (a0) at (2.50,1.35);
  \coordinate (b0) at (1.25,2.80);
  \coordinate (a1) at (2.50,-1.35);
  \coordinate (b1) at (1.25,-2.80);
  \coordinate (a2) at (-1.25,-2.80);
  \coordinate (b2) at (-2.50,-1.35);
  \coordinate (a3) at (-1.25,2.80);
  \coordinate (b3) at (-2.50,1.35);

  \foreach \i/\angle in {0/0,1/-90,2/-180} {
    \begin{scope}[rotate=\angle]
      \coordinate (t\i a) at (-.75,4.50);
      \coordinate (t\i b) at (.75,4.50);
      \coordinate (t\i c) at (0,3.70);
    \end{scope}
  }
  \begin{pgfonlayer}{ridgebackground}
  \foreach \x/\y/\angle in {1.875/2.075/-49.2,1.875/-2.075/49.2,
      -1.875/-2.075/-49.2,-1.875/2.075/49.2} {
    \path[ridge,rotate around={\angle:(\x,\y)}]
      (\x,\y) ellipse[x radius=1.16,y radius=.30];
  }

  \end{pgfonlayer}

  \begin{pgfonlayer}{wedgebackground}
  \path[anticomplete] (a1)
    .. controls (4.05,3.10) and (2.90,6.70) .. (t0a)
    .. controls (-.25,4.75) and (.25,4.75) .. (t0b)
    .. controls (3.45,5.80) and (3.35,1.50) .. (a1) -- cycle;
  \path[anticomplete] (a0)
    .. controls (2.65,3.05) and (1.40,3.83) .. (t0b)
    .. controls (.80,4.01) and (.47,3.55) .. (t0c)
    .. controls (1.28,3.65) and (2.45,2.72) .. (a0) -- cycle;
  \path[anticomplete] (b3)
    .. controls (-2.65,3.05) and (-1.40,3.83) .. (t0a)
    .. controls (-.80,4.01) and (-.47,3.55) .. (t0c)
    .. controls (-1.28,3.65) and (-2.45,2.72) .. (b3) -- cycle;
  \path[anticomplete] (a3)
    .. controls (-.90,3.10) and (-.73,3.60) .. (t0a)
    .. controls (-.77,3.88) and (-.44,3.56) .. (t0c)
    .. controls (-.63,3.45) and (-.94,3.10) .. (a3) -- cycle;

  \path[anticomplete] (a0)
    .. controls (3.14,1.12) and (3.72,.78) .. (t1a)
    .. controls (3.91,.78) and (3.56,.45) .. (t1c)
    .. controls (3.45,.68) and (3.00,1.04) .. (a0) -- cycle;
  \path[anticomplete] (a1)
    .. controls (3.14,-1.12) and (3.72,-.78) .. (t1b)
    .. controls (3.91,-.78) and (3.56,-.45) .. (t1c)
    .. controls (3.45,-.68) and (3.00,-1.04) .. (a1) -- cycle;

  \path[anticomplete] (a1)
    .. controls (2.65,-3.05) and (1.40,-3.83) .. (t2a)
    .. controls (.80,-4.01) and (.47,-3.55) .. (t2c)
    .. controls (1.28,-3.65) and (2.45,-2.72) .. (a1) -- cycle;
  \path[anticomplete] (a2)
    .. controls (-.90,-3.10) and (-.73,-3.60) .. (t2b)
    .. controls (-.77,-3.88) and (-.44,-3.56) .. (t2c)
    .. controls (-.63,-3.45) and (-.94,-3.10) .. (a2) -- cycle;

  \end{pgfonlayer}

  \foreach \i in {0,1,2} {
    \fill[black!4] (t\i a) -- (t\i b) -- (t\i c) -- cycle;
  }
  \foreach \i/\j in {0/1,1/2,2/3,3/0} {
    \draw[scaffold,line width=1.05pt] (v\i) -- (v\j);
    \draw[scaffold] (v\i) -- (a\i) -- (v\j);
    \draw[scaffold] (v\i) -- (b\i) -- (v\j);
    \draw[ridgeedge] (a\i) -- (b\i);
  }
  \foreach \i in {0,1,2} {
    \draw[ridgeedge] (t\i a) -- (t\i b) -- (t\i c) -- cycle;
    \foreach \p in {a,b,c} {\draw[scaffold] (v\i) -- (t\i\p);}
  }
  \foreach \p/\q in {a0/b1,b0/a1,b0/b1,a1/b2,b1/a2,b1/b2} {
    \draw[nonedge] (\p) -- (\q);
  }
  \foreach \p/\q in {a0/a1,a1/a2,a0/a3,a0/b3} {
    \draw[fixed] (\p) -- (\q);
  }

  \foreach \i in {0,1,2,3} {
    \foreach \p in {v,a,b} {\node[vertex] at (\p\i) {};}
  }
  \foreach \i in {0,1,2} {
    \foreach \p in {a,b,c} {\node[vertex] at (t\i\p) {};}
  }
  \begin{scope}[every node/.style={font=\small,inner sep=1.5pt}]
    \node[below=5pt,labeltext] at (v0) {$v_0$};
    \node[below=5pt,labeltext] at (v1) {$v_1$};
    \node[below=5pt,labeltext] at (v2) {$v_2$};
    \node[above=5pt,labeltext] at (v3) {$v_3$};
    \node[below left=4pt,labeltext] at (a0) {$a_0$};
    \node[left=5pt,labeltext] at (b0) {$b_0$};
    \node[below right=4pt,labeltext] at (a1) {$a_1$};
    \node[right=5pt,labeltext] at (b1) {$b_1$};
    \node[below right=4pt,labeltext] at (a2) {$a_2$};
    \node[below=5pt,labeltext] at (b2) {$b_2$};
    \node[above left=4pt,labeltext] at (a3) {$a_3$};
    \node[below=5pt,labeltext] at (b3) {$b_3$};
    \node at (0,4.25) {$T_0$};
    \node at (4.85,0) {$T_1$};
    \node at (0,-4.85) {$T_2$};
  \end{scope}
  \pgfresetboundingbox
  \path[use as bounding box] (-3.10,-5.12) rectangle (5.12,5.65);
\end{tikzpicture}
\caption{Adjacencies established before the case split in the proof of
\cref{mace:thm:no-adjacent-single-crossings}. Purple
wedges indicate anticompleteness to a triangle.}
\label{fig:adjacent-single-crossings}
\end{figure}
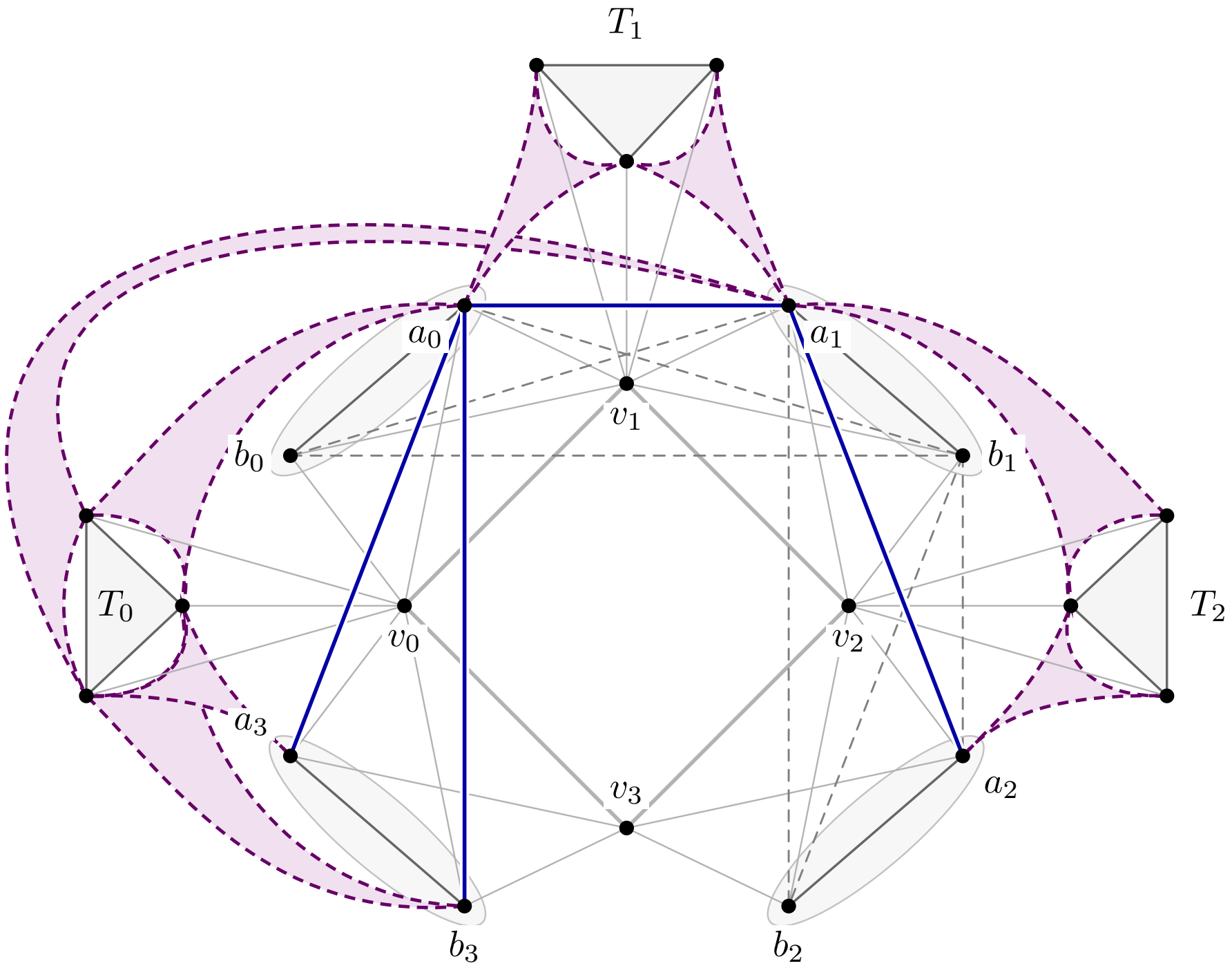
The rest of the proof splits into two cases. 

\medskip \noindent
\emph{\bf Case 1: $a_2$ is complete to $R_3$.}
 By symmetry,
\cref{mace:eq:complete-outer-ridge,mace:eq:a1-avoids-t0} also
hold with $(a_0,b_0,T_0)$ replaced by $(a_2,b_2,T_3)$. Thus $R_3$ is
anticomplete to $T_0\cup T_3$, $a_1$ is anticomplete to
$T_0\cup T_1\cup T_2\cup T_3$, and $|N(b_0)\cap T_0|\le1$,
$|N(b_2)\cap T_3|\le1$. Let
\[
 Y_0=T_0\setminus N(b_0),\quad Y_1=T_1\setminus N(b_0),\quad
 Y_2=T_2\setminus N(b_2),\quad Y_3=T_3\setminus N(b_2);
\]
then $|Y_0|,|Y_3|\ge2$.

\begin{claim}\label{mace:eq:two-joins}
$Y_0$ is complete to $Y_1$, and $Y_2$ is complete to $Y_3$.
\end{claim}

\begin{proof}
The vertices $b_0$ and $a_1$ are nonadjacent, and $b_1$ is available at
$v_2$. Thus \cref{mace:lem:force-adjacent}(\ref{mace:force:backward}),
applied with $i=1$, $p=b_0$ and $q=a_1$, shows that
$T_1\setminus N(\{b_0,a_1\})$ is complete to $T_0\setminus N(\{b_0,a_1\})$.
As $a_1$ is anticomplete to $T_0\cup T_1$, these sets are $Y_1$ and $Y_0$.
Similarly, $a_1$ and $b_2$ are nonadjacent, and $b_1$ is available at $v_1$.
Thus \cref{mace:lem:force-adjacent}(\ref{mace:force:forward}), applied
with $i=2$, $p=a_1$ and $q=b_2$, shows that $T_2\setminus N(\{a_1,b_2\})=Y_2$
is complete to $T_3\setminus N(\{a_1,b_2\})=Y_3$.
\end{proof}

As $|Y_0|,|Y_3|\ge2$, \cref{mace:eq:two-joins} and
\cref{mace:eq:no-join} give $Y_1\ne T_1$ and $Y_2\ne T_2$, so $b_0$ has a
neighbor in $T_1$ and $b_2$ has a neighbor in $T_2$. By
\cref{mace:lem:triple-catalogue}(\ref{mace:cat:one}), applied at $v_1$
and at $v_2$, $b_1$ is anticomplete to $T_1\cup T_2$.

\begin{claim}\label{mace:eq:b1-two-neighbours}
$b_1$ has at least two neighbors in $T_0$ and at least two neighbors in
$T_3$.
\end{claim}

\begin{proof}
The vertices $a_0$ and $b_1$ are nonadjacent, and $a_1$ is available at
$v_2$. Thus \cref{mace:lem:force-adjacent}(\ref{mace:force:backward}),
applied with $i=1$, $p=a_0$ and $q=b_1$, shows that
$T_1\setminus N(\{a_0,b_1\})$ is complete to $T_0\setminus N(\{a_0,b_1\})$.
As $a_0$ is anticomplete to $T_0\cup T_1$ and $b_1$ is anticomplete to $T_1$,
this means that $T_1$ is complete to $T_0\setminus N(b_1)$. By
\cref{mace:eq:no-join}, $|T_0\setminus N(b_1)|\le1$, so $b_1$ has at
least two neighbors in $T_0$. Similarly, $b_1$ and $a_2$ are nonadjacent, and
$a_1$ is available at $v_1$. Thus
\cref{mace:lem:force-adjacent}(\ref{mace:force:forward}), applied with
$i=2$, $p=b_1$ and $q=a_2$, shows that $T_2$ is complete to
$T_3\setminus N(b_1)$, since $a_2$ is anticomplete to $T_2\cup T_3$ and $b_1$
is anticomplete to $T_2$. By \cref{mace:eq:no-join}, $b_1$ has at least
two neighbors in $T_3$.
\end{proof}

\begin{claim}\label{mace:eq:outer-triangle-join}
$Y_0$ is complete to $T_3\setminus N(b_0)$, and $Y_3$ is complete to
$T_0\setminus N(b_2)$.
\end{claim}

\begin{proof}
As $a_0$ is complete to $R_3$ and $R_3\cup R_0$ is not a clique, some
$p\in R_3$ is nonadjacent to $b_0$. Since $a_0$ is available at $v_1$,
\cref{mace:lem:force-adjacent}(\ref{mace:force:backward}), applied with
$i=0$, the vertex $p$ and $q=b_0$, shows that $T_0\setminus N(\{p,b_0\})$ is
complete to $T_3\setminus N(\{p,b_0\})$. As $R_3$ is anticomplete to
$T_0\cup T_3$, these sets are $Y_0$ and $T_3\setminus N(b_0)$. Similarly,
as $a_2$ is complete to $R_3$ and $R_2\cup R_3$ is not a clique, some
$q\in R_3$ is nonadjacent to $b_2$. Since $a_2$ is available at $v_2$,
\cref{mace:lem:force-adjacent}(\ref{mace:force:forward}), applied with
$i=3$, $p=b_2$ and the vertex $q$, shows that
$T_3\setminus N(\{b_2,q\})=Y_3$ is complete to
$T_0\setminus N(\{b_2,q\})=T_0\setminus N(b_2)$.
\end{proof}

Suppose that $b_0$ has two neighbors in $T_1$. Then the common neighbors of
$v_1$ and $b_0$ are $v_0$, $a_0$ and these two vertices. For $y\in T_0\cup T_3$,
\cref{lem:fourtri} applied to the path $v_1b_1yb_0$ shows that $y$ is not
adjacent to both $b_0$ and $b_1$. By \cref{mace:eq:b1-two-neighbours}, $b_0$
has at most one neighbor in each of $T_0$ and $T_3$. Let $y,y'$ be two
neighbors of $b_1$ in $T_0$; they lie in $Y_0$. By
\cref{mace:eq:outer-triangle-join}, $v_0$, the third vertex of $T_0$,
$b_1$ and the at least two vertices of $T_3\setminus N(b_0)$ are five common
neighbors of $y$ and $y'$, contrary to \cref{lem:triangles}.

Hence $b_0$, which has a neighbor in $T_1$ and is adjacent to $v_0$ and $a_0$
in $G_{v_1}$, has exactly one neighbor in $T_1$. By symmetry, $b_2$ has
exactly one neighbor in $T_2$; thus $|Y_1|=|Y_2|=2$. By
\cref{mace:eq:two-joins}, an edge inside $Y_0$ has the four common
neighbors $v_0$, the third vertex of $T_0$ and the two vertices of $Y_1$; by
\cref{mace:eq:outer-triangle-join} and \cref{lem:triangles},
$T_3\setminus N(b_0)=\varnothing$. Then an edge inside $Y_3$ has the five
common neighbors $v_3$, the third vertex of $T_3$, the two vertices of $Y_2$
and $b_0$, contrary to \cref{lem:triangles}.

\medskip \noindent
\emph{\bf Case 2: $a_2$ has exactly one neighbor in $R_3$, say $a_3$.} As
$b_3a_2\notin E(G)$, the first implication of
\cref{mace:eq:outer-forcing}, applied to $p=a_3$, shows that $a_3$ is
complete to $R_0$. Hence $E(R_3,R_0)=\{a_0a_3,a_0b_3,b_0a_3\}$, as
$R_0\cup R_3$ is not a clique. Thus $\{b_3,b_0\}$ is the only usable pair at
$v_0$, and by \cref{mace:lem:triple-catalogue}(\ref{mace:cat:single}),
$T_0$ is anticomplete to $R_3\cup R_0$. The common neighbors of $v_0$ and
$a_3$ are $v_3,b_3,a_0,b_0$, and \cref{lem:fourtri}, applied to the paths
$v_0za_2a_3$ with $z\in T_0$, shows that $a_2$ is anticomplete to $T_0$. By
\cref{mace:lem:two-triangles}, $b_2a_3\notin E(G)$, since $a_3$ is
complete to $R_0$ and adjacent to $a_2$. Hence $E(R_2,R_3)$ is $\{a_2a_3\}$ or $\{a_2a_3,b_2b_3\}$,
and by \cref{mace:lem:triple-catalogue}(\ref{mace:cat:one})
and~(\ref{mace:cat:matching}), $a_2$ is anticomplete to $T_3$.

The vertices $b_0$ and $a_1$ are nonadjacent, and $b_1$ is available at
$v_2$. Thus \cref{mace:lem:force-adjacent}(\ref{mace:force:backward}),
applied with $i=1$, $p=b_0$ and $q=a_1$, shows that $T_1\setminus N(b_0)$ is
complete to $T_0$, since $a_1$ is anticomplete to $T_0\cup T_1$ and $b_0$ is
anticomplete to $T_0$. Since $d_{G_{v_1}}(b_0)\le4$ and $b_0$ is adjacent to
$v_0$ and $a_0$, the set $T_1\setminus N(b_0)$ is nonempty, and by
\cref{mace:eq:no-join} it is a single vertex $u_1$. So $b_0$ has two
neighbors in $T_1$, and by
\cref{mace:lem:triple-catalogue}(\ref{mace:cat:one}), $b_1$ is
anticomplete to $T_1$. The vertices $a_0$ and $b_1$ are nonadjacent, and
$a_1$ is available at $v_2$. Thus
\cref{mace:lem:force-adjacent}(\ref{mace:force:backward}), applied with
$i=1$, $p=a_0$ and $q=b_1$, shows that $T_1$ is complete to
$T_0\setminus N(b_1)$, since $a_0$ is anticomplete to $T_0\cup T_1$ and $b_1$
is anticomplete to $T_1$. Hence $b_1$ has two neighbors $y,y'\in T_0$ by
\cref{mace:eq:no-join}. Finally, $a_2$ and $b_3$ are nonadjacent, and
$b_2$ is available at $v_2$. Thus
\cref{mace:lem:force-adjacent}(\ref{mace:force:forward}), applied with
$i=3$, $p=a_2$ and $q=b_3$, shows that $T_3\setminus N(b_3)$ is complete to
$T_0$, since $a_2$ is anticomplete to $T_3\cup T_0$ and $b_3$ is anticomplete
to $T_0$. As $d_{G_{v_3}}(b_3)\le4$ and $b_3$ is adjacent to $v_0$ and $a_3$,
$T_3\setminus N(b_3)$ is nonempty, so it is a single vertex $u_3$ by
\cref{mace:eq:no-join}. Now $v_0$, the third vertex of $T_0$, $u_1$,
$u_3$ and $b_1$ are five distinct common neighbors of $y$ and $y'$, contrary
to \cref{lem:triangles}.
\end{proof}

\subsection{The final contradiction}\label{mace:sec:dense-bodies}

Two more steps remain in the proof of \cref{mace:thm:induced-four-cycle}. Both are computer-assisted.

Recall that $U$ consists of the vertices of our four-cycle $W$ and eight vertices of the ridges. 
The first of the remaining steps excludes a particular dense subgraph induced by a subset $U$ in $G$ by examining the attachments of the components of the rest of the graph to it, and leveraging $7$-connectivity. 

\begin{lemma}\label{mace:lem:attachment-extension}
Let $F$ be a subgraph of $G$, let $S=V(F)$, and suppose that $|S|\ge8$ and
every vertex of $S$ has a neighbor outside $S$. For each component $C$ of
$G-S$ let $X_C=N(C)$; thus $X_C\subseteq S$. Then \begin{itemize} \item the sets $X_C$ cover $S$, \item $|X_C| \geq 7$, and if $|X_C|=7$
then  $F[X_C]$ contains no four-cycle, and \item the graph obtained from $F$ by adding, for each
component $C$, a new vertex $x_C$ with neighborhood $X_C$, has no
$K_7$-minor.
\end{itemize}
\end{lemma}

\begin{proof}
The graph in the last assertion is obtained from a subgraph of $G$ by
contracting each component of $G-S$ to a vertex, so it is a minor of $G$. The
sets $X_C$ cover $S$ since every vertex of $S$ has a neighbor outside $S$.
Let $C$ be a component of $G-S$. Since $|S|\ge8$, the set $S\setminus X_C$ is
nonempty if $|X_C|\le7$, and then $X_C$ separates $C$ from $S\setminus X_C$.
By $7$-connectivity, $|X_C|\ge7$, and if $|X_C|=7$, then $X_C$ is a
seven-separator, so $G[X_C]$, and hence $F[X_C]$, contains no four-cycle by
\cref{lem:seven-square}.
\end{proof}

\begin{lemma}\label{mace:lem:body-attachments}
Every vertex of $U$ has a neighbor outside $U$. If $W\subseteq S\subseteq U$
and $R_{i-1}\cup R_i\subseteq S$, then exactly one component of $G-S$
contains a neighbor of $v_i$.
\end{lemma}

\begin{proof}
Each $v_i$ has its neighbors in $T_i$ outside $U$. Let $p\in R_i$. Its
neighbors in $W\cup R_i$ are $v_i$, $v_{i+1}$ and $\bar p$. Suppose that $p$
is complete to $R_{i-1}$. Then the common neighbors of $v_i$ and $p$ are
$v_{i+1}$, $\bar p$ and the vertices of $R_{i-1}$, and if $p$ had a neighbor
$r\in R_{i+2}$, the path $v_iv_{i-1}rp$ would contradict
\cref{lem:fourtri}. Hence $p$ has at most $3+2+2=7$ neighbors in $U$.
The same holds by symmetry if $p$ is complete to $R_{i+1}$. Otherwise $p$ has
at most one neighbor in each of $R_{i-1}$ and $R_{i+1}$, and at most
$3+1+1+2=7$ neighbors in $U$. Since $d(p)\ge8$, the vertex $p$ has a neighbor
outside $U$.

For the second assertion, $N(v_i)\setminus S=T_i$ by
\cref{mace:thm:structure}, and the triangle $T_i$ lies in a single
component of $G-S$.
\end{proof}

Let $F$ be the graph with vertex set $S_F=U\setminus\{b_3\}$ whose edges are
\begin{itemize}
\item the four edges $v_iv_{i+1}$ and the three edges $a_ib_i$ with
$i\in\{0,1,2\}$;
\item the edges from $v_i$ and $v_{i+1}$ to the vertices of $R_i\cap S_F$, for
every $i$;
\item the five edges $b_0b_1$, $a_0a_1$, $a_1b_2$, $a_2a_3$, $a_3a_0$.
\end{itemize}
Thus $F$ has $11$ vertices and $26$ edges. A \emph{relabeling} is a
composition of a symmetry of the cycle $v_0v_1v_2v_3v_0$ with interchanges of
the names of the two vertices within some ridges.

\begin{figure}[H]
\centering
\begin{tikzpicture}[
  x=1cm,y=1cm,line cap=round,line join=round,
  every node/.style={font=\small},
  vertex/.style={circle,fill=black,inner sep=0pt,minimum size=4pt},
  edge/.style={draw=black!65,line width=.6pt},
  cycleedge/.style={draw=black!85,line width=1pt},
  ridgeedge/.style={draw=black!85,line width=.8pt},
  crossing/.style={draw=blue!65!black,line width=1.4pt,
    preaction={draw=white,line width=3.4pt,shorten <=5pt,shorten >=5pt}},
  labeltext/.style={fill=white,inner sep=1.2pt}
]
  \coordinate (v0) at (0,1.70);
  \coordinate (v1) at (1.70,0);
  \coordinate (v2) at (0,-1.70);
  \coordinate (v3) at (-1.70,0);
  \coordinate (a0) at (1.98,.93);
  \coordinate (b0) at (.93,2.08);
  \coordinate (a1) at (1.98,-.93);
  \coordinate (b1) at (.93,-2.08);
  \coordinate (a2) at (-.93,-2.08);
  \coordinate (b2) at (-1.98,-.93);
  \coordinate (a3) at (-.93,2.08);

  \draw[cycleedge] (v0) -- (v1);
  \draw[cycleedge] (v1) -- (v2);
  \draw[cycleedge] (v2) -- (v3);
  \draw[cycleedge] (v3) -- (v0);

  \draw[edge] (v0) -- (a0);
  \draw[edge] (v0) -- (b0);
  \draw[edge] (v1) -- (a0);
  \draw[edge] (v1) -- (b0);
  \draw[edge] (v1) -- (a1);
  \draw[edge] (v1) -- (b1);
  \draw[edge] (v2) -- (a1);
  \draw[edge] (v2) -- (b1);
  \draw[edge] (v2) -- (a2);
  \draw[edge] (v2) -- (b2);
  \draw[edge] (v3) -- (a2);
  \draw[edge] (v3) -- (b2);
  \draw[edge] (v3) -- (a3);
  \draw[edge] (v0) -- (a3);

  \draw[ridgeedge] (a0) -- (b0);
  \draw[ridgeedge] (a1) -- (b1);
  \draw[ridgeedge] (a2) -- (b2);

  \draw[crossing] (b0) .. controls (3.60,2.14) and (3.60,-2.14) .. (b1);
  \draw[crossing] (a0) -- (a1);
  \draw[crossing] (a1) .. controls (1.35,-3.35) and (-1.35,-3.35) .. (b2);
  \draw[crossing] (a2) .. controls (-3.35,-2.08) and (-3.35,2.08) .. (a3);
  \draw[crossing] (a3) .. controls (-.25,3.22) and (2.23,2.93) .. (a0);

  \foreach \p in {v0,v1,v2,v3,a0,b0,a1,b1,a2,b2,a3}
    \node[vertex] at (\p) {};
  \node[below=4pt] at (v0) {$v_0$};
  \node[left=4pt]  at (v1) {$v_1$};
  \node[above=4pt] at (v2) {$v_2$};
  \node[right=4pt] at (v3) {$v_3$};
  \node[labeltext,right=5pt] at (a0) {$a_0$};
  \node[labeltext,above=2pt] at (b0) {$b_0$};
  \node[labeltext,right=5pt] at (a1) {$a_1$};
  \node[labeltext] at (.53,-2.22) {$b_1$};
  \node[labeltext] at (-.53,-2.22) {$a_2$};
  \node[labeltext,left=2pt]  at (b2) {$b_2$};
  \node[labeltext,above left=5pt] at (a3) {$a_3$};
\end{tikzpicture}
\caption{The graph $F$. The edges between consecutive ridges are shown
in blue.}
\label{fig:dense-F}
\end{figure}
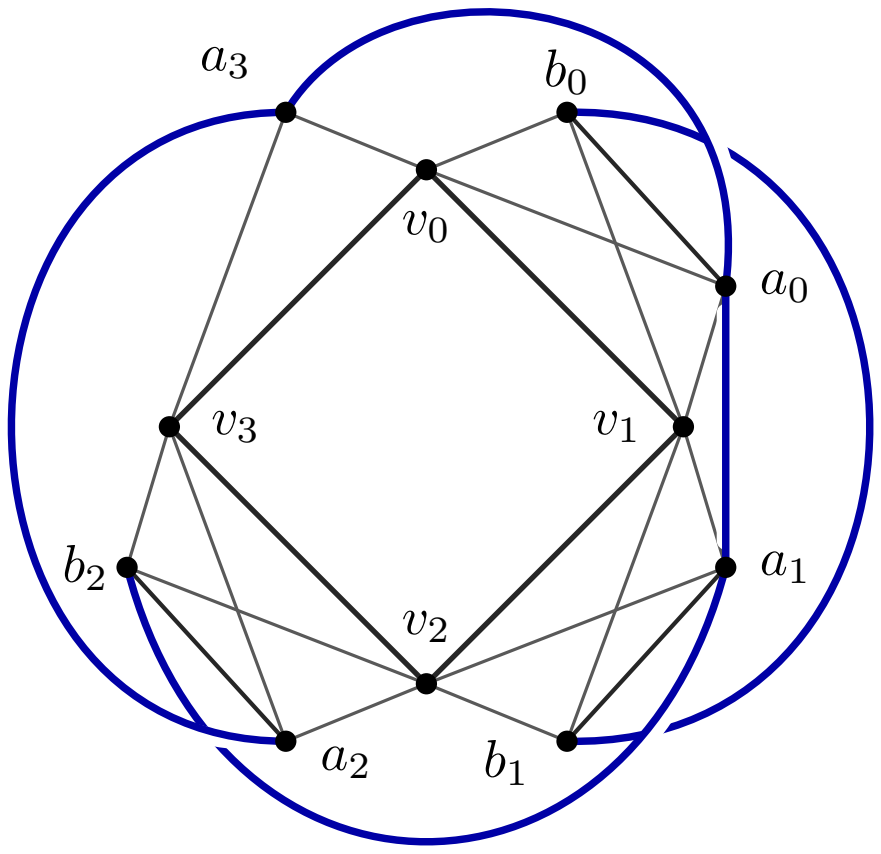

\begin{lemma}[computer-assisted]\label{mace:lem:dense-exclusions}
For no relabeling is $F$ a subgraph of $G$.
\end{lemma}

\begin{proof}
Suppose that $F\subseteq G$ for some relabeling, and write $S=V(F)$. By
\cref{mace:lem:body-attachments}, every vertex of $S$ has a neighbor
outside $S$, so \cref{mace:lem:attachment-extension} applies. Let
$\mathcal X$ be the set of the distinct sets $X_C$ for the components $C$ of
$G-S$. By \cref{mace:lem:body-attachments}, applied to $S$ and
$i\in\{1,2\}$, each of $v_1$ and $v_2$ belongs to exactly one member of
$\mathcal X$. For $X\subseteq S$ let $F_X$ be obtained from $F$ by adding a
vertex adjacent to the vertices of $X$, and for $X,Y\subseteq S$ let $F_{X,Y}$
be obtained from $F$ by adding two nonadjacent vertices with neighborhoods $X$
and $Y$. By \cref{mace:lem:attachment-extension}, every $X\in\mathcal X$
satisfies
\begin{enumerate}
\item[(a)] $|X|\ge7$, and $F[X]$ contains no four-cycle if $|X|=7$;
\item[(b)] $F_X$ has no $K_7$-minor;
\end{enumerate}
and every two distinct $X,Y\in\mathcal X$ satisfy
\begin{enumerate}
\item[(c)] $X\cap Y\cap\{v_1,v_2\}=\varnothing$, and $F_{X,Y}$ has no
$K_7$-minor.
\end{enumerate}
A computation (Check~B.6) shows the following. Of the $562$ subsets of $S$
with at least seven elements, $294$ have size seven and contain a four-cycle
in $F$, and for $167$ of the others $F_X$ has a $K_7$-minor. The remaining
$101$ sets, which include all sets satisfying~(a) and~(b), are proper subsets
of $S$, and for each of the $2044$ unordered pairs of distinct such sets $X,Y$ with
$X\cap Y\cap\{v_1,v_2\}=\varnothing$, the graph $F_{X,Y}$ has a $K_7$-minor.
Consequently $|\mathcal X|\le1$, and the member of $\mathcal X$ is a proper
subset of $S$. This contradicts the fact that the members of $\mathcal X$
cover $S$.
\end{proof}

The next lemma is the last step in the proof of \cref{mace:thm:induced-four-cycle}. It exhaustively checks possible adjacencies between consecutive ridges, subject to the properties we established in \cref{mace:lem:three-corners} and \cref{mace:thm:positive-crossings,mace:thm:no-adjacent-single-crossings} to conclude that either $G$ contains four independent triples forbidden by \cref{nb:cycle-extension} or, after relabeling, a subgraph $F$. Both cases yield a contradiction.

\begin{lemma}[computer-assisted]\label{mace:lem:binary-selection}
For $i\in\mathbb{Z}_4$ let $E_i=E(R_i,R_{i+1})$. Suppose that the following
hold.
\begin{enumerate}[label=\textup{(\roman*)},ref=\textup{(\roman*)}]
\item\label{mace:binary:positive} $1\le|E_i|\le3$ for every $i$.
\item\label{mace:binary:adjacent} $|E_i|+|E_{i+1}|\ge3$ for every $i$.
\item\label{mace:binary:three} For every $j\in\mathbb{Z}_4$ there is a tuple
$(x_0,x_1,x_2,x_3)\in R_0\times R_1\times R_2\times R_3$ such that
$x_i\bar x_{i+1}\notin E_i$ for every $i\ne j$.
\item\label{mace:binary:four} For every tuple
$(x_0,x_1,x_2,x_3)\in R_0\times R_1\times R_2\times R_3$ there is $i$ such
that $x_i\bar x_{i+1}\in E_i$.
\end{enumerate}
Then, after a relabeling, $F$ is a subgraph of $G$.
\end{lemma}

\begin{proof}
By \cref{mace:thm:structure} and
\cref{mace:thm:all-ridges}, all edges of $F$ other than
\[
 b_0b_1,\quad a_0a_1,\quad a_1b_2,\quad a_2a_3,\quad a_3a_0
\]
belong to $G$ for every relabeling. It therefore suffices to check that,
for some relabeling, these five edges belong to
$E_0\cup E_1\cup E_2\cup E_3$.

Each $E_i$ is a subset of the four possible edges between $R_i$ and
$R_{i+1}$, so there are $2^{16}=65536$ choices of
$(E_0,E_1,E_2,E_3)$. The verifier (Check~B.7) enumerates all these choices
and retains those satisfying
conditions~\ref{mace:binary:positive}--\ref{mace:binary:four}.
Exactly $1000$ choices remain. For each, the program finds one of the
$8\cdot2^4=128$ relabelings under which all five displayed edges belong
to $E_0\cup E_1\cup E_2\cup E_3$. 
\end{proof}

\begin{proof}[Proof of \cref{mace:thm:induced-four-cycle}]
We verify the hypotheses of \cref{mace:lem:binary-selection}.
Condition~\ref{mace:binary:positive} holds by
\cref{mace:thm:positive-crossings} and
\cref{mace:lem:nonedge-local}(2), and
condition~\ref{mace:binary:adjacent} by
\cref{mace:thm:no-adjacent-single-crossings}. Let $j\in\mathbb{Z}_4$.
By \cref{mace:lem:three-corners}(\ref{mace:three:triples}), there are
pairwise disjoint independent triples $I_k$, for the three indices $k\ne j+1$,
such that $I_k$ meets $R_{k-1}$ in a vertex $p_k$, $R_k$ in a vertex $q_k$, and
$T_k$. For each $i$ define $x_i\in R_i$ by $x_i=p_{i+1}$ if $i\ne j$, and
$x_i=\bar q_j$ if $i=j$. If $i\notin\{j,j+1\}$, then both $I_i$ and $I_{i+1}$
exist, and $p_{i+1}\ne q_i$ since $I_i\cap I_{i+1}=\varnothing$; hence
$x_i=\bar q_i$ also in this case.
For $i\ne j$ we then have $\{x_i,\bar x_{i+1}\}=\{p_{i+1},q_{i+1}\}$, which is a
nonadjacent pair. Hence $x_i\bar x_{i+1}\notin E_i$ for all $i\ne j$,
proving~\ref{mace:binary:three}.

If~\ref{mace:binary:four} held as well, then by
\cref{mace:lem:binary-selection} the graph $F$ would be a subgraph of $G$
after a relabeling, contrary to \cref{mace:lem:dense-exclusions}. Hence
there is a tuple $(x_0,\ldots,x_3)$ with $x_i\bar x_{i+1}\notin E_i$ for every
$i$. Since every $E_i$ is nonempty, each pair $\{x_i,\bar x_{i+1}\}$ is usable at
$v_{i+1}$ by \cref{mace:lem:triple-catalogue}(\ref{mace:cat:exist}), and
extends to an independent triple $I_{i+1}$ by a vertex of $T_{i+1}$. Each
ridge vertex lies in exactly one of these pairs, and the triangles are
pairwise disjoint and disjoint from $U$. Hence $I_0,\ldots,I_3$ are pairwise
disjoint independent triples with $I_i\subseteq N(v_i)\setminus W$,
contrary to \cref{nb:cycle-extension}.
\end{proof}

\section{Morningstars}\label{part:morningstars}
This section is devoted to excluding another, more complicated, configuration in $G$, defined in the next subsection. Our proof of this exclusion once again involves extensive case analysis, but it is substantially shorter than the one in Section~\ref{part:four-cycles}. 

\subsection{Definition and first properties}\label{ms:sec:morningstars}

\begin{definition}\label{ms:def:morningstar}
A \emph{morningstar} consists of vertices $v_1,v_2\in V_9\setminus P$ and
$u_1,u_2\in V_{10}\setminus P$ that induce a cycle in the cyclic order
$v_1,u_1,v_2,u_2$, together with vertices $x_{ij}\in V_{10}\setminus P$ and
$y_{ij}\in V_9\setminus P$ for $(i,j)\in\{1,2\}^2$, all outside
$C=\{v_1,v_2,u_1,u_2\}$, such that the following hold.
\begin{enumerate}[label=\textup{(M\arabic*)},ref=M\arabic*]
\item\label{ms:cond:cycles} For every $(i,j)$, the vertices
$v_i,x_{ij},y_{ij},u_j$ induce a cycle in this cyclic order, and each of the
four edges $v_ix_{ij}$, $x_{ij}y_{ij}$, $y_{ij}u_j$ and $u_jv_i$ lies in
exactly three triangles.
\item\label{ms:cond:pairs} For all $(i,j),(i',j')\in\{1,2\}^2$, either
$\{x_{ij},y_{ij}\}\cap\{x_{i'j'},y_{i'j'}\}=\varnothing$, or $x_{ij}=x_{i'j'}$
and $y_{ij}=y_{i'j'}$.
\item\label{ms:cond:independent} The set
$\{v_1,v_2,y_{11},y_{12},y_{21},y_{22}\}$ is independent.
\end{enumerate}
The set $C$ is the \emph{core} of the morningstar, and for $(i,j)\in\{1,2\}^2$
the set $A_{ij}=N(v_i)\cap N(u_j)$ is a \emph{spike}.
\end{definition}

By~(\ref{ms:cond:cycles}), $t(v_iu_j)=3$, so every spike has exactly three
vertices. No spike meets $C$, since the core cycle is induced, and no
$y_{ij}$ belongs to a spike, since $y_{ij}$ is adjacent to neither $v_1$ nor
$v_2$ by~(\ref{ms:cond:independent}). The definition is invariant under
interchanging the indices of the vertices $v_i$ (and thus the
first indices of $x_{ij}$ and $y_{ij}$), and under interchanging the indices
of the vertices $u_j$ (the second indices). 

The goal of this section is the following theorem; its proof is given at the
end of Subsection~\ref{ms:sec:exclusion}.

\begin{theorem}\label{ms:thm:no-morningstar}
$G$ contains no morningstar.
\end{theorem}

Throughout this section we fix a morningstar with the notation of
\cref{ms:def:morningstar}.

We finish this subsection by collecting useful consequences of the results established in earlier subsections. These are mostly computer-assisted and two of them are obtained by exhaustive search of the neighborhood catalogue (\cref{nb:catalogue}).

\begin{lemma}[computer-assisted]\label{ms:lem:opposite-spike}
For every $(i,j)$, the vertex $x_{ij}$ is adjacent to $u_{3-j}$; that is,
$x_{ij}\in A_{i,3-j}$.
\end{lemma}

\begin{proof}
The vertices $u_1,u_2,x_{ij}$ are distinct, since $u_1,u_2$ are distinct
vertices of $C$ and $x_{ij}\notin C$, and by~(\ref{ms:cond:cycles}) they have
degree three in $G_{v_i}$. Moreover, $u_1u_2\notin E(G)$ since the core cycle
is induced, and $x_{ij}u_j\notin E(G)$ by~(\ref{ms:cond:cycles}). Hence, if
$x_{ij}u_{3-j}\notin E(G)$, then $u_1,u_2,x_{ij}$ are three pairwise
nonadjacent vertices of degree three in $G_{v_i}$. Since
$v_i\in V_9\setminus P$, by \cref{nb:catalogue} there is an
isomorphism from $G_{v_i}$ to some $H\in\{H_1,\ldots,H_{18}\}$, and it would
map $u_1,u_2,x_{ij}$ to three pairwise nonadjacent vertices of degree three
in~$H$. It therefore suffices to check that, in each of the $18$ graphs
$H_1,\ldots,H_{18}$, no three vertices of degree three are pairwise
nonadjacent. This is a finite check (Check~B.8): for each of these graphs,
the program tests every triple of vertices of degree three.
\end{proof}

For a graph $H$ and disjoint independent pairs $S,T\subseteq V(H)$, let
$\ext_H(S;T)$ be the set of vertices $x\in V(H)\setminus(S\cup T)$ such that
$S\cup\{x\}$ is independent in $H$.

\begin{lemma}\label{ms:lem:stars}
	Let $v,v'\in V_9$ be nonadjacent, and let
	$S,T\subseteq N(v)\cap N(v')$ be disjoint independent pairs. If
	$\ext_{G_v}(S;T)$ and $\ext_{G_{v'}}(T;S)$ are both nonempty, then they are
	equal and have exactly one element.
\end{lemma}

\begin{proof}
	Otherwise there are distinct vertices $x\in\ext_{G_v}(S;T)$ and
	$x'\in\ext_{G_{v'}}(T;S)$. Apply \cref{lem:traces} with $D=\{v,v'\}$,
	$B_1=\{v\}\cup S\cup\{x\}$ and $B_2=\{v'\}\cup T\cup\{x'\}$. These sets
	induce stars, and $B_1\setminus D$ and $B_2\setminus D$ are independent by
	the definition of $\ext$. They are disjoint: $S\cap T=\varnothing$, $x\ne x'$,
	$x\notin T$ and $x'\notin S$ by the definition of $\ext$, and $v\notin B_2$
	and $v'\notin B_1$, since $B_1\setminus\{v\}\subseteq N(v)$,
	$B_2\setminus\{v'\}\subseteq N(v')$ and $vv'\notin E(G)$. At $v$, the independent triple
	$B_1\setminus D=S\cup\{x\}$ saves two colors, and $B_2\setminus D$, which
	contains $T\subseteq N(v)$, saves at least one; the same holds at $v'$. Hence $f(v),f(v')\ge7-9+3=1$, and $G[D]$, which has no
	edges, is $f$-choosable by \cref{lem:choosable}(1), a contradiction.
\end{proof}

Our next lemma lists the remaining properties of $G_{v_1}$ and $G_{v_2}$
that we need from the neighborhood catalogue.

\begin{lemma}[computer-assisted]\label{ms:lem:catalogue}
	Let $H=G_{v_i}$ for some $i\in\{1,2\}$, and let
	$D=N_H(u_1)\cap N_H(x_{i2})$ and $k=|D|$. Then $k\le2$, and the following
	hold.
	\begin{enumerate}
		\item\label{ms:cat:common}
		If $k=1$, then the vertex of $D$ is adjacent to $u_2$. If $k=2$, then $D$
		and $T=\{x_{i2},u_2\}$ are disjoint independent pairs, and the sets
		$\ext_H(D;T)$ and $\ext_H(T;D)$ are nonempty and one of them has at least
		two elements.
		\item\label{ms:cat:u1-nbr}
		If $w\in N_H(u_1)\setminus\{x_{i2}\}$ is adjacent to neither $x_{i2}$ nor
		$u_2$, then $S=\{u_1,u_2\}$ and $T=\{x_{i2},w\}$ are disjoint independent
		pairs, $\ext_H(S;T)\ne\varnothing$ and $|\ext_H(T;S)|\ge2$.
		\item\label{ms:cat:u2-nbr}
		Let $w\in N_H(u_2)\setminus N_H(u_1)$, $S=\{u_1,w\}$ and
		$T=\{x_{i2},u_2\}$. Then $S$ and $T$ are disjoint independent pairs,
		$\ext_H(T;S)\ne\varnothing$, and $|\ext_H(T;S)|\ge2$ if
		$\ext_H(S;T)=\varnothing$. If $k\le1$, then $\ext_H(S;T)$ and
		$\ext_H(T;S)$ are nonempty and one of them has at least two elements.
		\item\label{ms:cat:c-out}
		Let $c$ be a common neighbor of $u_1$ and $u_2$ in $H$ with
		$x_{i2}c\notin E(H)$. Then $S=\{u_1,u_2\}$ and $T=\{x_{i2},c\}$ are
		disjoint independent pairs, $|\ext_H(S;T)|\ge2$ and
		$\ext_H(T;S)\ne\varnothing$.
		\item\label{ms:cat:c-one}
		Let $c$ be a common neighbor of $u_1$ and $u_2$ in $H$ with
		$x_{i2}c\in E(H)$, and suppose that $k=1$, so that $D=\{c\}$. If
		$H\cong H_{12}$, then $x_{i2}x_{i1},cx_{i1}\in E(H)$. Otherwise there is a
		vertex $r$ such that the edges of $H$ with both ends in
		$Z=\{u_1,u_2,x_{i2},c,x_{i1},r\}$ are $u_1x_{i2}$, $u_1c$, $u_1r$, $u_2c$,
		$u_2x_{i1}$, $u_2r$, $x_{i2}c$, $x_{i2}x_{i1}$, $x_{i1}r$ and possibly
		$cr$, and the three vertices of $V(H)\setminus Z$ form a triangle with no
		neighbor in $Z$.
		\item\label{ms:cat:distinguished}
		Suppose that some vertex $b\in N_H(u_1)\setminus\{x_{i2}\}$ is not adjacent
		to $u_2$, and let $b'$ be the third vertex of $N_H(u_1)$. Then the edge set
		of $H[N_H(u_1)]$ is $\{bb'\}$ or $\{x_{i2}b,x_{i2}b'\}$. In particular,
		$x_{i2}$ is the unique vertex of $N_H(u_1)$ whose degree in $H[N_H(u_1)]$
		differs from the degrees of the other two vertices.
		\item\label{ms:cat:roots}
		Let $w\in\{u_2,x_{i1}\}$, let $S=\{u_1,w\}$ and
		$\ell=|N_H(u_1)\cap N_H(w)|$, and let $T\subseteq N_H(u_1)$ be an
		independent pair. Then $S$ and $T$ are disjoint independent pairs,
		$\ext_H(T;S)\ne\varnothing$, and $|\ext_H(T;S)|\ge2$ if $\ell=0$.
	\end{enumerate}
\end{lemma}

\begin{proof}
	We first record the properties of $u_1,u_2,x_{i2},x_{i1}$ that the reduction
	uses. They are degree three vertices of $H$ by definition of the morningstar. They are pairwise distinct. (We have 
	$x_{i2}\ne x_{i1}$, since $x_{i2}$ is adjacent to $u_1$ by
	\cref{ms:lem:opposite-spike} and $x_{i1}$ is not.) By \cref{ms:lem:opposite-spike}, $u_1x_{i2},u_2x_{i1} \in E(H)$, while we have $u_1u_2,u_1x_{i1},u_2x_{i2} \notin E(H)$ by definition.
	
	Since $v_i\in V_9\setminus P$, $H \cong H_j$ for some $j\in\{1,\ldots,18\}$ by \cref{nb:catalogue}. This reduces the lemma to finite checks in these graphs, where we use only the properties listed above of $u_1,u_2,x_{i1}$ and $x_{i2}$.
	Check~B.9 verifies all statements of the lemma for every $j$ and every
	sequence of four vertices of $H_j$ that has these properties in place of
	$(u_1,u_2,x_{i2},x_{i1})$.
\end{proof}

We need one more computer-assisted lemma, which describes the neighborhoods of
the vertices $u_1$ and $u_2$. Its proof is mainly a finite check similar to
the one in the proof of \cref{nb:catalogue}, and like that proof it uses
\cref{nb:KM}.

\begin{lemma}[computer-assisted]\label{ms:lem:ten-independent-four}
	Let $j\in\{1,2\}$ be such that $y_{1j}\ne y_{2j}$, and let $H=G_{u_j}$.
	Then
	\begin{itemize}
		\item $S=\{v_1,v_2,y_{1j},y_{2j}\}$ is an independent set of four vertices
		of degree three in $H$,
		\item $H$ has exactly two components, each with five vertices, and
		\item each component contains two vertices of $S$, both of which are
		adjacent to exactly the other three vertices of the component, and these
		three vertices induce $K_2\cup K_1$ or $P_3$.
	\end{itemize}
\end{lemma}

\begin{proof}
 It follows from the definition
	of the morningstar that $S$ is independent and that its vertices have degree
	three in $H$.

	Since $u_j\in V_{10}\setminus P$, \cref{ext:dirac,lem:triangles,nb:completion}, the last applied with
	$|I|=d(u_j)-6=4$, show that $H$ has the following properties.
	\begin{enumerate}
		\item[(D1)] $\alpha(H)\le4$ and $\Delta(H)\le4$.
		\item[(D2)] For every independent set $I$ of four vertices of $H$ and every
		graph $F$ with $V(F)=V(H)\setminus I$ that has property $(*)$ by
		\cref{nb:KM}, the graph $H+E(F)$ has no $K_6$-minor.
	\end{enumerate}
	Since $u_j\notin P$, the graph $H$ is $K_4$-free. Moreover:
	\begin{enumerate}
		\item[(D3)] There is no edge $xy$ of $H$ together with a set
		$X\subseteq V(H)\setminus\{x,y\}$ of size five such that every vertex of $X$
		is adjacent to $x$ or $y$ and $V(H)\subseteq\{x,y\}\cup N_H[X]$.
	\end{enumerate}
	Indeed, otherwise \cref{thm:contraction-five}, applied to the
	triangle $\{x,y,u_j\}$ with $z=u_j$, to the set $X$, and with $u_j$ in the
	role of $u$, would give two nonadjacent vertices in
	$N(u_j)\setminus(\{x,y,u_j\}\cup N[X])$, which is empty.

	The verifier~\cite{verifier} (Appendix~\ref{nb:verification}, Check~B.10)
	generates, up to isomorphism, all pairs consisting of a $K_4$-free graph on
	ten vertices satisfying (D1) and an independent set of four vertices of
	degree three in this graph; there are $5112$ of them. Of these, $254$
	satisfy (D3), and $3$ of those satisfy (D2). As $H$ is a $K_4$-free graph on
	ten vertices, satisfying (D1)--(D3), the pair $(H,S)$ is
	isomorphic to one of these $3$ pairs, and each of them has the structure
	stated in the last two items of the lemma. 
\end{proof}

Let $j\in\{1,2\}$ with $y_{1j}\ne y_{2j}$. Then 
\cref{ms:lem:ten-independent-four} gives us very detailed information about the structure of the graph $G_{u_j}$. Most of the remaining work in the proof of \cref{ms:thm:no-morningstar} is devoted to ensuring that \cref{ms:lem:ten-independent-four} is applicable and resolving overlaps between neighborhoods of the core vertices.

\subsection{The body of a morningstar}\label{ms:sec:body}

The main result of this subsection is \cref{ms:thm:body}, which shows that every morningstar consists of $12$ vertices, that is, the vertices $x_{ij},y_{ij}$ for $(i,j)\in\{1,2\}^2$ are pairwise distinct.

It is not hard to see that by symmetry it suffices to show $x_{12} \neq x_{22}$. We will give the details in the proof of \cref{ms:thm:body} at the end of the subsection. Thus our intermediate results will use the following assumption:
\begin{equation}
			a=x_{12}=x_{22}, \tag{$\dagger$} \label{ms:eq:shared-x}
\end{equation}
with the goal of eventually reaching a contradiction.

Under~\eqref{ms:eq:shared-x}, the vertex $a$ is adjacent to $v_1$ and $v_2$
by~(\ref{ms:cond:cycles}) and to $u_1$ by \cref{ms:lem:opposite-spike},
so $a\in A_{11}\cap A_{21}$. For $i=1,2$ let
\[
 D_i=N_{G_{v_i}}(u_1)\cap N_{G_{v_i}}(a)\qquad\text{and}\qquad k_i=|D_i|;
\]
these are the set $D$ and the number $k$ of \cref{ms:lem:catalogue} for
this $i$, so $k_i\le2$.

We will repeatedly apply \cref{ms:lem:stars} to
the nonadjacent vertices $v_1,v_2$ of degree nine and disjoint independent
pairs $S,T$ contained in $N(v_1)\cap N(v_2)$: to obtain a contradiction, it
suffices to exhibit an ordering $(S,T)$ of the two pairs for which
$\ext_{G_{v_1}}(S;T)$ and $\ext_{G_{v_2}}(T;S)$ are nonempty and one of them
has at least two elements.

\begin{lemma}\label{ms:lem:not-both-two}
	Suppose that \eqref{ms:eq:shared-x} holds. Then $k_1$ and $k_2$ are not
	both two.
\end{lemma}

\begin{proof}
	Suppose that $k_1=k_2=2$. The vertices of
	$\{v_1,v_2\}\cup D_1\cup D_2$ are common neighbors of $u_1$ and $a$.
	By \cref{lem:triangles}, we have $D_1=D_2$. Let $T=\{a,u_2\}$.
	By \cref{ms:lem:catalogue}(\ref{ms:cat:common}), for each $i=1,2$
	the sets $\ext_{G_{v_i}}(D_i;T)$ and $\ext_{G_{v_i}}(T;D_i)$
	are nonempty, and at least one of them has at least two elements.
	This contradicts \cref{ms:lem:stars}.
\end{proof}

Next we exclude a particular case of overlap of neighborhoods of the core vertices.

\begin{lemma}\label{ms:lem:shared-core-neighbour}
	Suppose that \eqref{ms:eq:shared-x} holds. Then no vertex is adjacent to all four vertices of $C$.
\end{lemma}

\begin{proof}
	Suppose that $c$ is adjacent to all vertices of
	$C$. By~(\ref{ms:cond:pairs}), $y_{12}=y_{22}$; call this vertex $y$.
	We proceed via a series of claims.

	\begin{claim}\label{ms:clm:ac-edge}
		$ac\in E(G)$.
	\end{claim}

	\begin{proof}
		Otherwise, by \cref{ms:lem:catalogue}(\ref{ms:cat:c-out}), applied in
		$G_{v_1}$ and $G_{v_2}$ with $S=\{u_1,u_2\}$ and $T=\{a,c\}$, we have
		$|\ext_{G_{v_1}}(S;T)|\ge2$ and $\ext_{G_{v_2}}(T;S)\ne\varnothing$,
		contrary to \cref{ms:lem:stars}.
	\end{proof}

	\begin{claim}\label{ms:clm:some-k-one}
		$k_i=1$ for some $i\in\{1,2\}$.
	\end{claim}

	\begin{proof}
		By \cref{ms:clm:ac-edge}, $c$ is a common neighbor of $u_1$ and $a$
		in $G_{v_i}$, so $k_i\ge1$ for $i=1,2$. As $k_1,k_2\le2$, the claim
		follows from \cref{ms:lem:not-both-two}.
	\end{proof}

	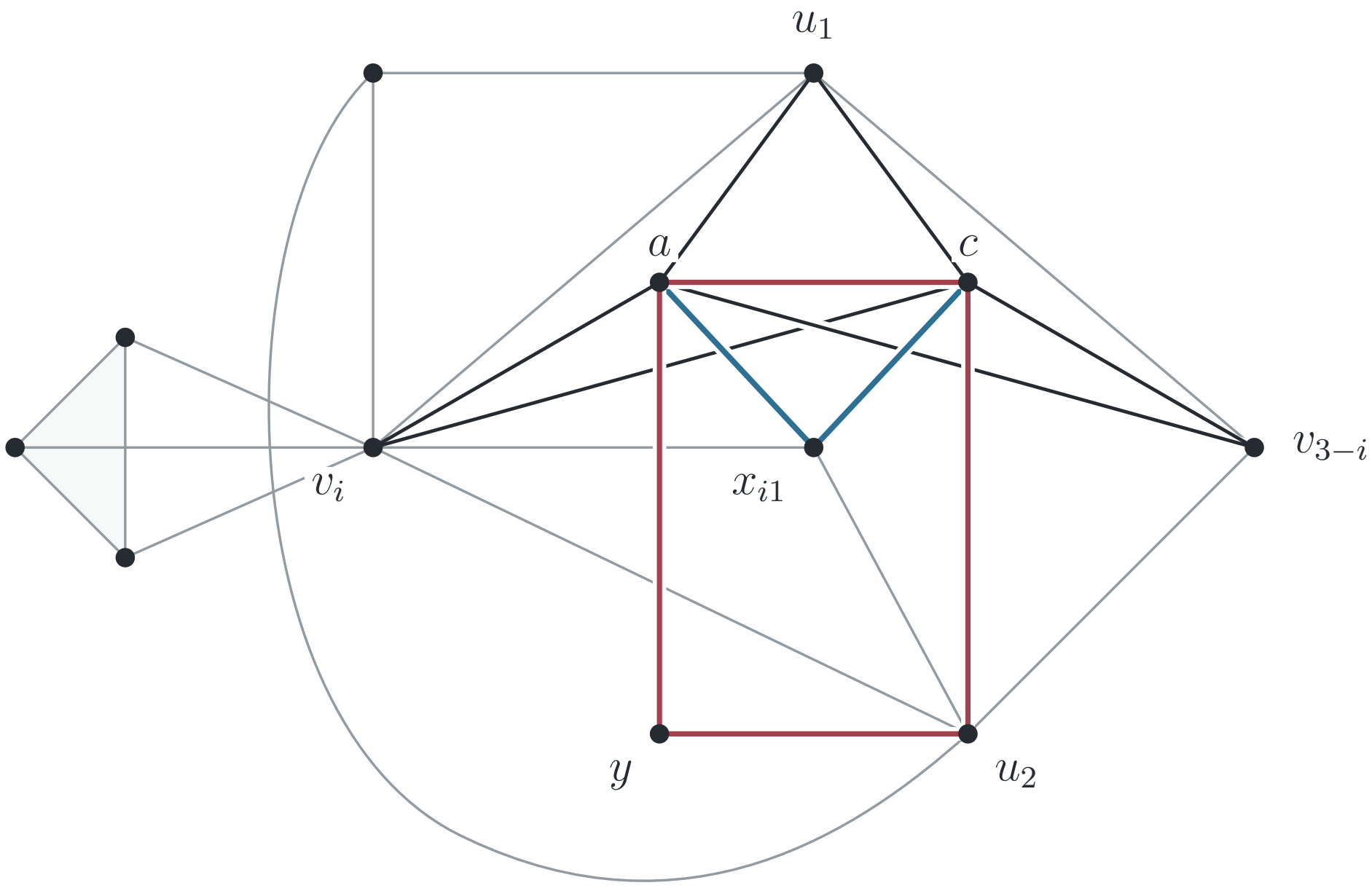
\begin{figure}[htbp]
		\centering
		\begingroup
\definecolor{ink}{HTML}{252B31}
\definecolor{support}{HTML}{929BA1}
\definecolor{cyclecolor}{HTML}{A5404E}
\definecolor{lemmacolor}{HTML}{2D7094}

\begin{tikzpicture}[x=1cm,y=1cm,line cap=round,line join=round,
 every node/.style={font=\large,text=ink},
 scaffold/.style={draw=support,line width=.65pt},
 fixed/.style={draw=ink,line width=.9pt},
 cross/.style={preaction={draw=white,line width=3.5pt}},
 cyc/.style={draw=cyclecolor,line width=1.35pt},
 lemma/.style={draw=lemmacolor,line width=1.45pt},
 vertex/.style={circle,fill=ink,inner sep=0pt,minimum size=5pt},
 lab/.style={fill=white,inner sep=1.7pt}]

\coordinate (a) at (-1.4,1.5);
\coordinate (c) at (1.4,1.5);
\coordinate (d) at (0,0);
\coordinate (u1) at (0,3.4);
\coordinate (u2) at (1.4,-2.6);
\coordinate (y) at (-1.4,-2.6);
\coordinate (vi) at (-4,0);
\coordinate (vj) at (4,0);
\coordinate (r) at (-4,3.4);
\coordinate (t1) at (-7.25,0);
\coordinate (t2) at (-6.25,1.0);
\coordinate (t3) at (-6.25,-1.0);

\fill[support!7] (t1)--(t2)--(t3)--cycle;
\draw[scaffold] (t1)--(t2)--(t3)--cycle;
\foreach \z in {t1,t2,t3,r,u1,u2,d} {\draw[scaffold] (vi)--(\z);}
\draw[scaffold] (u1)--(r);
\draw[scaffold] (r)
  .. controls (-5.40,2.10) and (-5.35,-2.55) .. (-3.15,-3.55)
  .. controls (-1.15,-4.50) and (.40,-3.50) .. (u2);
\draw[scaffold] (u2)--(d);
\draw[scaffold] (vj)--(u1);
\draw[scaffold] (vj)--(u2);

\draw[fixed] (u1)--(a);
\draw[fixed] (u1)--(c);
\draw[fixed] (vi)--(a);
\draw[fixed] (vi)--(c);
\draw[fixed,cross] (vj)--(a);
\draw[fixed] (vj)--(c);
\draw[lemma,cross] (a)--(d)--(c);

\draw[cyc,cross] (c)--(u2)--(y)--(a)--cycle;

\foreach \z in {a,c,d,u1,u2,y,vi,vj,r,t1,t2,t3}
  \node[vertex] at (\z) {};

\node[above=5pt,lab] at (a) {$a$};
\node[above=5pt,lab] at (c) {$c$};
\node[below left=5pt,lab] at (d) {$x_{i1}$};
\node[above=5pt] at (u1) {$u_1$};
\node[below right=5pt,lab] at (u2) {$u_2$};
\node[below left=5pt,lab] at (y) {$y$};
\node[below left=5pt,lab] at (vi) {$v_i$};
\node[right=6pt] at (vj) {$v_{3-i}$};
\end{tikzpicture}
\endgroup
		\caption{The configuration in the proof of \cref{ms:clm:not-h12}
		under the assumptions $k_i=1$ and $G_{v_i}\cong H_{12}$. Blue edges are supplied by
		\cref{ms:lem:catalogue}(\ref{ms:cat:c-one}); the cycle $cu_2yac$
		is shown in red.}
		\label{fig:ms-h12-contradiction}
	\end{figure}

	\begin{claim}\label{ms:clm:not-h12}
		Let $i\in\{1,2\}$. If $k_i=1$, then $G_{v_i}\not\cong H_{12}$.
	\end{claim}

	\begin{proof}
		Otherwise, by \cref{ms:clm:ac-edge} and
		\cref{ms:lem:catalogue}(\ref{ms:cat:c-one}), $ax_{i1},cx_{i1}\in E(G)$.
		Thus $u_1,v_1,v_2,x_{i1}$ are four common neighbors of the adjacent
		vertices $a$ and $c$; they are distinct, as $x_{i1}\notin C$. Now $cu_2yac$
		is a cycle: $cu_2\in E(G)$ by the choice of $c$, $u_2ya$ is a path
		by~(\ref{ms:cond:cycles}), and $y\ne c$, since $y$ is not adjacent to
		$v_i$, unlike $c$. See Figure~\ref{fig:ms-h12-contradiction}.
		
		 Neither $u_2$ nor $y$ is one of $u_1,v_1,v_2,x_{i1}$:
		$u_2$ is the fourth vertex of $C$, and $y$ lies outside $C$ and has
		degree nine, unlike $x_{i1}$. This contradicts \cref{lem:fourtri}.
	\end{proof}

	\begin{claim}\label{ms:clm:both-k-one}
		For $i=1,2$, we have $k_i=1$  and there is a
		vertex $r_i \in N(v_i)$ such that the edges of $G_{v_i}$ with both ends in
		$Z_i=\{u_1,u_2,a,c,x_{i1},r_i\}$ are $u_1a$, $u_1c$, $u_1r_i$, $u_2c$,
		$u_2x_{i1}$, $u_2r_i$, $ac$, $ax_{i1}$, $x_{i1}r_i$ and possibly
		$cr_i$, and the three vertices of $V(G_{v_i})\setminus Z_i$ form a triangle with no
		neighbor in $Z_i$.
	\end{claim}

	\begin{proof}
		By \cref{ms:clm:some-k-one,ms:clm:not-h12}, there is an
		$i$ with $k_i=1$ and $G_{v_i}\not\cong H_{12}$. For this $i$, by \cref{ms:lem:catalogue}(\ref{ms:cat:c-one})
		there is a vertex $r_i$ satisfying the conditions of the claim. In particular, $u_1ax_{i1}r_iu_1$ is an induced cycle. By
		\cref{lem:triangles,lem:fourtri}, $t(u_1a)\le3$. As
		$v_1,v_2,c$ are common neighbors of $u_1$ and $a$, they are all of them.
		Since $v_1v_2\notin E(G)$, it follows that $D_1=D_2=\{c\}$, and so
		$k_1=k_2=1$. It follows that the conclusion of the claim also holds for $3-i$ in place of $i$.
	\end{proof}

	\begin{claim}\label{ms:clm:distinct}
		$r_1\ne r_2$ and $x_{11}\ne x_{21}$. Hence $y_{11}\ne y_{21}$.
	\end{claim}

	\begin{proof}
		If $r_1=r_2=r$, let $S=\{u_1,u_2\}$ and $T=\{a,r\}$; if $x_{11}=x_{21}$, let
		$S=\{u_1,u_2\}$ and $T=\{c,x_{11}\}$. In either case $S$ and $T$ are disjoint
		pairs in $N(v_1)\cap N(v_2)$, and they are independent, since by \cref{ms:clm:both-k-one} neither $ar_i$
		nor $cx_{i1}$ is an edge. By the same claim, the three vertices of $G_{v_i}$
		outside $Z_i$ belong to both $\ext_{G_{v_i}}(S;T)$ and
		$\ext_{G_{v_i}}(T;S)$, for $i=1,2$. This
		contradicts \cref{ms:lem:stars}.
		
		Thus $x_{11}\ne x_{21}$,
		and so $y_{11}\ne y_{21}$ by definition of the morningstar.
	\end{proof}

As $y_{11}\ne y_{21}$,
by \cref{ms:lem:ten-independent-four}, applied with $j=1$, the sets
	$A_{11}$ and $A_{21}$ are equal or disjoint. However, by
	\cref{ms:clm:both-k-one}, $A_{i1}=N_{G_{v_i}}(u_1)=\{a,c,r_i\}$ for
	$i=1,2$, and by \cref{ms:clm:distinct} these sets are distinct, while
	they intersect. This contradiction proves the lemma.
\end{proof}

We use \cref{ms:lem:shared-core-neighbour} to further control the intersection of spike pairs at degree ten core vertices.

\begin{lemma}\label{ms:lem:spike-intersections}
Suppose that \eqref{ms:eq:shared-x} holds. Then $A_{11}\cap A_{21}=\{a\}$ and
$A_{12}\cap A_{22}=\varnothing$.
\end{lemma}

\begin{proof}
Recall that $a\in A_{11}\cap A_{21}$. Let $w\in(A_{11}\cap A_{21})\setminus\{a\}$.
Then $w$ is adjacent to $v_1$, $v_2$ and $u_1$, and hence, by
\cref{ms:lem:shared-core-neighbour}, not to $u_2$. If $aw\notin E(G)$, then
\cref{ms:lem:catalogue}(\ref{ms:cat:u1-nbr}), applied in $G_{v_1}$ and $G_{v_2}$ with
$S=\{u_1,u_2\}$ and $T=\{a,w\}$, gives $\ext_{G_{v_1}}(S;T)\ne\varnothing$ and
$|\ext_{G_{v_2}}(T;S)|\ge2$, contrary to \cref{ms:lem:stars}. Hence
$aw\in E(G)$ and $w\in D_1\cap D_2$, so $k_1,k_2\ge1$ and, by
\cref{ms:lem:not-both-two} $k_i=1$ for some $i$. By
\cref{ms:lem:catalogue}(\ref{ms:cat:common}) for this $i$, $w$
is then adjacent to $u_2$, a contradiction. Thus $A_{11}\cap A_{21}=\{a\}$.

Consider now $w\in A_{12}\cap A_{22}$. Then $w$ is adjacent to $v_1$, $v_2$ and
$u_2$, and hence, by \cref{ms:lem:shared-core-neighbour}, not to $u_1$.
Let $S=\{u_1,w\}$ and $T=\{a,u_2\}$. As $k_1,k_2\le2$ and, by
\cref{ms:lem:not-both-two}, they are not both two, by symmetry we may
assume that $k_1\le1$. By \cref{ms:lem:catalogue}(\ref{ms:cat:u2-nbr}), applied in
$G_{v_1}$ and $G_{v_2}$,
$\ext_{G_{v_1}}(S;T)$ and $\ext_{G_{v_1}}(T;S)$ are nonempty and one of them has at
least two elements, and $\ext_{G_{v_2}}(T;S)$ is nonempty. If
$|\ext_{G_{v_1}}(S;T)|\ge2$, \cref{ms:lem:stars} gives a contradiction.
Otherwise $|\ext_{G_{v_1}}(T;S)|\ge2$. If $\ext_{G_{v_2}}(S;T)\ne\varnothing$, we
apply \cref{ms:lem:stars} to the ordering $(T,S)$; if
$\ext_{G_{v_2}}(S;T)=\varnothing$, then $|\ext_{G_{v_2}}(T;S)|\ge2$ by
\cref{ms:lem:catalogue}(\ref{ms:cat:u2-nbr}), and we apply it to the ordering $(S,T)$.
In all cases we obtain a contradiction, so $A_{12}\cap A_{22}=\varnothing$.
\end{proof}

We are now ready to prove the main result of this subsection.

\begin{lemma}\label{ms:thm:body}
	The vertices $x_{ij},y_{ij}$ for  $(i,j)\in\{1,2\}^2$ are pairwise distinct.
\end{lemma}

\begin{proof}
	
As the vertices $x_{ij}$ have degree ten and the vertices $y_{ij}$ degree nine, we have $x_{ij} \neq y_{i',j'}$ for all $i,j,i',j' \in \{1,2\}$.
Suppose that the eight vertices are not distinct. Thus 
there are $(i,j)\ne(i',j')$ with $x_{ij}=x_{i'j'}$ and $y_{ij}=y_{i'j'}$. By
\cref{ms:lem:opposite-spike} and the definition of the morningstar $x_{ij}$ is
	adjacent to $u_{3-j}$ and not to $u_j$, so $j=j'$ and $i\ne i'$. Thus
	$x_{1j}=x_{2j}$, and by symmetry we may assume that \eqref{ms:eq:shared-x} holds.
	
By
\cref{ms:lem:spike-intersections}, $A_{11}\cap A_{21}=\{a\}$ and
$A_{12}\cap A_{22}=\varnothing$. As $x_{11}\in A_{12}$ and $x_{21}\in A_{22}$
by \cref{ms:lem:opposite-spike}, we have $x_{11}\ne x_{21}$, and
hence $y_{11}\ne y_{21}$. So
\cref{ms:lem:ten-independent-four}, applied with $j=1$, shows that
$A_{11}$ and $A_{21}$ are equal or disjoint. This contradicts
$A_{11}\cap A_{21}=\{a\}$.
\end{proof}

\subsection{Excluding morningstars}\label{ms:sec:exclusion}

In this subsection we finish the proof of \cref{ms:thm:no-morningstar}. We start by showing that the spikes at each core vertex of degree ten are disjoint.

\begin{lemma}\label{ms:thm:spikes}
For each $j\in\{1,2\}$:
\begin{enumerate}[label=\textup{(\roman*)}]
\item $A_{1j}\cap A_{2j}=\varnothing$;
\item $y_{2j}$ is complete to $A_{1j}$, and $y_{1j}$ is complete to $A_{2j}$.
\end{enumerate}
\end{lemma}

\begin{proof}
By symmetry we assume $j=1$. By \cref{ms:thm:body}, $y_{11}\ne y_{21}$, so
\cref{ms:lem:ten-independent-four} applies with $j=1$. In particular,
$A_{11}=N_{G_{u_1}}(v_1)$ and $A_{21}=N_{G_{u_1}}(v_2)$ are equal or
disjoint.

Suppose first that $A_{11}=A_{21}$ and denote this shared spike by $A$. By \cref{ms:lem:opposite-spike} and
\cref{ms:thm:body}, $x_{12}$ and $x_{22}$ are distinct vertices of
$A$, and neither is adjacent to $u_2$. For $i\in\{1,2\}$, we have
$N_{G_{v_i}}(u_1)=A$. The vertex $x_{3-i,2}\in A\setminus\{x_{i2}\}$ is not
adjacent to $u_2$, so \cref{ms:lem:catalogue}(\ref{ms:cat:distinguished}),
applied with this $i$ and $b=x_{3-i,2}$, shows that $x_{i2}$ is the unique vertex of $A$ whose degree
in $G[A]$ differs from the degrees of the other two vertices. Applying this
with $i=1$ and $i=2$ gives $x_{12}=x_{22}$, a contradiction. This
proves~(i).

By~(i) and \cref{ms:lem:ten-independent-four}, $v_1$ and $v_2$ lie in
different components of $G_{u_1}$, each containing one of $y_{11},y_{21}$.
Suppose that $v_1$ and $y_{11}$ lie in the same component. Then
$N_{G_{u_1}}(v_1)=N_{G_{u_1}}(y_{11})=A_{11}$, and $G[A_{11}]$ is isomorphic to $K_2\cup K_1$ or $P_3$. Let
$S=\{u_1,x_{11}\}$, and let $T\subseteq A_{11}$ be an independent pair. These
pairs are disjoint and independent, since $x_{11}$ is not adjacent to $u_1$,
and they are contained in $N(v_1)\cap N(y_{11})$. 

Let
$\ell=|A_{11}\cap N(x_{11})|$.

In $G_{y_{11}}$, the vertices $u_1$ and $x_{11}$ are nonadjacent of degree
three by~(\ref{ms:cond:cycles}), and
$N_{G_{y_{11}}}(u_1)=N_{G_{u_1}}(y_{11})=A_{11}$; in particular
$A_{11}\subseteq N(y_{11})$, so $A_{11}\cap N_{G_{y_{11}}}(x_{11})$ has $\ell$
elements. As $T\subseteq A_{11}$, the set $\ext_{G_{y_{11}}}(S;T)$ consists
of the vertices of $G_{y_{11}}$ outside
$S\cup A_{11}\cup N_{G_{y_{11}}}(x_{11})$, so it has $9-2-(6-\ell)=\ell+1$
elements. In $G_{v_1}$, we have $N_{G_{v_1}}(u_1)=A_{11}$, so
$|N_{G_{v_1}}(u_1)\cap N_{G_{v_1}}(x_{11})|=\ell$, and
\cref{ms:lem:catalogue}(\ref{ms:cat:roots}), applied with $i=1$ and
$w=x_{11}$, shows that $\ext_{G_{v_1}}(T;S)$ is nonempty, and has at least
two elements if $\ell=0$. Hence $\ext_{G_{y_{11}}}(S;T)$ and
$\ext_{G_{v_1}}(T;S)$ are both nonempty, and the first has at least two
elements if $\ell\ge1$, while the second has at least two elements if
$\ell=0$. This contradicts \cref{ms:lem:stars}, applied with $v=y_{11}$
and $v'=v_1$. Hence $v_1$ shares
its component with $y_{21}$, and $v_2$ with $y_{11}$, and
\cref{ms:lem:ten-independent-four} gives $N_{G_{u_1}}(y_{21})=A_{11}$ and
$N_{G_{u_1}}(y_{11})=A_{21}$. This proves~(ii).
\end{proof}

At this point we know almost all of the structure of $G_{u_j}$.

\begin{lemma}\label{ms:lem:component-partners}
For each $j\in\{1,2\}$, the components of $G_{u_j}$ have vertex sets
$\{v_1,y_{2j}\}\cup A_{1j}$ and $\{v_2,y_{1j}\}\cup A_{2j}$. In each of
them, the two vertices $v_i$ and $y_{3-i,j}$ are adjacent to exactly the
three vertices of $A_{ij}$, and $G[A_{ij}]$ is $K_2\cup K_1$ or $P_3$.
\end{lemma}

\begin{proof}
By \cref{ms:thm:body}, $y_{1j}\ne y_{2j}$, so
\cref{ms:lem:ten-independent-four} applies to this $j$. The lemma
follows from this and \cref{ms:thm:spikes}.
\end{proof}

\begin{figure}[H]
\centering
\begingroup
\definecolor{msink}{HTML}{29333B}
\definecolor{msblue}{HTML}{286C98}
\definecolor{msred}{HTML}{B3424D}
\definecolor{mspurple}{HTML}{502465}
\begin{tikzpicture}[x=1.08cm,y=1cm,line cap=round,line join=round,
  every node/.style={font=\small,text=msink},
  vertex/.style={circle,fill=msink,inner sep=0pt,minimum size=4.5pt},
  edge/.style={draw=msink,line width=.75pt},
  attachment/.style={draw=msink,line width=.85pt},
  core/.style={draw=mspurple,line width=1.6pt,
    preaction={draw=white,line width=3pt}},
  xyedge/.style={draw=msblue,line width=1.1pt,
    preaction={draw=white,line width=3.2pt}},
  nonedge/.style={draw=msred,line width=.7pt,dash pattern=on 3pt off 2.5pt},
  spike/.style={draw=msink!55,fill=msink!3,rounded corners=7pt,
    minimum width=1.95cm,minimum height=1.05cm,inner sep=0pt},
  lab/.style={fill=white,inner sep=1.5pt}]

\coordinate (v1) at (-1.05,0);
\coordinate (v2) at (1.05,0);
\coordinate (u1) at (0,1.7);
\coordinate (u2) at (0,-1.7);
\coordinate (y21) at (-4.1,3.3);
\coordinate (y11) at (4.1,3.3);
\coordinate (y22) at (-4.1,-3.3);
\coordinate (y12) at (4.1,-3.3);
\node[spike] (A11) at (-4.1,1.7) {};
\node[spike] (A21) at (4.1,1.7) {};
\node[spike] (A12) at (-4.1,-1.7) {};
\node[spike] (A22) at (4.1,-1.7) {};
\coordinate (x12) at (-4.5,1.7);
\coordinate (x22) at (4.5,1.7);
\coordinate (x11) at (-4.5,-1.7);
\coordinate (x21) at (4.5,-1.7);

\draw[nonedge] (A11.north east)
  .. controls (-1.8,2.95) and (1.8,2.95) .. (A21.north west);
\draw[nonedge] (A12.south east)
  .. controls (-1.8,-2.95) and (1.8,-2.95) .. (A22.south west);

\draw[attachment] (u1)--(A11.east) (u1)--(A21.west);
\draw[attachment] (u2)--(A12.east) (u2)--(A22.west);
\draw[attachment] (v1)--(A11.south east) (v1)--(A12.north east);
\draw[attachment] (v2)--(A21.south west) (v2)--(A22.north west);
\draw[attachment] (y21)--(A11.north) (y11)--(A21.north);
\draw[attachment] (y22)--(A12.south) (y12)--(A22.south);
\draw[edge] (y21)--(u1)--(y11) (y22)--(u2)--(y12);
\draw[xyedge] (x11)--(y11);
\draw[xyedge] (x21)--(y21);
\draw[xyedge] (x12)--(y12);
\draw[xyedge] (x22)--(y22);
\draw[core] (v1)--(u1)--(v2)--(u2)--cycle;

\foreach \z in {v1,v2,y11,y12,y21,y22}
  \draw[draw=orange!75!black,fill=white,line width=.85pt]
    (\z) circle[radius=4.5pt];
\foreach \x/\y in {-4.1/1.7,4.1/1.7,-4.1/-1.7,4.1/-1.7} {
  \pgfmathsetmacro{\inside}{\x-sign(\x)*.32}
  \node[vertex] at (\inside,\y+.22) {};
  \node[vertex] at (\inside,\y-.22) {};
}
\foreach \z in {v1,v2,u1,u2,y11,y12,y21,y22,x11,x12,x21,x22}
  \node[vertex] at (\z) {};
\node[above left=6pt,lab] at (v1) {$v_1$};
\node[above right=6pt,lab] at (v2) {$v_2$};
\node[above=5pt,lab] at (u1) {$u_1$};
\node[below=5pt,lab] at (u2) {$u_2$};
\foreach \z/\t in {y21/y_{21},y22/y_{22}}
  \node[left=7pt,lab] at (\z) {$\t$};
\foreach \z/\t in {y11/y_{11},y12/y_{12}}
  \node[right=7pt,lab] at (\z) {$\t$};
\foreach \z/\t in {x12/x_{12},x11/x_{11}}
  \node[left=3pt,lab] at (\z) {$\t$};
\foreach \z/\t in {x22/x_{22},x21/x_{21}}
  \node[right=3pt,lab] at (\z) {$\t$};
\node[above left=1pt,lab] at (A11.north west) {$A_{11}$};
\node[above right=1pt,lab] at (A21.north east) {$A_{21}$};
\node[below left=1pt,lab] at (A12.south west) {$A_{12}$};
\node[below right=1pt,lab] at (A22.south east) {$A_{22}$};
\end{tikzpicture}
\endgroup
\caption{The morningstar and its spikes, drawn pairwise disjoint for this illustration. Orange circles mark the independent set $\{v_1,v_2,y_{11},y_{12},y_{21},y_{22}\}$. Each spike induces one or two edges. The spike $A_{ij}$ is anticomplete to $\{v_{3-i},u_{3-j}, y_{ij}\}$, but corresponding non-edges are not shown.}
\label{fig:morningstar-spikes}
\end{figure}
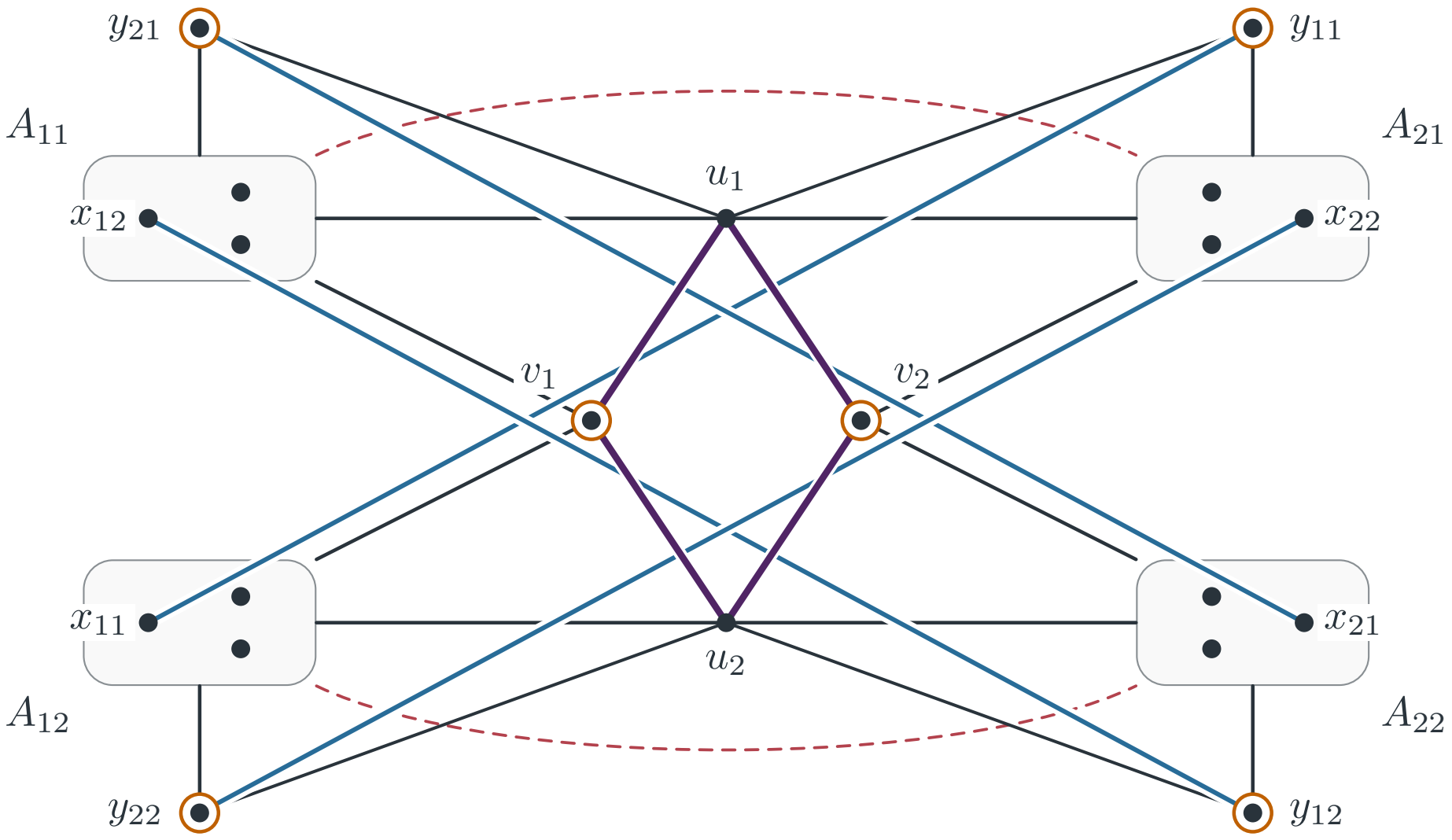

By \cref{ms:lem:component-partners} for each $j$, the spikes $A_{1j}$ and $A_{2j}$ are
anticomplete to each other, and no vertex of $A_{ij}$ is adjacent to
$v_{3-i}$. In particular, $A_{1j}\cap A_{2j'}=\varnothing$ for all
$j,j'\in\{1,2\}$, since every vertex of $A_{2j'}$ is adjacent to $v_2$. Thus the only possible intersection between spikes is between $A_{i1}$ and $A_{i2}$ for some $i$. We further limit these intersections in the next lemma. Figure~\ref{fig:morningstar-spikes} shows some of the adjacencies and non-adjacencies between vertices of the  morningstar and its spikes established so far.

\begin{lemma}\label{ms:lem:row-overlaps}
For $i\in\{1,2\}$ let $O_i=A_{i1}\cap A_{i2}$. Then $O_i$ is contained in an
independent pair contained in $A_{i1}$, and in one contained in $A_{i2}$.
Moreover, $|O_1|+|O_2|\le1$.
\end{lemma}

\begin{proof}
If $O_i$ contained an edge, its ends would have five distinct common
neighbors, namely $v_i$, $u_1$, $u_2$, $y_{3-i,1}$ and $y_{3-i,2}$, by
\cref{ms:lem:component-partners} and \cref{ms:thm:body},
contrary to \cref{lem:triangles}. Hence $O_i$ is independent.

Suppose that $x\in O_i$ is the vertex of degree two in $G[A_{ij}]\cong P_3$
for some $j$. Then $v_i$, $y_{3-i,j}$ and the two vertices of
$A_{ij}\setminus\{x\}$ are four common neighbors of $u_j$ and $x$. As
$x\in A_{i,3-j}$ is adjacent to $u_{3-j}$, the edge $u_jx$ lies in the
four-cycle $u_jv_{3-i}u_{3-j}xu_j$. Its vertices $v_{3-i}$ and $u_{3-j}$ are
not among the four common neighbors above, since $v_i$ is the only one of
those in $C$ (spikes and the vertices $y_{i'j'}$ avoid $C$). This contradicts
\cref{lem:fourtri}. In
$K_2\cup K_1$ and in $P_3$, every independent set avoiding the vertex of
degree two (if any) is contained in an independent pair, which proves the
first assertion.

Suppose that $|O_1|+|O_2|\ge2$, and choose independent pairs
$Q_i\subseteq A_{i2}$ with $O_i\subseteq Q_i$. Apply \cref{lem:traces}
with
\[
 D=\{u_1,u_2\},\qquad B_1=\{u_1,v_1,v_2,y_{11},y_{21}\},\qquad
 B_2=\{u_2\}\cup Q_1\cup Q_2.
\]
These sets are disjoint, since spikes avoid $C$ and the vertices $y_{ij}$,
and they induce stars. The set $B_1\setminus D = \{v_1,v_2,y_{11},y_{21}\}$ is independent
by~(\ref{ms:cond:independent}), and $B_2\setminus D$ is independent since
$A_{12}$ and $A_{22}$ are anticomplete. At $u_1$, the set $B_1\setminus D$
saves three colors and $B_2\setminus D\supseteq O_1\cup O_2$, a set of size
at least two in $N(u_1)$, saves at least one. At $u_2$, the set
$B_2\setminus D$ saves three colors and $\{v_1,v_2\}\subseteq B_1\setminus D$
saves one. As $u_1u_2\notin E(G)$, both vertices have ten neighbors outside
$D$, so $f(u_1),f(u_2)\ge7-10+4=1$, and $G[D]$ is $f$-choosable by
\cref{lem:choosable}(1), a contradiction.
\end{proof}

We are now ready to exclude the morningstars in $G$.

\begin{proof}[Proof of \cref{ms:thm:no-morningstar}]
By \cref{ms:lem:row-overlaps} and symmetry, we may assume that
$A_{11}\cap A_{12}=\varnothing$. Choose an independent pair
$R\subseteq A_{11}$, and an independent pair $Q\subseteq A_{21}$ containing
$A_{21}\cap A_{22}$, and let $c$ be the vertex of $A_{21}\setminus Q$. Then
$c\notin A_{22}$, so $cu_2\notin E(G)$. As $G[A_{21}]$ is $K_2\cup K_1$ or
$P_3$ and $Q$ is an independent pair, $c$ has a neighbor in $Q$.

Since $N_{G_{v_2}}(u_1)=A_{21}\supseteq Q$,
\cref{ms:lem:catalogue}(\ref{ms:cat:roots}), applied with $i=2$,
$w=u_2$ and $T=Q$, gives a vertex $z\in N(v_2)\setminus\{u_1,u_2\}$ such
that $Q\cup\{z\}$ is independent.
Then $z\ne c$, since $c$ has a neighbor in $Q$, and $z\notin R$, since no
vertex of $A_{11}$ is adjacent to $v_2$.

Apply \cref{lem:traces} with
\[
 D=\{v_1,u_1,v_2\},\qquad B_1=\{v_1,u_1,u_2,c\}\cup R,\qquad
 B_2=\{v_2,z\}\cup Q.
\]
See Figure~\ref{fig:morningstar-proof}.

\begin{figure}[htbp]
\centering
\begingroup
\definecolor{mspink}{HTML}{29333B}
\definecolor{mspred}{HTML}{B3424D}
\definecolor{msppurple}{HTML}{502465}
\definecolor{mspteal}{HTML}{217D70}
\definecolor{mspmint}{HTML}{D8EEE8}
\definecolor{mspgold}{HTML}{A46B0A}
\definecolor{mspcream}{HTML}{FFF0C7}
\definecolor{mspspikeborder}{HTML}{AEB5B8}
\definecolor{mspspikefill}{HTML}{FAFBFB}
\definecolor{mspattachment}{HTML}{7D878E}
\definecolor{msprfill}{HTML}{EAF6F2}
\definecolor{mspqfill}{HTML}{FFF7E1}
\begin{tikzpicture}[x=.0106cm,y=-.0106cm,
  line cap=round,line join=round,
  every node/.style={text=mspink},
  edge/.style={draw=mspink,line width=.618pt},
  attachment/.style={draw=mspattachment,line width=.573pt},
  nonedge/.style={draw=mspred,line width=.573pt,
    dash pattern=on 2.413pt off 2.111pt},
  lab/.style={anchor=base,fill=white,inner sep=1.2pt,outer sep=0pt,
    font=\fontsize{9.7}{11.5}\selectfont},
  corelab/.style={lab,font=\fontsize{10}{12}\selectfont},
  pairlab/.style={lab,font=\fontsize{9}{11}\selectfont}]

\path[use as bounding box] (0,65) rectangle (1600,900);
\coordinate (v1) at (620,560);
\coordinate (u1) at (800,325);
\coordinate (v2) at (980,560);
\coordinate (u2) at (800,810);
\coordinate (r1) at (220,278);
\coordinate (r2) at (350,315);
\coordinate (a) at (285,390);
\coordinate (c) at (1185,265);
\coordinate (q1) at (1265,315);
\coordinate (q2) at (1395,265);
\coordinate (z) at (1275,570);

\draw[draw=mspspikeborder,fill=mspspikefill,line width=.543pt,
  rounded corners=6.03pt] (125,225) rectangle (465,435);
\draw[draw=mspspikeborder,fill=mspspikefill,line width=.543pt,
  rounded corners=6.03pt] (1135,225) rectangle (1475,435);

\foreach \a/\b in {u1/r1,u1/r2,u1/v1,v1/u2,u1/c}
  \draw[draw=mspmint,line width=11.159pt] (\a)--(\b);
\foreach \a/\b in {v2/q1,v2/q2,v2/z}
  \draw[draw=mspcream,line width=11.159pt] (\a)--(\b);

\draw[draw=mspteal,fill=msprfill,line width=.543pt,
  rounded corners=8.44pt] (185,245) rectangle (385,340);
\draw[draw=mspgold,fill=mspqfill,line width=.543pt,
  rounded corners=8.44pt] (1231,235) rectangle (1431,345);

\draw[attachment] (u1)--(465,340) (v1)--(465,425)
  (u1)--(1135,340) (v2)--(1135,425);
\foreach \a in {r1,r2}
  \foreach \b in {u1,v1} \draw[edge] (\a)--(\b);
\foreach \a in {q1,q2}
  \foreach \b in {u1,v2} \draw[edge] (\a)--(\b);
\draw[draw=mspink,line width=.633pt]
  (u1)--(c) (v2)--(c) (v2)--(z) (c)--(q1);

\draw[nonedge] (465,235)
  .. controls (680,115) and (920,115) .. (1135,235);
\draw[nonedge] (u2)
  .. controls (500,740) and (485,430) .. (r2);
\draw[nonedge] (u2)
  .. controls (240,780) and (100,480) .. (r1);
\draw[nonedge] (c)
  .. controls (1110,485) and (1120,710) .. (815,805);
\draw[nonedge] (z)
  .. controls (1320,480) and (1300,395) .. (q1);
\draw[nonedge] (z)
  .. controls (1475,545) and (1500,355) .. (q2);

\foreach \a/\b in {v1/u1,u1/v2} {
  \draw[draw=white,line width=7.238pt] (\a)--(\b);
  \draw[draw=msppurple,draw opacity=.20,line width=6.635pt]
    (\a)--(\b);
  \draw[draw=msppurple,line width=1.206pt] (\a)--(\b);
}
\foreach \a/\b in {v2/u2,u2/v1} {
  \draw[draw=white,line width=2.714pt] (\a)--(\b);
  \draw[draw=black,line width=.905pt] (\a)--(\b);
}

\foreach \a in {v1,u1,u2,r1,r2,c}
  \draw[draw=mspteal,fill=white,line width=.844pt]
    (\a) circle[radius=3.317pt];
\foreach \a in {v2,q1,q2,z}
  \draw[draw=mspgold,fill=white,line width=.844pt]
    (\a) circle[radius=3.317pt];
\foreach \a in {v1,u1,v2,u2,r1,r2,a,c,q1,q2,z}
  \fill[mspink] (\a) circle[radius=1.478pt];

\node[corelab,anchor=base east] at (590,551) {$v_1$};
\node[corelab,anchor=base west] at (1010,551) {$v_2$};
\node[corelab] at (800,292) {$u_1$};
\node[corelab] at (800,853) {$u_2$};
\node[lab] at (1165,246) {$c$};
\node[lab,anchor=base west] at (1310,592) {$z$};
\node[pairlab,text=mspteal] at (285,239) {$R$};
\node[pairlab,text=mspgold] at (1331,232) {$Q$};
\node[lab,text=mspteal] at (674,382) {$B_1$};
\node[lab,text=mspgold] at (1100,520) {$B_2$};
\node[lab,text=msppurple] at (825,470) {$D$};
\node[lab] at (125,207) {$A_{11}$};
\node[lab] at (1475,207) {$A_{21}$};
\end{tikzpicture}
\endgroup
\caption{The sets $D$, $B_1$ and $B_2$ supplying the final contradiction in the proof of \cref{ms:thm:no-morningstar}.}
\label{fig:morningstar-proof}
\end{figure}
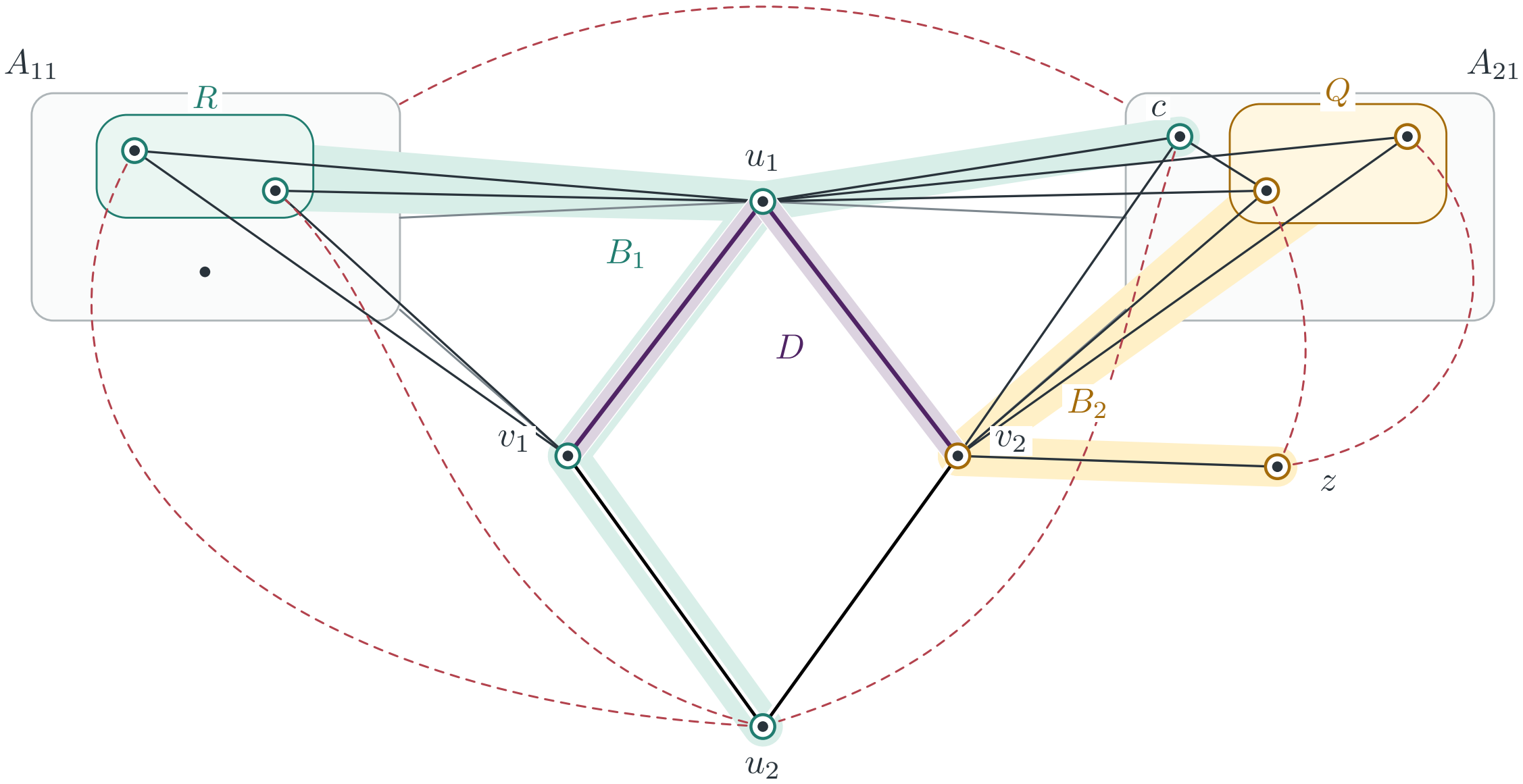
The set $B_1$ induces a connected subgraph: $u_2$ is adjacent to $v_1$, and
$c$ and the vertices of $R$ are adjacent to $u_1$. The set
$B_1\setminus D=\{u_2,c\}\cup R$ is independent: $u_2$ is not adjacent to
$c$, nor to the vertices of $R$ since $A_{11}\cap A_{12}=\varnothing$, and
$c\in A_{21}$ is not adjacent to $R\subseteq A_{11}$ by
\cref{ms:lem:component-partners}. The sets $B_1$ and $B_2$ are
disjoint: $Q \cup \{z\} \subseteq N(v_2)\setminus\{u_1,u_2\}$ avoids $v_1$, $c$ and
$R$. The vertex $v_1$ is adjacent to $\{u_2\}\cup R$; $u_1$ is adjacent to
$\{c\}\cup R$ and to $Q$; and $v_2$ is adjacent to $\{u_2,c\}$ and to $Q \cup \{z\}$.
Hence the savings satisfy $s(v_1)\ge2$, $s(u_1)\ge2+1$ and $s(v_2)\ge1+2$.
Each vertex of $D$ has eight neighbors outside $D$, so $f(v_1)\ge1$,
$f(u_1)\ge2$ and $f(v_2)\ge2$. Since $G[D]$ is the path $v_1u_1v_2$,
\cref{lem:choosable}(2) gives a contradiction.
\end{proof}

\section{Matching contraction}\label{part:matching}

In this final section of the paper we prove our main result, \cref{thm:main}, by utilizing \cref{ms:thm:no-morningstar,mace:thm:induced-four-cycle} to find a matching $M$ in $G$ such that $\e(G / M)$ violates the bound on the maximum number of edges in a graph with no $K_7$ minor given by  \cref{ext:mader-density}.

\subsection{A matching with controlled uncovered degrees}\label{mt:section}

For a matching $M$, let $V(M)$ be the set of vertices covered by $M$, and for
an edge $e$ let $V(e)$ be the set of its ends. A component of a graph is
\emph{odd} if it has an odd number of vertices.

For a graph $H$ and $Z\subseteq V(H)$, let $q_Z(H)$ denote the number
of odd components of $H$ whose vertex sets are contained in $Z$. We use the following classical extension of the Tutte--Berge formula.

\begin{lemma}\label{mt:prescribed}
Let $H$ be a graph and $Z\subseteq V(H)$. The minimum, over all matchings of
$H$, of the number of vertices of $Z$ not covered by the matching is
\begin{equation}\label{mt:deficiency}
 k=\max_{S\subseteq V(H)}\bigl(q_Z(H-S)-|S|\bigr).
\end{equation}
Moreover, let $S$ attain the maximum in~\eqref{mt:deficiency}, let $M$ be a
matching leaving exactly $k$ vertices of $Z$ uncovered, and call the odd
components of $H-S$ contained in $Z$ \emph{counted}. Then \begin{itemize} \item every vertex of
$S$ is matched by $M$ to a vertex of a counted component, distinct vertices of
$S$ to distinct components; \item  every counted component either contains exactly
one end of an edge of $M$ joining it to $S$ and no uncovered vertex, or
contains no such end and exactly one uncovered vertex; and \item every vertex of
$Z$ outside the counted components is covered by $M$.
\end{itemize}
\end{lemma}

\begin{proof}
The first assertion is Brualdi's extension of the Tutte--Berge formula;
see Schrijver~\cite[Theorem~24.6, p.~421]{Schrijver}.

For the second part, let $\mathcal C$ be the set of counted components of
$H-S$. For $K\in\mathcal C$, let $a_K$ be the number of edges of $M$ joining
$K$ to $S$ and $u_K$ the number of vertices of $K$ not covered by $M$. Since
$|K|$ is odd, $a_K+u_K$ is odd, and so $u_K\ge1-a_K$. Hence
\[
 k\ge\sum_{K\in\mathcal C}u_K\ge|\mathcal C|-\sum_{K\in\mathcal C}a_K
 \ge q_Z(H-S)-|S|=k.
\]
Equality holds throughout, so $\sum_Ka_K=|S|$, $a_K+u_K=1$ for every
$K\in\mathcal C$, and no vertex of $Z$ outside the counted components is
uncovered, implying all  the assertions of the lemma.
\end{proof}

The main result of this subsection shows that $G$ contains a matching $M$ such that the uncovered vertices have average degree at least ten after removing the vertex of $V_8$ if it exists. This is the first step in building a matching that we will eventually contract.

\begin{theorem}\label{mt:matching}
There is a matching $M$ in $G-V_8$ such that every edge of $M$ has an end in
$V_9$ and
\begin{equation}\label{mt:uncovered}
 \sum_{v\in V(G)\setminus V(M)}(d(v)-10)\ge-2|V_8|.
\end{equation}
\end{theorem}

\begin{proof}
Let $H=G-V_8$; it is connected since $G$ is $7$-connected and $|V_8|\le1$.
Choose a matching $M'$ of $H$ covering as many vertices of $V_9$ as possible,
and delete from it the edges with no end in $V_9$. If $M'$ covers $V_9$, then
every vertex of $V(G)\setminus(V(M')\cup V_8)$ has degree at least ten,
and~\eqref{mt:uncovered} holds for $M=M'$.

Otherwise, apply \cref{mt:prescribed} to $H$ and $Z=V_9$.
Choose $S$ attaining the maximum in~\eqref{mt:deficiency}, and let
$q=q_Z(H-S)=|S|+k$ be the number of counted components. If $S=\varnothing$,
then the connected graph $H$ is itself a counted component, so all its
vertices have degree nine, $\v(H)$ is odd, and
$\sum_{v\in V(G)}d(v)=9\v(H)+8|V_8|$ is odd, which is impossible. Hence
$|S|\ge1$ and $q\ge2$. Let $T=S\cup V_8$. Since $G-T=H-S$ has at least two
components, $|T|\ge7$.

\begin{claim}\label{mt:clm:thirteen}
Every counted component $K$ with $|K|\ge2$ is joined to $T$ by at least
thirteen edges.
\end{claim}

\begin{proof}
Since every vertex of $K$ has degree nine, at least $9|K|-2\binom{|K|}{2}$ edges leave $K$. If $|K|\le5$, then $|K|\in\{3,5\}$, and this implies the claim. 

Thus let $|K|\ge7$, and let $F$ be the set of edges between
$K$ and $T$. If $F$ contains no matching of size seven,
then by K\H{o}nig's theorem~\cite{Konig1931} some set of at most six
vertices meets all edges of $F$, and deleting it disconnects $G$, a contradiction. So $F$ contains a matching $N$ with
$|N|=7$. The graph $G/N$ is a proper minor of $G$, so it has a $7$-coloring
with colors in $\mathbb{Z}_7$; give each vertex of $G$ the color of its
image. Only the edges of $N$ have equally colored ends, since the ends of any
other edge have distinct adjacent images. For
$j\in\{1,\ldots,6\}$, add $j$ to the colors of all vertices of $K$. This
recolors the ends of every edge of $N$ differently and keeps every edge
inside $K$ or outside $K$ properly colored, and an edge of $F\setminus N$
has the ends of the same color for at most one choice of $j$. As $G$ is not $7$-colorable, for every $j\in\{1,\ldots,6\}$, some edge of  $F\setminus N$ has the ends of the same color. Thus 
$|F\setminus N|\ge6$ and the claim holds.
\end{proof}

Let $h$ be the number of counted components with one vertex. If $\{v\}$ is
such a component, then $N(v)\subseteq T$ and $\alpha(G_v)\le3$ by
\cref{ext:dirac}. We have $\e(G_v)\ge9-\alpha(G_v)\ge6$, and  so $v$ lies in at least
six triangles whose third edge belongs to $G[T]$. Every edge lies in at most
four triangles by \cref{lem:triangles}, so $4\e(G[T])\ge6h$. Together
with \cref{mt:clm:thirteen}, this gives
\[
 \sum_{v\in T}d(v)\ge2\e(G[T])+9h+13(q-h) \geq 3h + 13q - 4h  \ge 12q.
\]

Delete from $M'$ the $|S|$ edges joining $S$ to counted components. By
\cref{mt:prescribed}, the resulting matching $M$ leaves uncovered all
vertices of $T$ and exactly one vertex of each counted component, and every
other vertex not covered by $M$ in $H$ has degree at least ten. Every edge of $M$
has an end in $V_9$. As the vertices of counted components have degree nine,
\[
 \sum_{v\notin V(M)}(d(v)-10)\ge12q-10|T|-q=|S|+11k-10|V_8|>0,
\]
as $k\ge1$ and $|V_8|\le1$. Thus $M$ satisfies~\eqref{mt:uncovered}.
\end{proof}

We remove the edges with ends in $P$ from $M$ to obtain the following.

\begin{corollary}\label{mt:lem:uncovered}
There is a matching $M$ with $V(M)\subseteq(V_9\cup V_{10})\setminus P$ such
that every edge of $M$ has an end in $V_9$ and
\begin{equation}\label{mt:eq:uncovered}
 \sum_{v\in V(G)\setminus V(M)}(d(v)-10)\ge-24.
\end{equation}
\end{corollary}

\begin{proof}
Let $M$ be the matching of \cref{mt:matching}, and delete from it all
edges meeting $P$ or a vertex of degree at least eleven. Deleting an edge
$ab$ changes the sum in~\eqref{mt:uncovered} by $d(a)+d(b)-20$. Every deleted edge decreases the sum in~\eqref{mt:uncovered} only if it meets $P$ and then by at most two. By \cref{pc:union} the total decrease is at most
$2|P\setminus V_8|\le 24-4|V_8|$. It follows that the resulting matching satisfies
\[
 \sum_{v\notin V(M)}(d(v)-10)\ge-2|V_8|-24+4|V_8|\ge -24.
 \qedhere
\]
\end{proof}

\subsection{Contraction and optimal matchings}\label{mt:count-section}\label{mt:switch-section}

We continue towards our goal of obtaining a matching contracting which contradicts Mader's edge bound.
In this subsection we move towards this goal by refining the matching obtained from~\cref{mt:lem:uncovered} to optimize several carefully chosen parameters.

For a matching $M$ in $G$, let
\[
 \textup{\textsf{d}}(M)=\sum_{v\in V(G)\setminus V(M)}(d(v)-10),\qquad
 \v(M)=|V(M)|,\qquad
 \textup{\textsf{t}}(M)=\sum_{e\in M}t(e),
\]
and let $Q(M)$ be the graph with vertex set $M$ in which two edges of $M$ are
adjacent if their four ends induce a four-cycle in $G$. For $S\subseteq M$,
we have $Q(S)=Q(M)[S]$.

The following lemma is essentially~(11.9) of Robertson, Seymour and
Thomas~\cite{robertsonseymourthomas}. We include their proof for completeness.

\begin{lemma}\label{mt:lem:contraction}
For every matching $S$ in $G$,
\begin{equation}\label{mt:eq:exact}
 \e(G/S)\ge\e(G)-|S|-\sum_{e\in S}t(e)-\e(Q(S)).
\end{equation}
\end{lemma}

\begin{proof}
Let $J$ be the multigraph obtained from $G$ by contracting the edges of $S$
and keeping parallel edges; then $J$ is loopless, and $G/S$ is obtained from
$J$ by deleting parallel edges. For each $v\in V(J)$ let $Z_v$ be the set of
one or two vertices of $G$ corresponding to $v$.

\begin{claim}\label{mt:clm:pair}
For distinct $u,v\in V(J)$, the number of edges of $J$ with ends $u,v$ is at
most one more than the number of induced cycles $C$ of $G$ with
$V(C)\subseteq Z_u\cup Z_v$.
\end{claim}

\begin{proof}
Let $r=\e(Z_u,Z_v)$ be the number of edges of $J$ with ends $u,v$, and let
there be $\sigma$ induced cycles of $G$ of length four and $\tau$ of length
three with vertex set in $Z_u\cup Z_v$. If $|Z_u|=|Z_v|=2$, then
$G[Z_u\cup Z_v]$ is obtained from $K_4$ by deleting $4-r$ edges; otherwise
it has at most three vertices, and it is a triangle if and only if $r=2$.
Hence if $r\le1$ then $\sigma=\tau=0$; if $r=2$ then $\sigma+\tau=1$; if
$r=3$ then $\sigma=0$ and $\tau=2$; and if $r=4$ then $\sigma=0$ and
$\tau=4$. In each case $r\le\sigma+\tau+1$, as required.
\end{proof}

An induced cycle $C$ of $G$ with $V(C)\subseteq Z_u\cup Z_v$ meets both
$Z_u$ and $Z_v$, so it determines the pair $u,v$. If $C$ is a triangle, then
$V(C)$ contains $Z_u$ or $Z_v$, which is then the set of ends of an edge of
$S$; so $C$ contains exactly one edge of $S$, as $S$ is a matching. If $C$
has length four, then $Z_u$ and $Z_v$ are the sets of ends of two edges of
$S$ adjacent in $Q(S)$. Thus, by summing the inequality of
\cref{mt:clm:pair} over all adjacent pairs $u,v$ of vertices of $J$, we
deduce that
\[
 \e(J)\le\e(G/S)+\sum_{e\in S}t(e)+\e(Q(S)).
\]
As $\e(J)=\e(G)-|S|$, the result follows.
\end{proof}

Combining \cref{mt:lem:contraction} and \cref{ext:mader-density} gives the following inequality which lower bounds $\sf{t}(M) + \e({Q}(M))$ for a matching $M$ in $G$.

\begin{corollary}\label{mt:cor:upper}
For every matching $M$ in $G$,
\begin{equation}\label{mt:eq:upper}
 5\v(G)\ge\e(G)+4|M|-\textup{\textsf{t}}(M)-\e(Q(M))+15.
\end{equation}
\end{corollary}

\begin{proof}
Since $\v(G)\ge29$, the graph $G/M$ has $\v(G)-|M|\ge\lceil \v(G)/2\rceil\ge15$
vertices. It has no $K_7$-minor, so $\e(G/M)\le5(\v(G)-|M|)-15$ by
\cref{ext:mader-density}. Combining this with
\cref{mt:lem:contraction} gives~\eqref{mt:eq:upper}.
\end{proof}

We need the following notation used to distinguish edges of $M$ based on the degrees of their ends. All matchings considered from now on will satisfy $V(M)\subseteq(V_9\cup V_{10})\setminus P$.

For a matching $M$, let $M^{(0)}$ be the set of edges of $M$ with both ends in
$V_9$, let $M^{(1)}=M\setminus M^{(0)}$, and let $M^*\subseteq M^{(1)}$ be the
set of edges of $M$ with one end in $V_9$, the other in $V_{10}$, and lying in
exactly three triangles. Let $Q^*(M)=Q(M)[M^*]$; when $M$ is fixed we write
$Q=Q(M)$ and $Q^*=Q^*(M)$, for brevity. Let
\[
 \textup{\textsf{m}}^*(M)=|M^*|,\qquad \textup{\textsf{q}}^*(M)=\e(Q^*),\qquad
 \textup{\textsf{j}}(M)=\min_{(A,B)}\bigl(\e(Q^*[A])+\e(Q^*[B])\bigr),
\]
where the minimum is taken over all partitions $(A,B)$ of $M^*$ into two
possibly empty sets. For such a partition, an edge of $Q^*$ is \emph{uncut} if
both its ends lie in the same part. A matching $M$ with
$V(M)\subseteq(V_9\cup V_{10})\setminus P$ is \emph{optimal} if it
lexicographically minimizes the vector
\[
 \bigl(-\textup{\textsf{d}}(M),\ \v(M),\ \textup{\textsf{t}}(M),\
       \textup{\textsf{m}}^*(M),\ \textup{\textsf{q}}^*(M),\
       \textup{\textsf{j}}(M)\bigr)
\]
among all such matchings. We refer to the above vector as \emph{the objective vector of $M$.}

By \cref{nb:types}, every edge with both ends in
$(V_9\cup V_{10})\setminus P$ and at least one end in $V_9$ lies in exactly
two triangles if both ends have degree nine, and in two or three triangles
otherwise.

The next lemma collects useful properties of optimal matchings.

\begin{lemma}\label{mt:lem:structure}
Let $M$ be an optimal matching. Then:
\begin{enumerate}
\item\label{mt:mu1} every edge of $M^{(1)}$ has one end in $V_9$ and one in
$V_{10}$, and $2\e(G)\ge10\v(G)-2|M^{(0)}|-|M^{(1)}|-24$;
\item\label{mt:mu2} $M^{(0)}$ is an independent set of $Q$;
\item\label{mt:mu3} the set of ends in $V_9$ of the edges of $M^{(1)}$ is
independent in $G$;
\item\label{mt:mu4} $d_Q(e)\le2$ for every $e\in M^{(0)}$;
\item\label{mt:mu5} every $e\in M^{(1)}$ has at most three neighbors in
$Q[M^{(1)}]$.
\end{enumerate}
\end{lemma}

\begin{proof}
No edge of $M$ has both ends in $V_{10}$: deleting such an edge preserves
$\textup{\textsf{d}}(M)$ and decreases $\v(M)$. Hence every edge of $M^{(1)}$ joins $V_9$
to $V_{10}$. By \cref{mt:lem:uncovered} and the optimality of $M$,
$\textup{\textsf{d}}(M)\ge-24$. Since
$\textup{\textsf{d}}(M)=2\e(G)-10\v(G)+2|M^{(0)}|+|M^{(1)}|$, this proves~(\ref{mt:mu1}).

Statement~(\ref{mt:mu2}) follows from \cref{mace:thm:induced-four-cycle}.

Suppose that the ends $x,z\in V_9$ of distinct edges $xy,zw\in M^{(1)}$ are
adjacent. Replacing $xy$ and $zw$ by $xz$ preserves
$\textup{\textsf{d}}(M)$ and decreases $\v(M)$, a contradiction. This proves~(\ref{mt:mu3}).

Let $ab\in M^{(0)}$. By~(\ref{mt:mu2}), every neighbor of $ab$ in $Q$ is an
edge $xy\in M^{(1)}$ with $x\in V_9$, and $x$ is adjacent to exactly one of
$a,b$. If two such vertices $x,z$, belonging to edges $xy,zw \in M^{(1)}$, were adjacent
to different ends of $ab$, say $ax,bz\in E(G)$, then replacing $ab,xy,zw$ by $ax,bz$
would keep all covered vertices of degree nine, again a contradiction. So all these vertices in $V_9 \cap V(M^{(1)})$ are adjacent to
the same end of $ab$, say $b$. They are pairwise nonadjacent by~(\ref{mt:mu3}) and
nonadjacent to $a$, as the corresponding four-cycles are induced. Together
with $a$ they form an independent set in $N(b)$, of size at most
three by \cref{ext:dirac}. This proves~(\ref{mt:mu4}).

Finally, let $xy\in M^{(1)}$ with $x\in V_9$ and $y\in V_{10}$. If
$zw\in M^{(1)}$, with $z\in V_9$, is a neighbor of $xy$ in $Q$, then $z$ is adjacent to
$y$ by~(\ref{mt:mu3}). These vertices in $V_9 \cap V(M^{(1)})$ together with $x$, form an independent set in
$N(y)$ by~(\ref{mt:mu3}), of size at most four, again by \cref{ext:dirac}. This
proves~(\ref{mt:mu5}).
\end{proof}

By \cref{mt:lem:structure}(\ref{mt:mu5}), the graph $Q[M^{(1)}]$ has maximum degree three and by the next lemma it is far from being bipartite, in the following sense.

\begin{lemma}\label{mt:lem:cuts}
Let $M$ be an optimal matching and $(A,B)$ a partition of $M^{(1)}$. Then
\[
 \e(Q[A])+\e(Q[B])\ge|M^{(1)}\setminus M^*|+6.
\]
\end{lemma}

\begin{proof}
Apply \cref{mt:cor:upper} to the matchings $M^{(0)}\cup A$ and
$M^{(0)}\cup B$, and add the two inequalities. By
\cref{mt:lem:structure}(\ref{mt:mu2}), $Q$ has no edges within
$M^{(0)}$, so $\e(Q(M^{(0)}\cup A))+\e(Q(M^{(0)}\cup B))
=\e(Q[A])+\e(Q[B])+\sum_{e\in M^{(0)}}d_Q(e)$. We obtain
\[
 10\v(G)\ge2\e(G)+8|M^{(0)}|+4|M^{(1)}|-2\sum_{e\in M^{(0)}}t(e)
 -\sum_{e\in M^{(1)}}t(e)-\e(Q[A])-\e(Q[B])-\sum_{e\in M^{(0)}}d_Q(e)+30.
\]
Substituting \cref{mt:lem:structure}(\ref{mt:mu1}) and rearranging,
\[
 \e(Q[A])+\e(Q[B])\ge6+\sum_{e\in M^{(0)}}\bigl(6-2t(e)-d_Q(e)\bigr)
 +\sum_{e\in M^{(1)}}\bigl(3-t(e)\bigr).
\]
For $e\in M^{(0)}$ we have $t(e)=2$ and $d_Q(e)\le2$, by
\cref{nb:types} and \cref{mt:lem:structure}(\ref{mt:mu4}), so
the first sum is nonnegative. For $e\in M^{(1)}$ we have $t(e)\in\{2,3\}$,
with $t(e)=3$ exactly when $e\in M^*$, so the second sum equals
$|M^{(1)}\setminus M^*|$.
\end{proof}

The following lemma uses \cref{mt:lem:cuts} to show that $Q^{*}(M)$ is non-bipartite for every optimal $M$.

\begin{lemma}\label{mt:lem:star-cut}
Let $M$ be an optimal matching. Then $\textup{\textsf{j}}(M)\ge6$. Moreover, in every
partition of $M^*$ attaining $\textup{\textsf{j}}(M)$, the uncut edges of $Q^*$ form a
matching, and both ends of every uncut edge have degree at least two in
$Q^*$.
\end{lemma}

\begin{proof}
Take a partition of $M^*$ attaining $\textup{\textsf{j}}(M)$, and add the elements of
$M^{(1)}\setminus M^*$ one at a time, each to a part containing at most as many
of its previously placed neighbors in $Q[M^{(1)}]$ as the other part. By
\cref{mt:lem:structure}(\ref{mt:mu5}), each added element creates at
most one uncut edge, and every edge of $Q[M^{(1)}]$ not in $Q^*$ is
considered when its later end is added. The resulting partition $(A,B)$ of
$M^{(1)}$ satisfies $\e(Q[A])+\e(Q[B])\le\textup{\textsf{j}}(M)+|M^{(1)}\setminus M^*|$, so
$\textup{\textsf{j}}(M)\ge6$ by \cref{mt:lem:cuts}.

In a partition attaining $\textup{\textsf{j}}(M)$, moving a single element to the other part
does not decrease the number of uncut edges, so every element has at most as
many neighbors in its own part as in the other part. Since $\Delta(Q^*)\le3$
by \cref{mt:lem:structure}(\ref{mt:mu5}), every element has at most one
neighbor in its own part, so the uncut edges form a matching, and an end of
an uncut edge also has a neighbor in the other part.
\end{proof}

Note that every edge of $Q^*(M)$ potentially corresponds to a base of the morningstar: It induces in $G$ a four-cycle $v_1u_1v_2u_2v_1$ with $v_1,v_2\in V_9\setminus P$ and
$u_1,u_2\in V_{10}\setminus P$ and $t(v_1u_1)=t(v_2u_2)=3$. Considering switching $v_1u_1, v_2u_2$ to $v_1u_2, v_2u_1$ in $M$ implies further that   $t(v_1u_2)=t(v_2u_1)=3$. To find a morningstar in $G$ and thus obtain a contradiction we need to further find edges $x_{ij}y_{ij} \in M^{*}$ which satisfy the required properties. This requires a bit more work and is accomplished in the next lemma and a theorem, which finish our proof. 

\begin{lemma}\label{mt:lem:switch}
Let $M$ be an optimal matching, and let $e_1,e_2\in M^*$ be adjacent in
$Q^*$.  Let $e_3$ and $e_4$ be the other two edges of the induced
four-cycle on $V(e_1)\cup V(e_2)$, let
$F=M^*\setminus\{e_1,e_2\}$, and for $1\le i\le4$ let $r_i$ be the number of
edges $h\in F$ such that $V(e_i)\cup V(h)$ induces a four-cycle. Then:
\begin{enumerate}
\item Each of $e_1,e_2,e_3,e_4$ lies in
exactly three triangles;
\item for every $i$ and every $h\in F$ counted by $r_i$, the four-cycle
induced by $V(e_i)\cup V(h)$ alternates between $V_9$ and $V_{10}$, and each
of its edges lies in exactly three triangles;
\item $r_i\le2$ for every $i$, and $r_3+r_4\ge r_1+r_2$.
\end{enumerate}
If, in addition, the edge $e_1e_2$ of $Q^*$ is uncut in a partition attaining
$\textup{\textsf{j}}(M)$ and some $r_i$ is zero, then $r_1=r_2=1$ and $\{r_3,r_4\}=\{0,2\}$.
In this case the matching $M'=(M\setminus\{e_1,e_2\})\cup\{e_3,e_4\}$ satisfies
\begin{itemize}
\item $(M')^*=F\cup\{e_3,e_4\}$, 
\item the first five entries of the objective vectors of $M$ and $M'$ are equal,
\item the vertices $e_1,e_2$ have degree two in $Q^*(M)$, and the vertices $e_3,e_4$ have degrees one and three in $Q^*(M')$.
\end{itemize}
\end{lemma}

\begin{proof} Let $e_i=v_iu_i$ with $v_i\in V_9$ and
	$u_i\in V_{10}$ for $i \in \{1,2\}$.  The matching $M'$ covers the same vertices as $M$, so
$\textup{\textsf{d}}(M')=\textup{\textsf{d}}(M)$ and $\v(M')=\v(M)$, and $V(M')\subseteq(V_9\cup V_{10})\setminus P$.
By \cref{nb:types}, $t(e_3),t(e_4)\le3$, while $t(e_1)=t(e_2)=3$.
By optimality, $\textup{\textsf{t}}(M')\ge\textup{\textsf{t}}(M)$, so $t(e_3)=t(e_4)=3$. This proves~(1),
and shows that $\textup{\textsf{t}}(M')=\textup{\textsf{t}}(M)$, $(M')^*=F\cup\{e_3,e_4\}$ and
$\textup{\textsf{m}}^*(M')=\textup{\textsf{m}}^*(M)$.

The ends in $V_9$ of the edges of $(M')^{(1)}$ are the same as those of the
edges of $M^{(1)}$, so they form an independent set by
\cref{mt:lem:structure}(\ref{mt:mu3}). Let $h\in F$ be counted by $r_i$,
and let $M_0=M$ if $i\in\{1,2\}$ and $M_0=M'$ if $i\in\{3,4\}$; then
$e_i,h\in M_0^*$. As above, the four-cycle induced by $V(e_i)\cup V(h)$
alternates between $V_9$ and $V_{10}$, and replacing $e_i$ and $h$ in $M_0$ by
the other two edges of this four-cycle yields a matching covering the same
vertices. Since $\textup{\textsf{t}}(M_0)=\textup{\textsf{t}}(M)$ is minimum among matchings with the same
first two objective values, the argument of the previous paragraph shows that
these two edges also lie in exactly three triangles. This proves~(2).

Let $u\in\{u_1,u_2\}$ be the end of $e_i$ in $V_{10}$. It is adjacent to
$v_1$ and $v_2$ and to the end in $V_9$ of each of the $r_i$
edges $h$ counted by $r_i$. These $2+r_i$ vertices are distinct and belong to
the independent set considered above, so $2+r_i\le d(u)-6=4$ by
\cref{ext:dirac}. The graph $Q^*(M')$ is obtained from $Q^*(M)$ by
replacing $e_1,e_2$, which are adjacent and have $r_1,r_2$ further
neighbors, by $e_3,e_4$, which are adjacent and have $r_3,r_4$ further
neighbors. Thus
$\textup{\textsf{q}}^*(M')-\textup{\textsf{q}}^*(M)=r_3+r_4-r_1-r_2$, and the optimality of $M$ gives
$r_3+r_4\ge r_1+r_2$. This proves~(3).

Suppose now that $e_1e_2$ is uncut in a partition attaining $\textup{\textsf{j}}(M)$. By
\cref{mt:lem:star-cut}, $e_1$ and $e_2$ have degree at least two in
$Q^*$, so $r_1,r_2\ge1$. If some $r_i$ is zero, then $i\in\{3,4\}$, so
$r_3+r_4\le2\le r_1+r_2$, and by~(3) $r_1=r_2=1$ and $\{r_3,r_4\}=\{0,2\}$.
Then $\textup{\textsf{q}}^*(M')=\textup{\textsf{q}}^*(M)$, the degrees of $e_1,e_2$ in $Q^*(M)$ are $1+r_1=2$
and $1+r_2=2$, and the degrees of $e_3,e_4$ in $Q^*(M')$ are $1+r_3$ and
$1+r_4$.
\end{proof}

Our final theorem directly contradicts  \cref{ms:thm:no-morningstar}. Thus it implies that no counterexample, i.e. no $8$-contraction critical graph with no $K_7$ minor, exists. Thus every graph with no $K_7$ minor is $7$-colorable, i.e. \cref{thm:main} holds.

\begin{theorem}\label{mt:thm:morningstar} $G$
contains a morningstar.
\end{theorem}

\begin{proof}
Let $M$ be an optimal matching, and fix a partition $(A,B)$ of $M^*$ attaining
$\textup{\textsf{j}}(M)$. By \cref{mt:lem:star-cut}, this partition has an uncut edge
$e_1e_2$. Let $e_3,e_4$, $r_1,\ldots,r_4,$ be as in \cref{mt:lem:switch}. We first show that  there exists a choice of $M$, $e_1$ and $e_2$ as above so that $r_1,\ldots,r_4$ are all positive.

By \cref{mt:lem:switch} we may assume without loss of generality that $r_3=0$ and $r_4=2$. Let $F=M^* \setminus \{e_1,e_2\}$ and $M'=(M\setminus\{e_1,e_2\})\cup\{e_3,e_4\}$ be as in
\cref{mt:lem:switch}. Thus $e_4$ is adjacent to $e_3$ in $Q^*(M')$ and has two further neighbors $h_1,h_2\in F$. Let $(A',B')$ be a partition of $(M')^*$ obtained from the partition of $F$ induced by $(A,B)$ by placing $e_4$ in a part containing at most one of $h_1,h_2$, and
placing $e_3$ in the other part. In $(A,B)$ the edges $e_1$ and $e_2$ had
degree two and the uncut edge $e_1e_2$ between them, so by
\cref{mt:lem:star-cut} each of them had its other neighbor in the other
part; hence removing $e_1,e_2$ removes exactly one uncut edge. It follows that $(A',B')$ has at most as many uncut edges as $(A,B)$. Since $M$ is
optimal and the first five objective values of $M$ and $M'$ agree,
it follows that $M'$ is optimal, $(A',B')$ attains $\textup{\textsf{j}}(M')$, and $h_1$ and $h_2$ are in the different parts of $(A',B')$. 
  
Assume without loss of generality that $e_4h_1$ is uncut. Apply now  
\cref{mt:lem:switch} to $M'$ and the adjacent elements $e_4,h_1$ of
$(M')^*$. The numbers $r_1$ and $r_2$ in the new application are
$d_{Q^*(M')}(e_4)-1 =2$ and $d_{Q^*(M')}(h_1)-1\ge1$, so  by 
\cref{mt:lem:switch} we have $r_3+r_4 \geq 3$ and $r_3,r_4 \leq 2$.  We may therefore assume that
$r_1,\ldots,r_4$ are all positive.

Let $e_i=v_iu_i$ for $i\in\{1,2\}$ so that
$v_1,v_2\in V_9 \setminus P$ and $u_1,u_2\in V_{10} \setminus P$. Each edge $v_iu_j$
is one of $e_1,\ldots,e_4$, so there is an edge $x_{ij}y_{ij}\in F$ with $x_{ij}\in V_{10}\setminus P$ and
$y_{ij}\in V_9\setminus P$  such that $v_iu_jy_{ij}x_{ij}v_i$ is an 
induced  four-cycle; write $h=x_{ij}y_{ij}$ with $x_{ij}\in V_{10}$ and
$y_{ij}\in V_9$. We verify the conditions of
\cref{ms:def:morningstar}. 
Condition~(\ref{ms:cond:cycles}) holds by \cref{mt:lem:switch}(1)
and~(2). Condition~(\ref{ms:cond:pairs}) holds because 
$x_{ij}y_{ij}\in M$ for every $(i,j)$, and $M$ is a matching;
condition~(\ref{ms:cond:independent}) holds by
\cref{mt:lem:structure}(\ref{mt:mu3}).
\end{proof}

\begingroup
\raggedright
\bibliographystyle{plain}
\bibliography{references}
\endgroup

\appendix
\section{The graphs \texorpdfstring{$H_1,\ldots,H_{18}$}{H1,...,H18}}\label{nb:appendix}
Each of the graphs $H_1,\ldots,H_{18}$ of \cref{nb:catalogue} has
vertex set $\{1,\ldots,9\}$. In the edge lists below, $ij$ denotes the edge
$\{i,j\}$. Drawings of the graphs follow the table.

\begin{longtable}{cl}
\toprule Graph & Edges\\\midrule
\endhead
$H_{1}$ & $\{18,19,26,27,34,35,45,67,89\}$\\
$H_{2}$ & $\{12,19,29,34,38,48,56,57,67,89\}$\\
$H_{3}$ & $\{16,17,23,29,39,45,48,58,67,69,78\}$\\
$H_{4}$ & $\{12,19,28,34,35,45,67,68,69,78,79\}$\\
$H_{5}$ & $\{18,19,26,27,34,35,45,67,69,78,89\}$\\
$H_{6}$ & $\{17,18,23,29,39,45,46,56,78,79,89\}$\\
$H_{7}$ & $\{12,19,29,34,38,48,56,57,59,67,69,78\}$\\
$H_{8}$ & $\{12,13,23,47,48,49,56,58,59,67,69,78\}$\\
$H_{9}$ & $\{17,19,25,26,34,38,48,56,59,69,78,79\}$\\
$H_{10}$ & $\{18,19,23,24,34,56,57,59,67,69,78,89\}$\\
$H_{11}$ & $\{17,19,26,28,34,35,45,68,69,78,79,89\}$\\
$H_{12}$ & $\{17,18,23,24,34,56,58,59,67,69,79,89\}$\\
$H_{13}$ & $\{16,17,23,29,39,45,48,49,58,59,67,68,78\}$\\
$H_{14}$ & $\{12,13,23,47,48,49,56,58,59,68,69,78,79\}$\\
$H_{15}$ & $\{12,13,23,47,48,49,56,58,59,67,69,78,89\}$\\
$H_{16}$ & $\{18,19,23,24,34,56,57,59,67,68,78,79,89\}$\\
$H_{17}$ & $\{12,13,23,47,48,49,56,58,59,67,68,69,78,79\}$\\
$H_{18}$ & $\{12,13,23,46,47,48,49,56,57,58,59,68,69,78,79\}$\\
\bottomrule\end{longtable}
\noindent
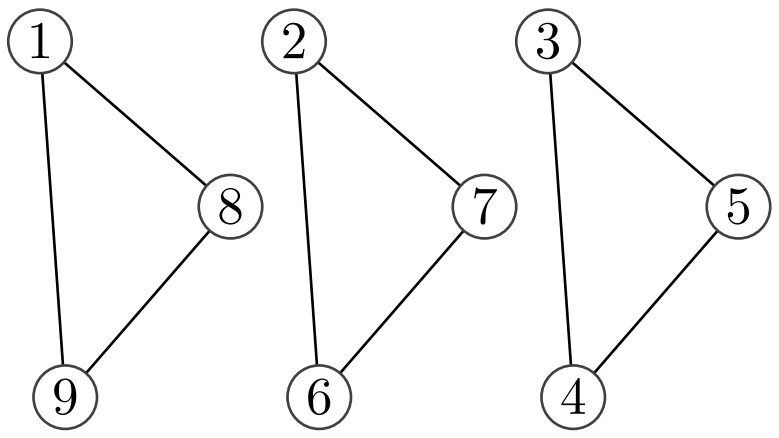
\begin{minipage}[t][5.2cm][t]{0.32\textwidth}\centering
\textbf{$H_{1}$}\\[2mm]
\begin{tikzpicture}[x=2.1cm,y=2.1cm,
every node/.style={circle,draw=black!75,fill=white,inner sep=0pt,
minimum size=4.2mm,font=\small},line width=0.5pt]
\path[use as bounding box] (-1.22,-.96) rectangle (1.22,.96);
\coordinate (p1) at (-1.10000,0.56027);
\coordinate (p2) at (-0.30000,0.56027);
\coordinate (p3) at (0.50000,0.56027);
\coordinate (p4) at (0.57946,-0.56027);
\coordinate (p5) at (1.10000,0.03973);
\coordinate (p6) at (-0.22054,-0.56027);
\coordinate (p7) at (0.30000,0.03973);
\coordinate (p8) at (-0.50000,0.03973);
\coordinate (p9) at (-1.02054,-0.56027);
\draw (p3) -- (p4);
\draw (p3) -- (p5);
\draw (p4) -- (p5);
\draw (p2) -- (p6);
\draw (p2) -- (p7);
\draw (p6) -- (p7);
\draw (p1) -- (p8);
\draw (p1) -- (p9);
\draw (p8) -- (p9);
\node at (p1) {1};
\node at (p2) {2};
\node at (p3) {3};
\node at (p4) {4};
\node at (p5) {5};
\node at (p6) {6};
\node at (p7) {7};
\node at (p8) {8};
\node at (p9) {9};
\end{tikzpicture}
\end{minipage}\hfill
\begin{minipage}[t][5.2cm][t]{0.32\textwidth}\centering
\textbf{$H_{2}$}\\[2mm]
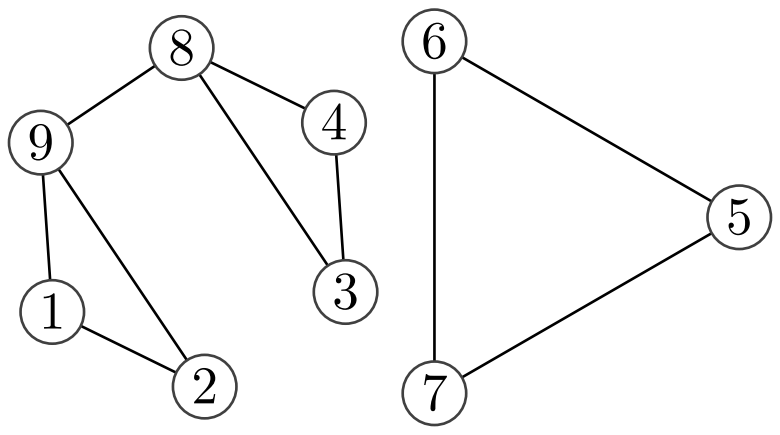
\begin{tikzpicture}[x=2.1cm,y=2.1cm,
every node/.style={circle,draw=black!75,fill=white,inner sep=0pt,
minimum size=4.2mm,font=\small},line width=0.5pt]
\path[use as bounding box] (-1.22,-.96) rectangle (1.22,.96);
\coordinate (p1) at (-1.06368,-0.29810);
\coordinate (p2) at (-0.58368,-0.53329);
\coordinate (p3) at (-0.14000,-0.23519);
\coordinate (p4) at (-0.17632,0.29810);
\coordinate (p5) at (1.10000,0.00000);
\coordinate (p6) at (0.14000,0.55426);
\coordinate (p7) at (0.14000,-0.55426);
\coordinate (p8) at (-0.65632,0.53329);
\coordinate (p9) at (-1.10000,0.23519);
\draw (p1) -- (p2);
\draw (p3) -- (p4);
\draw (p5) -- (p6);
\draw (p5) -- (p7);
\draw (p6) -- (p7);
\draw (p3) -- (p8);
\draw (p4) -- (p8);
\draw (p1) -- (p9);
\draw (p2) -- (p9);
\draw (p8) -- (p9);
\node at (p1) {1};
\node at (p2) {2};
\node at (p3) {3};
\node at (p4) {4};
\node at (p5) {5};
\node at (p6) {6};
\node at (p7) {7};
\node at (p8) {8};
\node at (p9) {9};
\end{tikzpicture}
\end{minipage}\hfill
\begin{minipage}[t][5.2cm][t]{0.32\textwidth}\centering
\textbf{$H_{3}$}\\[2mm]
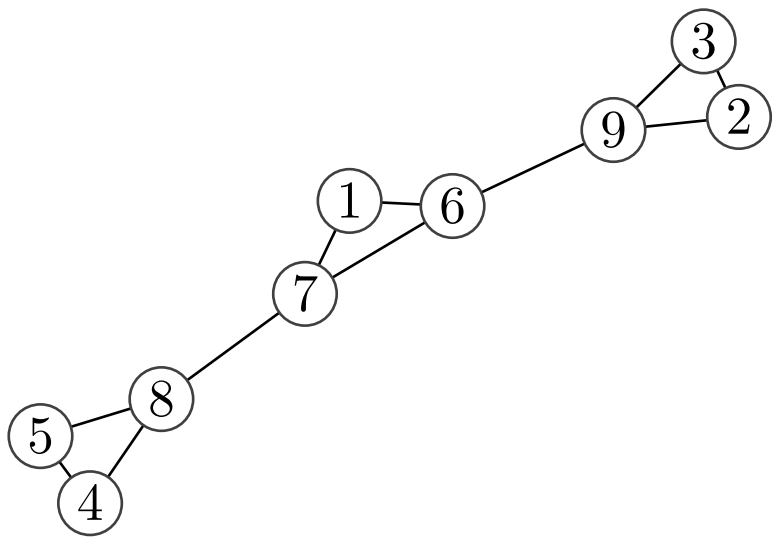
\begin{tikzpicture}[x=2.1cm,y=2.1cm,
every node/.style={circle,draw=black!75,fill=white,inner sep=0pt,
minimum size=4.2mm,font=\small},line width=0.5pt]
\path[use as bounding box] (-1.22,-.96) rectangle (1.22,.96);
\coordinate (p1) at (-0.12647,0.22484);
\coordinate (p2) at (1.10000,0.48932);
\coordinate (p3) at (0.98866,0.72734);
\coordinate (p4) at (-0.94386,-0.72734);
\coordinate (p5) at (-1.10000,-0.51604);
\coordinate (p6) at (0.19783,0.20873);
\coordinate (p7) at (-0.26703,-0.06794);
\coordinate (p8) at (-0.71915,-0.39940);
\coordinate (p9) at (0.70468,0.44813);
\draw (p2) -- (p3);
\draw (p4) -- (p5);
\draw (p1) -- (p6);
\draw (p1) -- (p7);
\draw (p6) -- (p7);
\draw (p4) -- (p8);
\draw (p5) -- (p8);
\draw (p7) -- (p8);
\draw (p2) -- (p9);
\draw (p3) -- (p9);
\draw (p6) -- (p9);
\node at (p1) {1};
\node at (p2) {2};
\node at (p3) {3};
\node at (p4) {4};
\node at (p5) {5};
\node at (p6) {6};
\node at (p7) {7};
\node at (p8) {8};
\node at (p9) {9};
\end{tikzpicture}
\end{minipage}\par\medskip
\noindent
\begin{minipage}[t][5.2cm][t]{0.32\textwidth}\centering
\textbf{$H_{4}$}\\[2mm]
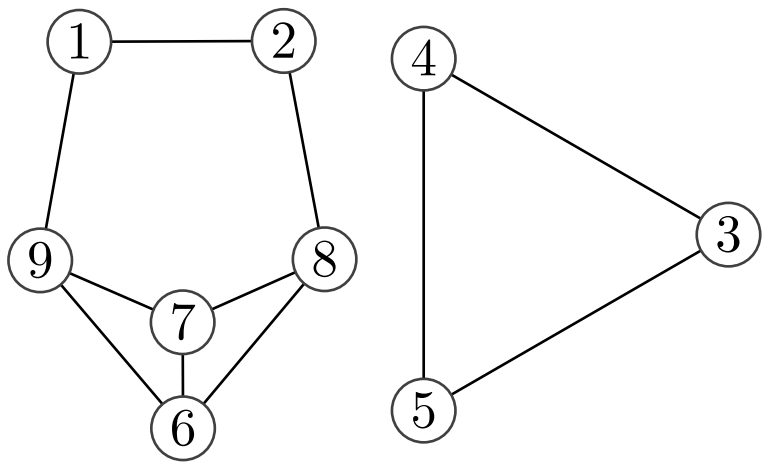
\begin{tikzpicture}[x=2.1cm,y=2.1cm,
every node/.style={circle,draw=black!75,fill=white,inner sep=0pt,
minimum size=4.2mm,font=\small},line width=0.5pt]
\path[use as bounding box] (-1.22,-.96) rectangle (1.22,.96);
\coordinate (p1) at (-0.94456,0.60745);
\coordinate (p2) at (-0.30088,0.61000);
\coordinate (p3) at (1.10000,0.00000);
\coordinate (p4) at (0.14000,0.55426);
\coordinate (p5) at (0.14000,-0.55426);
\coordinate (p6) at (-0.61789,-0.61000);
\coordinate (p7) at (-0.61923,-0.27609);
\coordinate (p8) at (-0.17213,-0.07757);
\coordinate (p9) at (-1.06787,-0.08112);
\draw (p1) -- (p2);
\draw (p3) -- (p4);
\draw (p3) -- (p5);
\draw (p4) -- (p5);
\draw (p6) -- (p7);
\draw (p2) -- (p8);
\draw (p6) -- (p8);
\draw (p7) -- (p8);
\draw (p1) -- (p9);
\draw (p6) -- (p9);
\draw (p7) -- (p9);
\node at (p1) {1};
\node at (p2) {2};
\node at (p3) {3};
\node at (p4) {4};
\node at (p5) {5};
\node at (p6) {6};
\node at (p7) {7};
\node at (p8) {8};
\node at (p9) {9};
\end{tikzpicture}
\end{minipage}\hfill
\begin{minipage}[t][5.2cm][t]{0.32\textwidth}\centering
\textbf{$H_{5}$}\\[2mm]
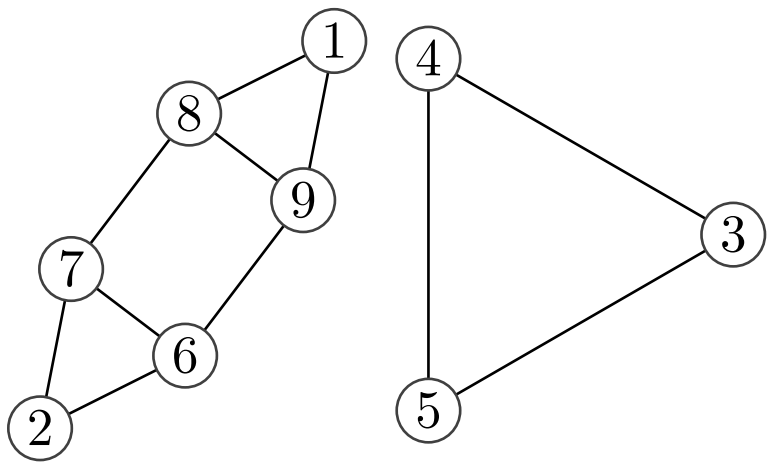
\begin{tikzpicture}[x=2.1cm,y=2.1cm,
every node/.style={circle,draw=black!75,fill=white,inner sep=0pt,
minimum size=4.2mm,font=\small},line width=0.5pt]
\path[use as bounding box] (-1.22,-.96) rectangle (1.22,.96);
\coordinate (p1) at (-0.15673,0.61000);
\coordinate (p2) at (-1.08327,-0.61000);
\coordinate (p3) at (1.10000,0.00000);
\coordinate (p4) at (0.14000,0.55426);
\coordinate (p5) at (0.14000,-0.55426);
\coordinate (p6) at (-0.62632,-0.38118);
\coordinate (p7) at (-0.98550,-0.10840);
\coordinate (p8) at (-0.61373,0.38116);
\coordinate (p9) at (-0.25451,0.10835);
\draw (p3) -- (p4);
\draw (p3) -- (p5);
\draw (p4) -- (p5);
\draw (p2) -- (p6);
\draw (p2) -- (p7);
\draw (p6) -- (p7);
\draw (p1) -- (p8);
\draw (p7) -- (p8);
\draw (p1) -- (p9);
\draw (p6) -- (p9);
\draw (p8) -- (p9);
\node at (p1) {1};
\node at (p2) {2};
\node at (p3) {3};
\node at (p4) {4};
\node at (p5) {5};
\node at (p6) {6};
\node at (p7) {7};
\node at (p8) {8};
\node at (p9) {9};
\end{tikzpicture}
\end{minipage}\hfill
\begin{minipage}[t][5.2cm][t]{0.32\textwidth}\centering
\textbf{$H_{6}$}\\[2mm]
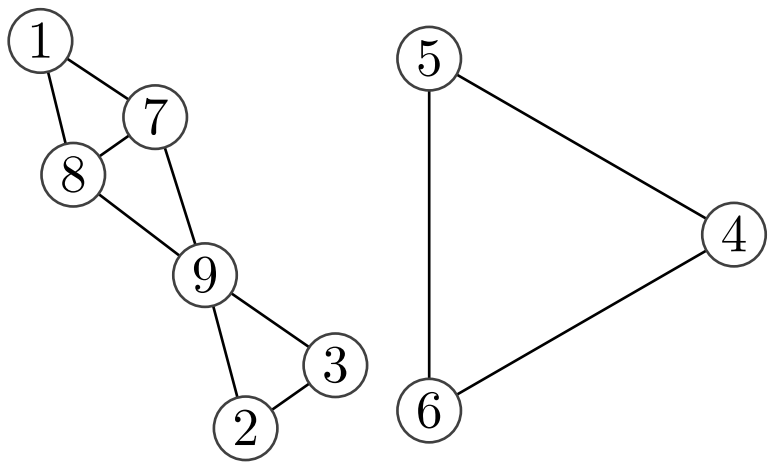
\begin{tikzpicture}[x=2.1cm,y=2.1cm,
every node/.style={circle,draw=black!75,fill=white,inner sep=0pt,
minimum size=4.2mm,font=\small},line width=0.5pt]
\path[use as bounding box] (-1.22,-.96) rectangle (1.22,.96);
\coordinate (p1) at (-1.08443,0.61000);
\coordinate (p2) at (-0.43814,-0.61000);
\coordinate (p3) at (-0.15557,-0.41143);
\coordinate (p4) at (1.10000,0.00000);
\coordinate (p5) at (0.14000,0.55426);
\coordinate (p6) at (0.14000,-0.55426);
\coordinate (p7) at (-0.72302,0.37005);
\coordinate (p8) at (-0.98113,0.18867);
\coordinate (p9) at (-0.56612,-0.12756);
\draw (p2) -- (p3);
\draw (p4) -- (p5);
\draw (p4) -- (p6);
\draw (p5) -- (p6);
\draw (p1) -- (p7);
\draw (p1) -- (p8);
\draw (p7) -- (p8);
\draw (p2) -- (p9);
\draw (p3) -- (p9);
\draw (p7) -- (p9);
\draw (p8) -- (p9);
\node at (p1) {1};
\node at (p2) {2};
\node at (p3) {3};
\node at (p4) {4};
\node at (p5) {5};
\node at (p6) {6};
\node at (p7) {7};
\node at (p8) {8};
\node at (p9) {9};
\end{tikzpicture}
\end{minipage}\par\medskip
\noindent
\begin{minipage}[t][5.2cm][t]{0.32\textwidth}\centering
\textbf{$H_{7}$}\\[2mm]
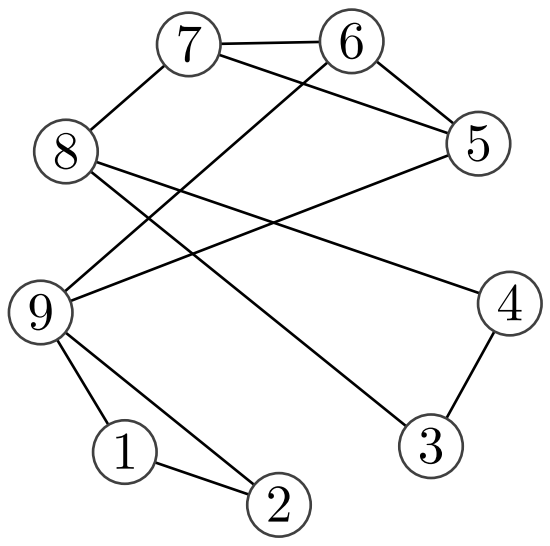
\begin{tikzpicture}[x=2.1cm,y=2.1cm,
every node/.style={circle,draw=black!75,fill=white,inner sep=0pt,
minimum size=4.2mm,font=\small},line width=0.5pt]
\path[use as bounding box] (-1.22,-.96) rectangle (1.22,.96);
\coordinate (p1) at (-0.47380,-0.56362);
\coordinate (p2) at (0.01174,-0.73000);
\coordinate (p3) at (0.49063,-0.54536);
\coordinate (p4) at (0.73880,-0.09609);
\coordinate (p5) at (0.64012,0.40759);
\coordinate (p6) at (0.24077,0.73000);
\coordinate (p7) at (-0.27239,0.72029);
\coordinate (p8) at (-0.65925,0.38299);
\coordinate (p9) at (-0.73880,-0.12406);
\draw (p1) -- (p2);
\draw (p3) -- (p4);
\draw (p5) -- (p6);
\draw (p5) -- (p7);
\draw (p6) -- (p7);
\draw (p3) -- (p8);
\draw (p4) -- (p8);
\draw (p7) -- (p8);
\draw (p1) -- (p9);
\draw (p2) -- (p9);
\draw (p5) -- (p9);
\draw (p6) -- (p9);
\node at (p1) {1};
\node at (p2) {2};
\node at (p3) {3};
\node at (p4) {4};
\node at (p5) {5};
\node at (p6) {6};
\node at (p7) {7};
\node at (p8) {8};
\node at (p9) {9};
\end{tikzpicture}
\end{minipage}\hfill
\begin{minipage}[t][5.2cm][t]{0.32\textwidth}\centering
\textbf{$H_{8}$}\\[2mm]
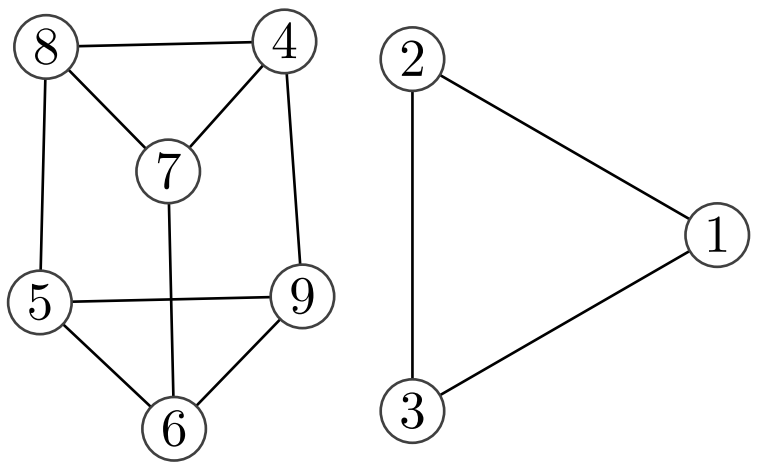
\begin{tikzpicture}[x=2.1cm,y=2.1cm,
every node/.style={circle,draw=black!75,fill=white,inner sep=0pt,
minimum size=4.2mm,font=\small},line width=0.5pt]
\path[use as bounding box] (-1.22,-.96) rectangle (1.22,.96);
\coordinate (p1) at (1.10000,0.00000);
\coordinate (p2) at (0.14000,0.55426);
\coordinate (p3) at (0.14000,-0.55426);
\coordinate (p4) at (-0.26317,0.61000);
\coordinate (p5) at (-1.03350,-0.21207);
\coordinate (p6) at (-0.61062,-0.61000);
\coordinate (p7) at (-0.62929,0.20067);
\coordinate (p8) at (-1.01385,0.59271);
\coordinate (p9) at (-0.20650,-0.19303);
\draw (p1) -- (p2);
\draw (p1) -- (p3);
\draw (p2) -- (p3);
\draw (p5) -- (p6);
\draw (p4) -- (p7);
\draw (p6) -- (p7);
\draw (p4) -- (p8);
\draw (p5) -- (p8);
\draw (p7) -- (p8);
\draw (p4) -- (p9);
\draw (p5) -- (p9);
\draw (p6) -- (p9);
\node at (p1) {1};
\node at (p2) {2};
\node at (p3) {3};
\node at (p4) {4};
\node at (p5) {5};
\node at (p6) {6};
\node at (p7) {7};
\node at (p8) {8};
\node at (p9) {9};
\end{tikzpicture}
\end{minipage}\hfill
\begin{minipage}[t][5.2cm][t]{0.32\textwidth}\centering
\textbf{$H_{9}$}\\[2mm]
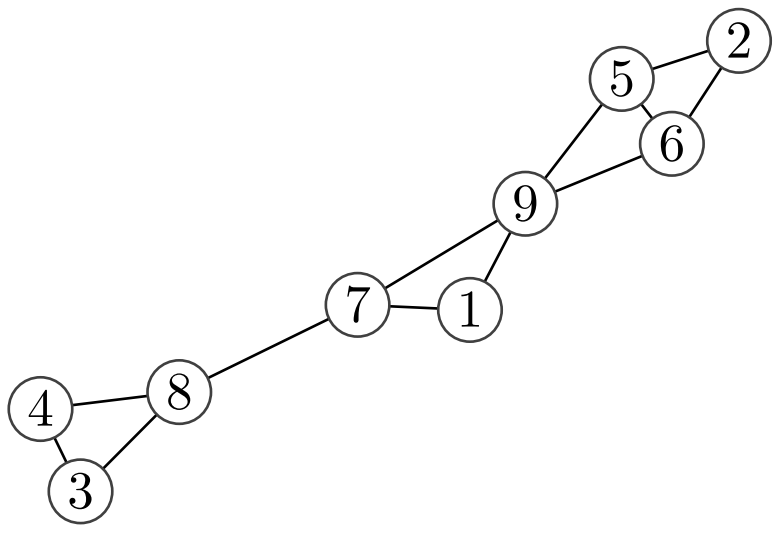
\begin{tikzpicture}[x=2.1cm,y=2.1cm,
every node/.style={circle,draw=black!75,fill=white,inner sep=0pt,
minimum size=4.2mm,font=\small},line width=0.5pt]
\path[use as bounding box] (-1.22,-.96) rectangle (1.22,.96);
\coordinate (p1) at (0.25268,-0.13806);
\coordinate (p2) at (1.10000,0.70945);
\coordinate (p3) at (-0.97390,-0.70945);
\coordinate (p4) at (-1.10000,-0.45017);
\coordinate (p5) at (0.73070,0.58958);
\coordinate (p6) at (0.88865,0.38517);
\coordinate (p7) at (-0.10127,-0.12202);
\coordinate (p8) at (-0.66300,-0.39677);
\coordinate (p9) at (0.42725,0.19637);
\draw (p3) -- (p4);
\draw (p2) -- (p5);
\draw (p2) -- (p6);
\draw (p5) -- (p6);
\draw (p1) -- (p7);
\draw (p3) -- (p8);
\draw (p4) -- (p8);
\draw (p7) -- (p8);
\draw (p1) -- (p9);
\draw (p5) -- (p9);
\draw (p6) -- (p9);
\draw (p7) -- (p9);
\node at (p1) {1};
\node at (p2) {2};
\node at (p3) {3};
\node at (p4) {4};
\node at (p5) {5};
\node at (p6) {6};
\node at (p7) {7};
\node at (p8) {8};
\node at (p9) {9};
\end{tikzpicture}
\end{minipage}\par\medskip
\noindent
\begin{minipage}[t][5.2cm][t]{0.32\textwidth}\centering
\textbf{$H_{10}$}\\[2mm]
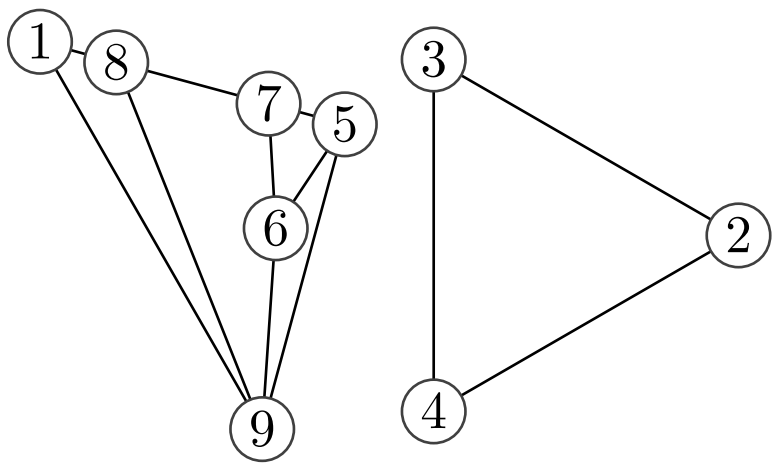
\begin{tikzpicture}[x=2.1cm,y=2.1cm,
every node/.style={circle,draw=black!75,fill=white,inner sep=0pt,
minimum size=4.2mm,font=\small},line width=0.5pt]
\path[use as bounding box] (-1.22,-.96) rectangle (1.22,.96);
\coordinate (p1) at (-1.09995,0.61000);
\coordinate (p2) at (1.10000,0.00000);
\coordinate (p3) at (0.14000,0.55426);
\coordinate (p4) at (0.14000,-0.55426);
\coordinate (p5) at (-0.14005,0.34991);
\coordinate (p6) at (-0.35757,0.02245);
\coordinate (p7) at (-0.38002,0.41493);
\coordinate (p8) at (-0.85998,0.54498);
\coordinate (p9) at (-0.40014,-0.61000);
\draw (p2) -- (p3);
\draw (p2) -- (p4);
\draw (p3) -- (p4);
\draw (p5) -- (p6);
\draw (p5) -- (p7);
\draw (p6) -- (p7);
\draw (p1) -- (p8);
\draw (p7) -- (p8);
\draw (p1) -- (p9);
\draw (p5) -- (p9);
\draw (p6) -- (p9);
\draw (p8) -- (p9);
\node at (p1) {1};
\node at (p2) {2};
\node at (p3) {3};
\node at (p4) {4};
\node at (p5) {5};
\node at (p6) {6};
\node at (p7) {7};
\node at (p8) {8};
\node at (p9) {9};
\end{tikzpicture}
\end{minipage}\hfill
\begin{minipage}[t][5.2cm][t]{0.32\textwidth}\centering
\textbf{$H_{11}$}\\[2mm]
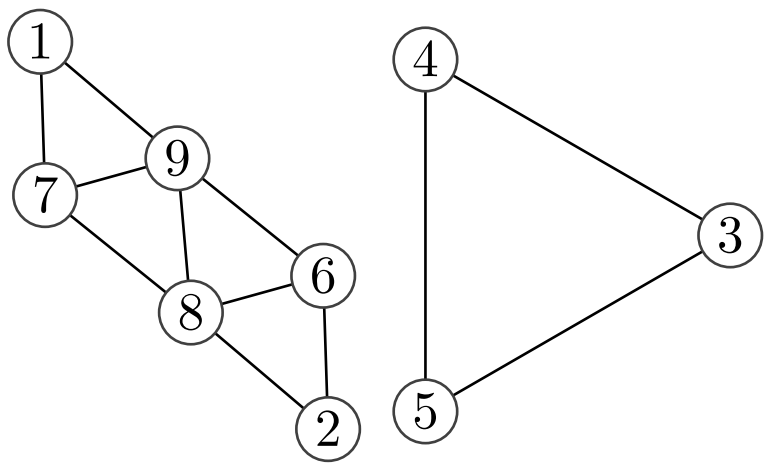
\begin{tikzpicture}[x=2.1cm,y=2.1cm,
every node/.style={circle,draw=black!75,fill=white,inner sep=0pt,
minimum size=4.2mm,font=\small},line width=0.5pt]
\path[use as bounding box] (-1.22,-.96) rectangle (1.22,.96);
\coordinate (p1) at (-1.07340,0.61000);
\coordinate (p2) at (-0.16660,-0.61000);
\coordinate (p3) at (1.10000,0.00000);
\coordinate (p4) at (0.14000,0.55426);
\coordinate (p5) at (0.14000,-0.55426);
\coordinate (p6) at (-0.18209,-0.12706);
\coordinate (p7) at (-1.05788,0.12707);
\coordinate (p8) at (-0.59885,-0.24280);
\coordinate (p9) at (-0.64113,0.24282);
\draw (p3) -- (p4);
\draw (p3) -- (p5);
\draw (p4) -- (p5);
\draw (p2) -- (p6);
\draw (p1) -- (p7);
\draw (p2) -- (p8);
\draw (p6) -- (p8);
\draw (p7) -- (p8);
\draw (p1) -- (p9);
\draw (p6) -- (p9);
\draw (p7) -- (p9);
\draw (p8) -- (p9);
\node at (p1) {1};
\node at (p2) {2};
\node at (p3) {3};
\node at (p4) {4};
\node at (p5) {5};
\node at (p6) {6};
\node at (p7) {7};
\node at (p8) {8};
\node at (p9) {9};
\end{tikzpicture}
\end{minipage}\hfill
\begin{minipage}[t][5.2cm][t]{0.32\textwidth}\centering
\textbf{$H_{12}$}\\[2mm]
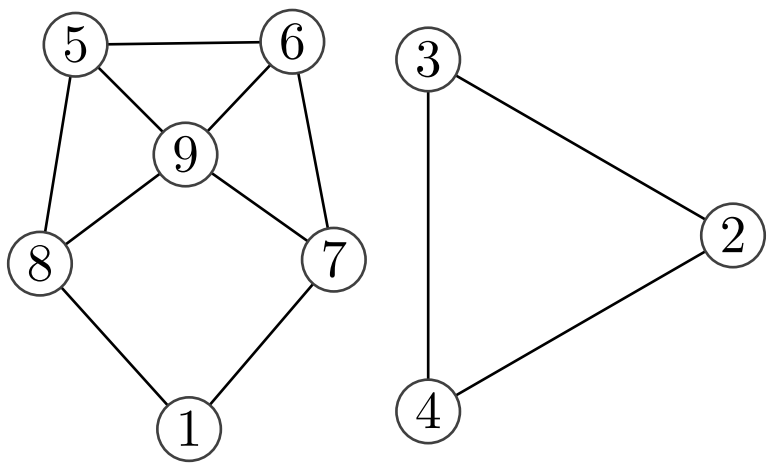
\begin{tikzpicture}[x=2.1cm,y=2.1cm,
every node/.style={circle,draw=black!75,fill=white,inner sep=0pt,
minimum size=4.2mm,font=\small},line width=0.5pt]
\path[use as bounding box] (-1.22,-.96) rectangle (1.22,.96);
\coordinate (p1) at (-0.61305,-0.61000);
\coordinate (p2) at (1.10000,0.00000);
\coordinate (p3) at (0.14000,0.55426);
\coordinate (p4) at (0.14000,-0.55426);
\coordinate (p5) at (-0.97065,0.60064);
\coordinate (p6) at (-0.28792,0.61000);
\coordinate (p7) at (-0.15721,-0.07642);
\coordinate (p8) at (-1.08279,-0.08888);
\coordinate (p9) at (-0.62442,0.25488);
\draw (p2) -- (p3);
\draw (p2) -- (p4);
\draw (p3) -- (p4);
\draw (p5) -- (p6);
\draw (p1) -- (p7);
\draw (p6) -- (p7);
\draw (p1) -- (p8);
\draw (p5) -- (p8);
\draw (p5) -- (p9);
\draw (p6) -- (p9);
\draw (p7) -- (p9);
\draw (p8) -- (p9);
\node at (p1) {1};
\node at (p2) {2};
\node at (p3) {3};
\node at (p4) {4};
\node at (p5) {5};
\node at (p6) {6};
\node at (p7) {7};
\node at (p8) {8};
\node at (p9) {9};
\end{tikzpicture}
\end{minipage}\par\medskip
\noindent
\begin{minipage}[t][5.2cm][t]{0.32\textwidth}\centering
\textbf{$H_{13}$}\\[2mm]
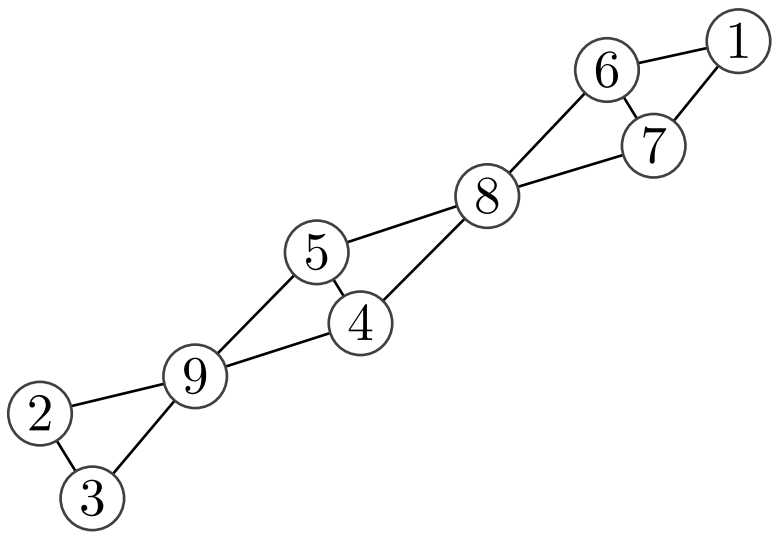
\begin{tikzpicture}[x=2.1cm,y=2.1cm,
every node/.style={circle,draw=black!75,fill=white,inner sep=0pt,
minimum size=4.2mm,font=\small},line width=0.5pt]
\path[use as bounding box] (-1.22,-.96) rectangle (1.22,.96);
\coordinate (p1) at (1.10000,0.72002);
\coordinate (p2) at (-1.10000,-0.45310);
\coordinate (p3) at (-0.93518,-0.72002);
\coordinate (p4) at (-0.09057,-0.16862);
\coordinate (p5) at (-0.22853,0.05493);
\coordinate (p6) at (0.68578,0.62929);
\coordinate (p7) at (0.83291,0.39068);
\coordinate (p8) at (0.30872,0.23206);
\coordinate (p9) at (-0.61129,-0.33569);
\draw (p2) -- (p3);
\draw (p4) -- (p5);
\draw (p1) -- (p6);
\draw (p1) -- (p7);
\draw (p6) -- (p7);
\draw (p4) -- (p8);
\draw (p5) -- (p8);
\draw (p6) -- (p8);
\draw (p7) -- (p8);
\draw (p2) -- (p9);
\draw (p3) -- (p9);
\draw (p4) -- (p9);
\draw (p5) -- (p9);
\node at (p1) {1};
\node at (p2) {2};
\node at (p3) {3};
\node at (p4) {4};
\node at (p5) {5};
\node at (p6) {6};
\node at (p7) {7};
\node at (p8) {8};
\node at (p9) {9};
\end{tikzpicture}
\end{minipage}\hfill
\begin{minipage}[t][5.2cm][t]{0.32\textwidth}\centering
\textbf{$H_{14}$}\\[2mm]
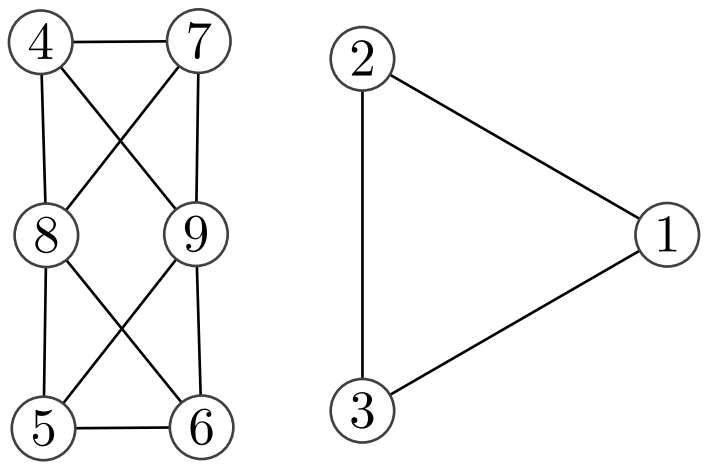
\begin{tikzpicture}[x=2.1cm,y=2.1cm,
every node/.style={circle,draw=black!75,fill=white,inner sep=0pt,
minimum size=4.2mm,font=\small},line width=0.5pt]
\path[use as bounding box] (-1.22,-.96) rectangle (1.22,.96);
\coordinate (p1) at (1.10000,0.00000);
\coordinate (p2) at (0.14000,0.55426);
\coordinate (p3) at (0.14000,-0.55426);
\coordinate (p4) at (-0.87336,0.60636);
\coordinate (p5) at (-0.86449,-0.61000);
\coordinate (p6) at (-0.36664,-0.60636);
\coordinate (p7) at (-0.37557,0.61000);
\coordinate (p8) at (-0.85564,-0.00168);
\coordinate (p9) at (-0.38438,0.00175);
\draw (p1) -- (p2);
\draw (p1) -- (p3);
\draw (p2) -- (p3);
\draw (p5) -- (p6);
\draw (p4) -- (p7);
\draw (p4) -- (p8);
\draw (p5) -- (p8);
\draw (p6) -- (p8);
\draw (p7) -- (p8);
\draw (p4) -- (p9);
\draw (p5) -- (p9);
\draw (p6) -- (p9);
\draw (p7) -- (p9);
\node at (p1) {1};
\node at (p2) {2};
\node at (p3) {3};
\node at (p4) {4};
\node at (p5) {5};
\node at (p6) {6};
\node at (p7) {7};
\node at (p8) {8};
\node at (p9) {9};
\end{tikzpicture}
\end{minipage}\hfill
\begin{minipage}[t][5.2cm][t]{0.32\textwidth}\centering
\textbf{$H_{15}$}\\[2mm]
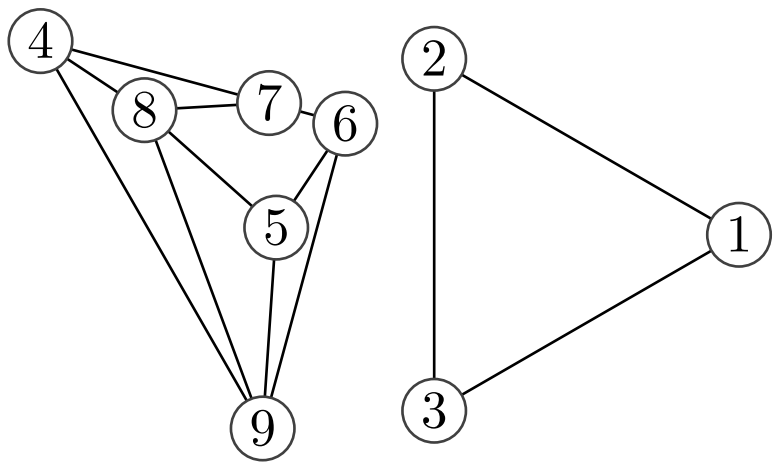
\begin{tikzpicture}[x=2.1cm,y=2.1cm,
every node/.style={circle,draw=black!75,fill=white,inner sep=0pt,
minimum size=4.2mm,font=\small},line width=0.5pt]
\path[use as bounding box] (-1.22,-.96) rectangle (1.22,.96);
\coordinate (p1) at (1.10000,0.00000);
\coordinate (p2) at (0.14000,0.55426);
\coordinate (p3) at (0.14000,-0.55426);
\coordinate (p4) at (-1.09995,0.61000);
\coordinate (p5) at (-0.35757,0.02245);
\coordinate (p6) at (-0.14005,0.34991);
\coordinate (p7) at (-0.38002,0.41493);
\coordinate (p8) at (-0.77250,0.39248);
\coordinate (p9) at (-0.40014,-0.61000);
\draw (p1) -- (p2);
\draw (p1) -- (p3);
\draw (p2) -- (p3);
\draw (p5) -- (p6);
\draw (p4) -- (p7);
\draw (p6) -- (p7);
\draw (p4) -- (p8);
\draw (p5) -- (p8);
\draw (p7) -- (p8);
\draw (p4) -- (p9);
\draw (p5) -- (p9);
\draw (p6) -- (p9);
\draw (p8) -- (p9);
\node at (p1) {1};
\node at (p2) {2};
\node at (p3) {3};
\node at (p4) {4};
\node at (p5) {5};
\node at (p6) {6};
\node at (p7) {7};
\node at (p8) {8};
\node at (p9) {9};
\end{tikzpicture}
\end{minipage}\par\medskip
\noindent
\begin{minipage}[t][5.2cm][t]{0.32\textwidth}\centering
\textbf{$H_{16}$}\\[2mm]
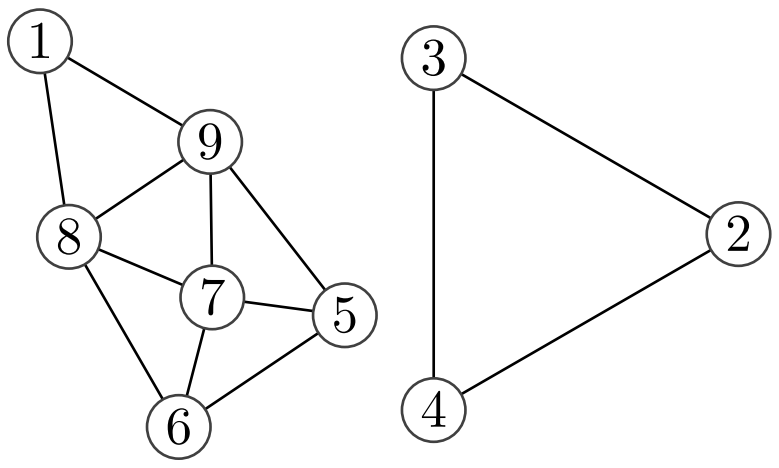
\begin{tikzpicture}[x=2.1cm,y=2.1cm,
every node/.style={circle,draw=black!75,fill=white,inner sep=0pt,
minimum size=4.2mm,font=\small},line width=0.5pt]
\path[use as bounding box] (-1.22,-.96) rectangle (1.22,.96);
\coordinate (p1) at (-1.10000,0.60732);
\coordinate (p2) at (1.10000,0.00000);
\coordinate (p3) at (0.14000,0.55426);
\coordinate (p4) at (0.14000,-0.55426);
\coordinate (p5) at (-0.14000,-0.25567);
\coordinate (p6) at (-0.66297,-0.60732);
\coordinate (p7) at (-0.55745,-0.19954);
\coordinate (p8) at (-1.00877,-0.00854);
\coordinate (p9) at (-0.56407,0.29049);
\draw (p2) -- (p3);
\draw (p2) -- (p4);
\draw (p3) -- (p4);
\draw (p5) -- (p6);
\draw (p5) -- (p7);
\draw (p6) -- (p7);
\draw (p1) -- (p8);
\draw (p6) -- (p8);
\draw (p7) -- (p8);
\draw (p1) -- (p9);
\draw (p5) -- (p9);
\draw (p7) -- (p9);
\draw (p8) -- (p9);
\node at (p1) {1};
\node at (p2) {2};
\node at (p3) {3};
\node at (p4) {4};
\node at (p5) {5};
\node at (p6) {6};
\node at (p7) {7};
\node at (p8) {8};
\node at (p9) {9};
\end{tikzpicture}
\end{minipage}\hfill
\begin{minipage}[t][5.2cm][t]{0.32\textwidth}\centering
\textbf{$H_{17}$}\\[2mm]
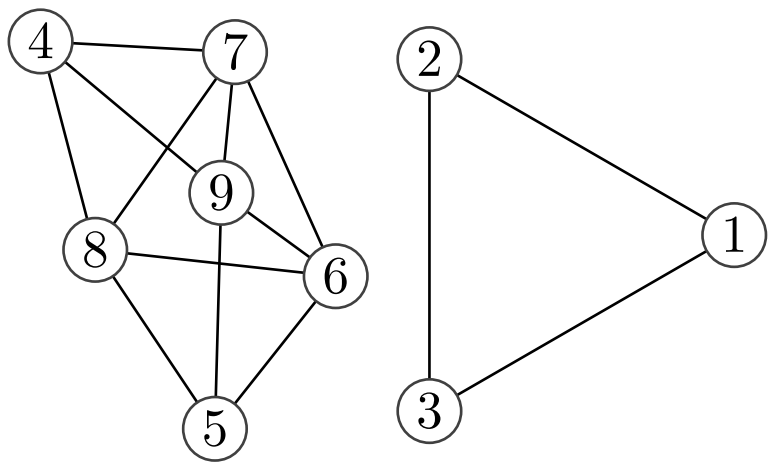
\begin{tikzpicture}[x=2.1cm,y=2.1cm,
every node/.style={circle,draw=black!75,fill=white,inner sep=0pt,
minimum size=4.2mm,font=\small},line width=0.5pt]
\path[use as bounding box] (-1.22,-.96) rectangle (1.22,.96);
\coordinate (p1) at (1.10000,0.00000);
\coordinate (p2) at (0.14000,0.55426);
\coordinate (p3) at (0.14000,-0.55426);
\coordinate (p4) at (-1.08472,0.61000);
\coordinate (p5) at (-0.53569,-0.61000);
\coordinate (p6) at (-0.15528,-0.12954);
\coordinate (p7) at (-0.47242,0.57636);
\coordinate (p8) at (-0.91265,-0.04636);
\coordinate (p9) at (-0.51547,0.13316);
\draw (p1) -- (p2);
\draw (p1) -- (p3);
\draw (p2) -- (p3);
\draw (p5) -- (p6);
\draw (p4) -- (p7);
\draw (p6) -- (p7);
\draw (p4) -- (p8);
\draw (p5) -- (p8);
\draw (p6) -- (p8);
\draw (p7) -- (p8);
\draw (p4) -- (p9);
\draw (p5) -- (p9);
\draw (p6) -- (p9);
\draw (p7) -- (p9);
\node at (p1) {1};
\node at (p2) {2};
\node at (p3) {3};
\node at (p4) {4};
\node at (p5) {5};
\node at (p6) {6};
\node at (p7) {7};
\node at (p8) {8};
\node at (p9) {9};
\end{tikzpicture}
\end{minipage}\hfill
\begin{minipage}[t][5.2cm][t]{0.32\textwidth}\centering
\textbf{$H_{18}$}\\[2mm]
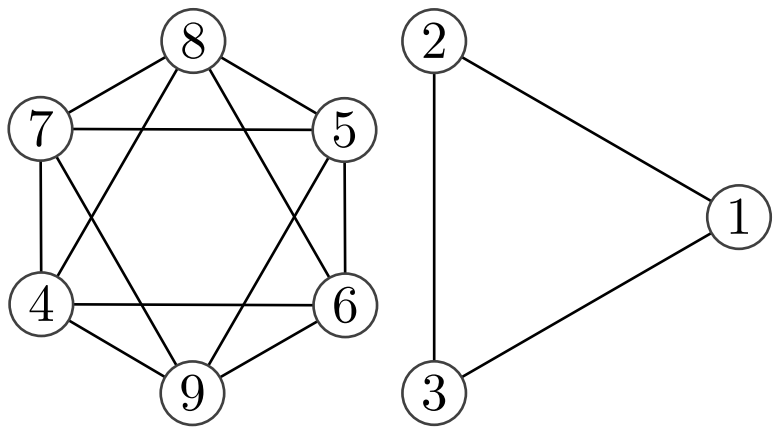
\begin{tikzpicture}[x=2.1cm,y=2.1cm,
every node/.style={circle,draw=black!75,fill=white,inner sep=0pt,
minimum size=4.2mm,font=\small},line width=0.5pt]
\path[use as bounding box] (-1.22,-.96) rectangle (1.22,.96);
\coordinate (p1) at (1.10000,0.00000);
\coordinate (p2) at (0.14000,0.55426);
\coordinate (p3) at (0.14000,-0.55426);
\coordinate (p4) at (-1.09740,-0.27444);
\coordinate (p5) at (-0.14260,0.27444);
\coordinate (p6) at (-0.14000,-0.27787);
\coordinate (p7) at (-1.10000,0.27787);
\coordinate (p8) at (-0.61857,0.55462);
\coordinate (p9) at (-0.62143,-0.55462);
\draw (p1) -- (p2);
\draw (p1) -- (p3);
\draw (p2) -- (p3);
\draw (p4) -- (p6);
\draw (p5) -- (p6);
\draw (p4) -- (p7);
\draw (p5) -- (p7);
\draw (p4) -- (p8);
\draw (p5) -- (p8);
\draw (p6) -- (p8);
\draw (p7) -- (p8);
\draw (p4) -- (p9);
\draw (p5) -- (p9);
\draw (p6) -- (p9);
\draw (p7) -- (p9);
\node at (p1) {1};
\node at (p2) {2};
\node at (p3) {3};
\node at (p4) {4};
\node at (p5) {5};
\node at (p6) {6};
\node at (p7) {7};
\node at (p8) {8};
\node at (p9) {9};
\end{tikzpicture}
\end{minipage}\par\medskip
\section{Computer verification}\label{nb:verification}

All finite statements whose proofs refer to a computer check are verified by
the program~\cite{verifier}, written in Python~3 using only its standard
library. It consists of the modules \texttt{graphs.py} (graphs stored as
adjacency bitmasks, and a canonical form),
\texttt{minors.py} (exact tests for complete minors, and the completion test
described in Check~B.1),
\texttt{catalogue.py} (the edge lists of Appendix~\ref{nb:appendix} and the
generation of the catalogue), and \texttt{verify.py}, which performs
Checks~B.1--B.10 below and stops with an error if any assertion fails. A run
of \texttt{python3 verify.py} takes about twelve minutes on a standard computer
and ends with the line \texttt{All checks passed}. The vertices of
$H_1,\ldots,H_{18}$ are labeled as in Appendix~\ref{nb:appendix}.

\paragraph{Exact minor tests.}
A $K_t$-model in a graph lies in one component, and a $K_t$-model in a
connected graph can be extended, by adding unused vertices to adjacent
branch sets one at a time, to a $K_t$-model whose branch sets partition the
vertex set. The program therefore decides whether a graph has a
$K_t$-minor by enumerating, for each component with at least $t$ vertices
and at least $\binom t2$ edges, the partitions of its vertex set into $t$
sets inducing connected subgraphs, choosing the parts in the order of their
smallest vertices and requiring each new part to be adjacent to all previous
ones. Every model found is checked again by a separate routine. A
$K_5$-model supported on at most six vertices consists of five singletons,
or of four singletons and a branch set inducing an edge; this is tested
directly.

\paragraph{Check B.1 (\cref{nb:catalogue}).}
The graphs on $k+1$ vertices with $\alpha\le3$ and $\Delta\le4$ are obtained
from those on $k$ vertices by adding a vertex adjacent to a set of at most
four vertices of degree less than four that meets every independent triple.
Since both properties are inherited by induced subgraphs, every such graph
arises in this way. Isomorphic copies are identified by a canonical form
(color refinement followed by individualization of each vertex of the first
nontrivial cell, taking the least adjacency code over all leaves of the
search tree).

For~(C3), the program uses the following criterion. The \emph{$2$-core} of a
graph is its largest subgraph of minimum degree at least two; it is obtained
by repeatedly deleting vertices of degree at most one. A graph $F$
\emph{passes the completion test} if every component of its $2$-core is a
cycle, has at most four vertices, or has five vertices and at most six edges.
This holds if and only if \cref{nb:KM} shows that $F$ has property
$(*)$, that is, if and only if $F$ can be obtained from graphs with at most
four vertices, graphs with five vertices and at most six edges, and cycles by
taking subgraphs and disjoint unions and adding vertices with exactly one
neighbor. Indeed, if $F$ passes the test, then it arises from the components
of its $2$-core by disjoint unions and by adding back the deleted vertices in
reverse order, each with at most one neighbor (adding a vertex with no
neighbor is a disjoint union with $K_1$). Conversely, the graphs listed in
\cref{nb:KM} pass the test, and the graphs passing the test are closed
under the three operations. For subgraphs, note that the $2$-core of a
subgraph of $F$ is contained in the $2$-core of $F$, and that no proper
nonempty subgraph of a cycle has minimum degree at least two. Hence, as
adding edges to $H+E(F)$ preserves $K_6$-minors, it suffices to test, for each independent
triple $I$, the inclusion-maximal graphs $F$ with $V(F)=V(H)\setminus I$ that
pass the test and whose edges join vertices nonadjacent in $H$. These are
exactly the inclusion-maximal graphs among the intersections of the
complement of $H-I$ with the inclusion-maximal graphs on $V(H)\setminus I$
that pass the test, and there are $2980$ graphs of the latter kind on six
labeled vertices.
Condition~(C4) is tested
over all edges $xy$ and all five-sets $X$. The program checks the counts
$1240$, $1223$, $48$, $25$ and $18$, that the $18$ remaining graphs are
pairwise non-isomorphic and isomorphic to $H_1,\ldots,H_{18}$, and the
properties of $H_1,\ldots,H_{18}$ stated in \cref{nb:catalogue}.

\paragraph{Checks B.2--B.9.}
These checks enumerate the configurations described in the corresponding
proofs and test the stated properties; the numbers of configurations quoted
in the proofs are asserted by the program.
\begin{center}
\begin{tabular}{@{}llcll@{}}
\toprule
Check & Statement & \qquad & Check & Statement\\
\midrule
B.2 & \cref{nb:pairs} && B.6 & \cref{mace:lem:dense-exclusions}\\
B.3 & \cref{nb:three-roots} && B.7 & \cref{mace:lem:binary-selection}\\
B.4 & \cref{mace:lem:nonedge-root} && B.8 & \cref{ms:lem:opposite-spike}\\
B.5 & \cref{mace:lem:triple-catalogue} && B.9 & \cref{ms:lem:catalogue}\\
\bottomrule
\end{tabular}
\end{center}
Check~B.7 examines all $2^{16}$ choices of $E_0,\ldots,E_3$ in
\cref{mace:lem:binary-selection}. Exactly $1000$ choices satisfy its
hypotheses; for each, the check finds a relabeling under which the five
crossing edges of $F$ belong to $E_0\cup E_1\cup E_2\cup E_3$.

Check~B.9 verifies \cref{ms:lem:catalogue}. For each
$j\in\{1,\ldots,18\}$, it enumerates the sequences $(u,u',a,d)$ of four
distinct vertices of degree three in $H_j$ such that $ua$ and $u'd$ are edges
and $uu'$, $ud$ and $u'a$ are not. These are the properties of
$(u_1,u_2,x_{i2},x_{i1})$ recorded in the proof of the lemma, and there are
$42$ such sequences. For each of them, with $H_j$ and $(u,u',a,d)$ in place
of $H$ and $(u_1,u_2,x_{i2},x_{i1})$, the check verifies the bound $k\le2$
and statements~(\ref{ms:cat:common})--(\ref{ms:cat:roots}) of the lemma, for
all choices of the vertices $w$, $c$ and $b$ and of the pair $T$ to which
they refer. In~(\ref{ms:cat:c-one}), the condition $H\cong H_{12}$ is tested
by comparing canonical forms.

\paragraph{Check B.10 (\cref{ms:lem:ten-independent-four}).}
This check concerns the pairs $(H,S)$ in which $H$ is a $K_4$-free graph on
ten vertices satisfying~(D1) of the proof of
\cref{ms:lem:ten-independent-four}, and $S$ is an independent set of
four vertices of degree three in $H$. Two such pairs $(H,S)$ and $(H',S')$
are isomorphic if some isomorphism from $H$ to $H'$ maps $S$ onto $S'$. Let
$R=V(H)\setminus S$, so that $|R|=6$. Since $S$ is independent and its
vertices have degree three, $H$ is determined by $H-S$ and the four sets
$N_H(s)$, $s\in S$, which are subsets of $R$ of size three. By~(D1), every
vertex of $R$ lies in at least one of these sets, as otherwise it would
extend $S$ to an independent set of size five, and in at most four of them.
The program enumerates the multisets of four subsets of $R$ of size three
with this property, one from each orbit under the permutations of $R$, and
for each of them all graphs on $R$ that, together with the four sets, give a
graph $H$ with $\Delta(H)\le4$. It keeps the pairs for which $H$ is
$K_4$-free and $\alpha(H)\le4$, and identifies isomorphic pairs by the
canonical form of Check~B.1, computed with the vertices of $S$ forming the
first cell of the initial partition, so that equal forms give an isomorphism
mapping $S$ onto $S'$. Condition~(D3) is tested as~(C4) in Check~B.1.
Condition~(D2) is tested as~(C3), with independent sets of size four in
place of independent triples; the reduction to the $2980$ inclusion-maximal
graphs on six labeled vertices that pass the completion test applies without
change. The program checks the counts $5112$, $254$ and $3$, and that each
of the three remaining pairs has the structure stated in the last two items
of \cref{ms:lem:ten-independent-four}.

\end{document}